\documentclass{article}
\usepackage[a4paper, margin=1in]{geometry}

\usepackage{graphicx} %
\usepackage{amsmath}
\usepackage{hyperref}
\usepackage{xcolor}
\usepackage{amsfonts}
\usepackage{amsthm}
\usepackage{comment}
\usepackage{empheq}
\usepackage{bm}
\usepackage{mathtools}
\usepackage{amssymb}
\usepackage{float}

\usepackage{authblk}

\usepackage[T1]{fontenc}

\usepackage[normalem]{ulem}

\newcommand{\sigmaterm}[1]{\dotuline{\mbox{$\displaystyle #1$}}}
\newcommand{\uterm}[1]{\uwave{\mbox{$\displaystyle #1$}}}

\usepackage{tikz}

\usepackage{relsize}

\usepackage{doi}

\usepackage{stmaryrd}

\newcommand{\ruleA}{\mathsf{T}}
\newcommand{\ruleB}{\mathsf{X}}

\newcommand{\sig}{\sigma} %

\newcommand{\ul}[1] {\overline{#1}} %
\newcommand{\ol}[1] {\overline{#1}} %

\newcommand{\pd}{\partial} %
\newcommand{\pdt}{\partial_t} 
\newcommand{\pdx}{\partial_x} 
\newcommand{\db}[1] {\llbracket #1 \rrbracket} %
\newcommand{\fluct}[1] {\{\!\!\{#1 \}\!\!\}}  %
\newcommand{\wtn} {\widetilde{n}}
\newcommand{\wtl} {\widetilde{\ell}}
\newcommand{\calm} {{\mathcal{M}}}
\newcommand{\cala} {{\mathcal{A}}}
\newcommand{\calb} {{\mathcal{B}}}
\newcommand{\calc} {{\mathcal{C}}}
\newcommand{\cald} {{\mathcal{D}}}
\newcommand{\cale} {{\mathcal{E}}}
\newcommand{\order}{{\mathcal O}}
\newcommand{\fraki} {{\mathfrak{I}}}
\newcommand{\frakC}{\mathfrak{C}} %

\newcommand{\abiERL} {\fraki^{\rho,L}_{( k_1,\ldots,k_{2\ell})}}

\newcommand{\abiELR} {\fraki^{L,\rho}_{( k_1,\ldots,k_{2\ell})}}

\newcommand{\abiORL} {\fraki^{\rho,L}_{( k_1,\ldots,k_{2\ell-1} )}}

\newcommand{\abiOLR} {\fraki^{L,\rho}_{( k_1,\ldots,k_{2\ell-1} )}}

\newcommand{\ucoeff}{\mathcal{C}^u}
\newcommand{\scoeff}{\mathcal{C}^s}

\newcommand{\uuterm}{\mathcal{U}^u}
\newcommand{\usterm}{\mathcal{U}^s}
\newcommand{\suterm}{\mathcal{S}^u}
\newcommand{\ssterm}{\mathcal{S}^s}

\newtheorem{thm}{Theorem}[section]
\newtheorem{lem}[thm]{Lemma}
\newtheorem{cor}[thm]{Corollary}
\newtheorem{prop}[thm]{Proposition}
\newtheorem{dfn}[thm]{Definition}
\newtheorem{rem}[thm]{Remark}
\newtheorem{conj}[thm]{Conjecture}

\newtheorem{ex}[thm]{Example}
\newtheorem{assumption}[thm]{Assumption}

\newcommand{\avg}[1]{%
  \overline{\hspace{0.05em}#1\hspace{0.05em}}%
}

\newcommand{\gam}{\avg{\db{\db{L}\rho}L}}
\newcommand{\gamt}{\avg{\db{\db{\rho}L}\rho}}
\newcommand{\bet}{\avg{\db{\db{\rho}}L}}
\newcommand{\bett}{\avg{\db{\db{L}}\rho}}
\newcommand{\alp}{\avg{\db{\rho}L}}

\newcommand{\Lbarinv}{\big(\, \ol{L}\,\big)^{-1}}
\newcommand{\Lbarinvsq}{\big(\, \ol{L}\,\big)^{-2}}

\newcommand{\rbarinv}{\big(\, \ol{\rho}\,\big)^{-1}}
\newcommand{\rbarinvsq}{\big(\, \ol{\rho}\,\big)^{-2}}

\newcommand{\stb}[1]{\widetilde{#1}}   %
\newcommand{\Tmap}{\mathcal{T}} %

\title{An arbitrary-order effective medium equation for the one-dimensional linear wave equation with periodic coefficients}

\author[1]{Lajos L\'oczi\thanks{Lajos.Loczi@kaust.edu.sa, ORCID: 0000-0002-7999-5658}}
\author[2]{David I.~Ketcheson\thanks{David.Ketcheson@kaust.edu.sa, ORCID: 0000-0002-1212-126X}}

\affil[1,2]{CEMSE Division, King Abdullah University of Science and Technology (KAUST), Thuwal, Saudi Arabia}

\date{\today}

\begin{document}

\maketitle

\begin{abstract}
We derive homogenized equations of arbitrary order for the one-dimensional
wave equation, written as a first-order system for stress and velocity, in a
medium whose compliance and density are periodic with a small period. Using a
(criminal) multiple-scale expansion, in which the averaged equations of all
orders are combined into a single system for the cell averages of the fields,
we obtain the coefficients at every order explicitly, as cell averages of
iterated antiderivatives of the material coefficients, and show that the
resulting equations have a concise operator form with a symmetry that follows
from integration by parts. Their dispersion relation is described by a single
power series in the squared wavenumber. We prove that this series converges
for long waves and coincides with the acoustic branch of the exact Bloch
dispersion relation, so that the homogenized equations reproduce it to all
orders. Its first coefficient is the negative of a weighted variance; it is
never positive, vanishes exactly for media of constant impedance, and is
bounded below by $-1/12$, the value for a chain of point masses connected by
springs. Spectral theory also gives two-sided bounds on the next coefficient,
which prove a conjectured sharp bound for strongly dispersive media. Because the truncated homogenized equations of second order are ill-posed in every non-homogeneous medium for every wavenumber, we construct, to any approximation order, an asymptotically equivalent stable hyperbolic system. Numerical experiments show that the stable systems remain accurate over
long times.
\end{abstract}



\section{Introduction}

We consider the propagation of linear waves in a one-dimensional medium with periodic microstructure:
\begin{align} \label{wave-eq-2nd-order}
\rho(x/\varepsilon)\,\partial_t^2 u(x,t) =  \partial_x \left( \frac{1}{L(x/\varepsilon)} \partial_x u(x,t) \right).
\end{align}
Here, $\rho$ and $L$ are positive, continuous, periodic functions $\rho(x+1)=\rho(x)$, $L(x+1)=L(x)$. 
We further assume $0<\varepsilon \ll 1$; hence $\rho({\cdot}/{\varepsilon})$ and $L(\cdot/\varepsilon)$ represent rapidly oscillating periodic functions.
This problem is relevant to various important physical systems,
such as photonic and phononic crystals, elastic waves in layered media, and so forth.  
Our notation is taken from
the context of linear elasticity, where $\sigma$ and $u$  represent stress and velocity, while $\rho$ and $L$ are the material density  and the compliance, i.e., the reciprocal of the elastic modulus.
The second-order equation \eqref{wave-eq-2nd-order} can also be written in first-order form:
\begin{subequations} \label{wave-equation}
\begin{align}
    L(x/\varepsilon) \pdt \sigma(x,t) - \pdx u(x,t) & = 0, \\
    \rho(x/\varepsilon) \pdt u(x,t) - \pdx \sigma(x,t) & = 0.
\end{align}
\end{subequations}
We work directly with the first-order form, which requires less regularity and exhibits a useful structural symmetry discussed below.

The behavior of waves whose wavelength is much longer than the period~$\varepsilon$ can be described by a constant-coefficient equation, known as an 
\emph{effective medium equation}.  To the lowest order of approximation, this is simply the averaged system
\begin{subequations}\label{averagedsystemintro}
\begin{align}
    \left(\int_0^1 L \right)  \pdt \sigma - \pdx u & \approx 0, \\
    \left(\int_0^1 \rho \right) \pdt u - \pdx \sigma & \approx 0. 
\end{align}
\end{subequations}
Here $\approx$ indicates an approximation valid for long waves; the precise
statement, an equation for the cell averages of $\sigma$ and $u$, is the case
$N=0$ of Theorem~\ref{thm:homogenized}.
The key property of an effective medium equation is that its coefficients are
independent of the fast scale $x/\varepsilon$. This is what makes it useful in practice: direct simulations of~\eqref{wave-equation} are expensive, since they must resolve the period~$\varepsilon$ in space and in time, while dispersion becomes visible only over long times, of order $\varepsilon^{-2}$ and beyond. A stable effective medium equation can be solved on a grid that does not see the microstructure, at a cost independent of~$\varepsilon$.

The study of such an approximation that is accurate to high order in $\varepsilon$ (including for waves in multiple spatial dimensions) dates back at least to the work of Santosa \& Symes \cite{santosa1991}, who derived an effective medium approximation accurate for times of order $1/\varepsilon^2$.  
In this work, we consider an approach that can be used to obtain an approximation that is accurate to arbitrarily large times  \cite{yong2003solitary,allaire2022crime}.  It is sometimes referred to as \emph{criminal} \cite{allaire2022crime} because 
terms of different orders (in the small parameter) are balanced within a single governing equation.
It has been extensively applied to systems of non-linear first-order hyperbolic PDEs \cite{yong2003solitary,ketcheson2025dispersive,ketcheson2025multiscale,ketcheson2026solitary,busaleh2024homogenized}.
The effective medium equations take the form of PDEs of formally infinite order in $x$ and/or $t$; they are complicated due to a profusion of terms with different derivatives and due to the calculation of the coefficients, which involve increasingly high-order averages of the coefficient functions $L$ and $\rho$. 
Related multiple-scale approaches have been used for other problems:
Kevorkian \& Bosley \cite{KevorkianBosley1998} and Yong \& Kevorkian
\cite{yong2002solving} studied conservation laws with rapidly varying
coefficients, and Feppon \cite{feppon2021high} developed high-order
homogenization of the Stokes system. Closer to our setting, wave dispersion in
layered media was analyzed in \cite{ockendon2015one,farmer2018wave}; in two
dimensions, dispersion occurs even when the impedance $Z=\sqrt{\rho/L}$ is
constant \cite{quezada_dispersion}, in contrast to the one-dimensional
situation (Remark~\ref{rem:constantimpedance}). Finally, rigorous results
justify dispersive effective equations over long times in several settings.
In one dimension, Lamacz \cite{lamacz2011dispersive} proved an error estimate
up to times of order $\varepsilon^{-2}$ for a Boussinesq-type model with a
mixed space--time derivative, and Abdulle \& Pouchon extended this to a family
of models in several dimensions \cite{abdulle2016effective}; Benoit \& Gloria
\cite{benoit2019long} studied the homogenization of waves over arbitrarily
long times.

The present work makes three contributions, all for the one-dimensional
problem with variable density and compliance.

First, high-order homogenization is usually formulated through a hierarchy of
cell problems in which correctors and effective coefficients at a given order
depend on quantities computed at lower orders. Arbitrary-order constructions
of this kind have been developed in several works. Allaire, Lamacz, \& Rauch
\cite{allaire2022crime} go further by deriving combinatorial formulae valid at
all orders for the corrector and homogenized operators, although their
coefficients remain expressed in terms of higher-order cell-problem operators.
Explicit formulae specialized to one-dimensional media have also been obtained
at low dispersive order, notably by Santosa \& Symes \cite{santosa1991}. In
the present work, we exploit the special structure of the one-dimensional
problem to obtain a closed formula for the homogenized equations at arbitrary
order directly in terms of \(L\) and \(\rho\)
(Theorem~\ref{thm:homogenized}). The formula involves only nested cell
integrations and finite sums over integer compositions, and in particular
requires no recursive computation of lower-order homogenized coefficients.

Second, the homogenized equations have a symmetry: replacing $\varepsilon$ by
$-\varepsilon$ transposes their operator matrix, which corresponds to
reflecting the periodic cell (Remark~\ref{rem:mirror}). As a consequence, the
dispersion relation of the homogenized equations depends on the wavenumber
only through $\varepsilon^2\xi^2$, and it is described, at all orders, by a
single power series, the \textit{dispersion ratio}
(Theorem~\ref{thm:dispersionratio}). Its first coefficient $r_1$ is never positive
and vanishes exactly for media of constant impedance
(Lemma~\ref{lem:r1nonpositive}); for unit density, this reduces to the known
fact that it is the negative of the variance of the corrector, and in general
it is the negative of a weighted variance, which measures how strongly the
impedance fluctuates across the cell. Summed to all orders, the dispersion
ratio converges for long waves and coincides with the acoustic branch of the
exact (Bloch) dispersion relation of the periodic medium
(Theorem~\ref{thm:bloch-I}). This settles, in one dimension and to all orders, the agreement between the
two descriptions anticipated by Santosa \& Symes~\cite{santosa1991}, for the
first-order system of the cell averages of $\sigma$ and~$u$ with both $L$
and~$\rho$ varying. For unit density, agreement at the first dispersive order
was shown by Allaire, Briane \& Vanninathan~\cite{allaire2016comparison}, and
agreement at all orders, for the second-order equation obtained by the
criminal approach, follows in any dimension from the work of Duerinckx,
Gloria \& Ruf~\cite{duerinckx2024spectral}, by comparing two homogenization
theorems. Our proof is direct and algebraic: it rests on an operator form of the homogenized equations
(Section~\ref{sec:operatorform}), in which their hierarchy becomes a Neumann
series and their symmetry a consequence of integration by parts.
Combined with classical spectral theory, this agreement also gives universal
bounds: $-\tfrac1{12}<r_1\le0$ for every medium, with the lower bound
approached in the limit of a chain of point masses connected by springs, and
two-sided bounds on the next coefficient~$r_2$
(Proposition~\ref{prop:spectralbounds}); as far as we know, these bounds have
not been stated before.

Our third contribution relates to a severe difficulty in the application of
high-order homogenized wave equations: for $N\ge1$, their truncations can be
ill-posed as evolution equations. For $N=1$, they admit plane waves that grow
exponentially, at a rate that is unbounded in the wavenumber, as soon as the
term of order~$\varepsilon$ is present (Remark~\ref{rem:spuriousmodes}); the
truncated scalar equation has the same defect for $N=2$ in every medium with
non-constant impedance (Example~\ref{ex:dispersionratio-N2}). For $N=2$,
the truncated system is unstable even for the longest waves: in every medium
that is not homogeneous, it has spatially constant solutions that grow
exponentially at a rate proportional to $1/\varepsilon$, so a filter of high
wavenumbers cannot remove the instability (Remark~\ref{rem:spuriousmodes}); in
our computations, the same holds for $N=3$ and~$4$.
Allaire, Lamacz, \& Rauch~\cite{allaire2022crime}, who note that truncations of the homogenized equations with higher time derivatives usually define ill-posed evolutions~\cite[Section~4.1]{allaire2022crime}, address this by transforming the
higher-order terms to a normal form involving only spatial derivatives; the
resulting equation correctly reproduces the long-wave asymptotics, but is in
general stable only at sufficiently small wavenumbers, and their analysis
therefore employs a low-frequency cutoff. Related work of Dohnal, Lamacz, \&
Schweizer \cite{dohnal2015dispersive} uses a Boussinesq-type modification to
obtain a well-posed dispersive effective equation at the first non-trivial
correction order. More recently, Abdulle \& Pouchon \cite{abdulle2020effective}
developed this idea systematically to arbitrary order, constructing families of
asymptotically equivalent effective equations with mixed space--time
derivatives and choosing their coefficients so that the resulting equations
are well posed. These works demonstrate that the particular representative
chosen from the asymptotic equivalence class is essential: a formally correct
high-order expansion may be unstable, while a suitable rearrangement of
higher-order terms can restore well-posedness. 
The same idea is classical
for water waves: the Benjamin--Bona--Mahony equation \cite{benjamin1972model}
and the families of Boussinesq systems of Bona, Chen \& Saut
\cite{bona2002boussinesq} are related to each other by near-identity
transformations.
For the problem considered
here, the symmetry of the homogenized equations permits, at every truncation
order, an asymptotically equivalent first-order system in which the two
operators acting on the time derivatives are mirror images of each other
(Theorem~\ref{thm:stableform}). These operators are determined by the dispersion ratio alone, except for a
safeguard term beyond the retained order, which is never needed for
$N\le3$; when it is needed, any positive coefficient will do. The resulting system is stable at every order,
conserves an energy of the same form as the original problem, and has a real
dispersion relation for every real wavenumber, without Fourier filtering and
without a tuning parameter. Its unknowns are related to the cell averages of
$\sigma$ and $u$ by an explicit near-identity transformation.
This stable system is the effective medium equation of arbitrary order referred to in the title.
We do not prove error estimates over long times between solutions of the stable system and of the heterogeneous problem, as was done for other effective equations in~\cite{abdulle2016effective,abdulle2020effective,allaire2022crime}. Nevertheless, our numerical experiments (Section~\ref{sec:numerics}) show that the error of the stable system of order~$N$ grows like $\varepsilon^{N+2}t$, as its dispersion relation suggests.

The paper consists of two parts. Part~\ref{part:results}
(Sections~\ref{sec:homogenizedresults}--\ref{sec:conclusions}) states the
results with a minimum of notation and can be read on its own:
Section~\ref{sec:homogenizedresults} gives the homogenized equations of
arbitrary order and their symmetry, Section~\ref{sec:dispersionresults} the
dispersion relation they imply, Section~\ref{sec:stableresults} the stable
first-order system, Section~\ref{sec:numerics} numerical experiments, and
Section~\ref{sec:conclusions} a summary and an outlook.
Part~\ref{part:proofs} (Sections~\ref{sec:averagingproperties}--\ref{sec:r2})
contains the derivations and proofs, together with further examples and
remarks. Each result in Part~\ref{part:results} points to its proof in
Part~\ref{part:proofs}, and Part~\ref{part:proofs} refers back to
Part~\ref{part:results} for the statements. Finally, Appendix~\ref{sec:inductiveproof} gives the original proof of the
explicit form of the correctors, by induction, and
Appendix~\ref{sec:origins} describes how this work came about,
including the role of AI tools in it.

\begin{rem}[Material coordinates]
By transforming to material coordinates, i.e., by using
$m=\int_0^x\rho(x'/\varepsilon)\,dx'$ instead of~$x$ as the spatial variable,
it is possible to take $\rho=1$ in~\eqref{wave-equation} without loss of
generality; the compliance then becomes $L/\rho$. Unit density is the setting
of~\cite{abdulle2016effective,abdulle2020effective}, so in one dimension their
results also cover variable density, in the transformed variables. Here, we
prefer to retain variation in both $\rho$ and $L$ for multiple reasons. First,
this allows us to provide effective equations in the most natural variables.
Second, setting $\rho=1$ removes a symmetry from~\eqref{wave-equation} (see
Remark~\ref{rem:swapsymmetry}) and, perhaps surprisingly, makes the effective
equations more complicated (see the second paragraph of Appendix~\ref{sec:origins}).
Finally, in the presence of a slowly varying source, the material coordinate
transformation leads to rapid source oscillation.
\end{rem}

\begin{rem}[Exchange symmetry]\label{rem:swapsymmetry}
    The system \eqref{wave-equation} is symmetric with respect to the simultaneous replacement 
\begin{equation}\label{transformPair}
    \sigma\longleftrightarrow u, \quad L\longleftrightarrow \rho,
\end{equation}
so the formula pairs appearing in the next sections will also inherit this symmetry.
\end{rem}

\begin{rem}[Piecewise-continuous coefficients]\label{rem:piecewise}
Our main results also apply to piecewise-continuous coefficients, such as
layered media, in which $L$ and~$\rho$ jump at the interfaces between the
layers. At an interface, $\sigma$ and~$u$ remain continuous, while their
derivatives jump; the first-order form~\eqref{wave-equation} expresses these
conditions naturally. See Remark~\ref{rem:regularity} for the precise
statement.
\end{rem}

\part{Main results}\label{part:results}

\section{The homogenized equations}\label{sec:homogenizedresults}

The goal of this section is to replace the wave system~\eqref{wave-equation},
whose coefficients oscillate on the scale~$\varepsilon$, by a system with
constant coefficients whose solutions approximate the long waves
of~\eqref{wave-equation}. Such a system can only describe how $\sigma$ and $u$
behave on average over one period of the microstructure, so its unknowns are
cell averages. We derive it by the multiple-scale method: we introduce a second, fast spatial variable $y$  that measures the position within a cell and treat it as an additional independent variable (Section~\ref{sec:multiplescale}), then expand both fields in powers
of~$\varepsilon$, and eliminate~$y$ by averaging over one period. The
coefficients that arise are averages of products of $L$, $\rho$, and their
repeated antiderivatives over the cell, which we write with a {double bracket} operator
(Section~\ref{sec:notation}). Carrying out the expansion to second order and
summing the contributions of all orders up to~$\varepsilon^2$ into a single
system, we obtain the {homogenized equations} of order~$2$
(Section~\ref{sec:N2}); they already show the features of interest, in
particular, dispersion. Section~\ref{sec:mainresult-homogenized} then gives the
homogenized equations of every order~$N$ and the abstract viewpoint that unifies them.

\subsection{The multiple-scale expansion}\label{sec:multiplescale}

A long wave in the periodic medium varies on two scales: slowly, over its
wavelength, and rapidly, over each cell of the microstructure, where it adjusts
to the local values of $L$ and~$\rho$. The multiple-scale
method~\cite[Section~4.5.4]{evans2010pde} separates the two scales by
introducing the \emph{fast variable} $y:=x/\varepsilon$ and treating $x$
and~$y$ as independent variables. A function of~$x$ becomes a function of
$(x,y)$, and by the chain rule the spatial derivative becomes
\begin{equation}\label{pdreplacement}
  \pdx\ \longrightarrow\ \pdx+\varepsilon^{-1}\pd_y .
\end{equation}
Since the coefficients depend on the fast variable only, the wave
system~\eqref{wave-equation} becomes the \emph{two-scale system}
\begin{subequations} \label{dy}
\begin{align}
    L(y) \pdt \sigma(x,t,y) - \pdx u(x,t,y) - \varepsilon^{-1}\pd_y u(x,t,y) & = 0, \\
    \rho(y) \pdt u(x,t,y) - \pdx \sigma(x,t,y) - \varepsilon^{-1} \pd_y \sigma(x,t,y) & = 0
\end{align}
\end{subequations}
for the new unknowns $\sigma$ and $u$; setting $y=x/\varepsilon$ in a
solution of~\eqref{dy} gives a solution of~\eqref{wave-equation}. We look for solutions that, like the medium, are periodic in the fast
variable, and that can be expanded in powers of~$\varepsilon$. This
periodicity is in~$y$ at fixed $x$ and~$t$; the physical fields
$\sigma(x,t,x/\varepsilon)$ and $u(x,t,x/\varepsilon)$ are not periodic, since
they also vary with the slow variable.

Thus, we make the following
assumption.

\begin{assumption}[Two-scale expansion]\label{ass:twoscale}
\begin{itemize}
\item[(i)] $\sigma$ and $u$ admit the formal expansions
\begin{subequations}\label{epsilon-series}
\begin{align}
  \sigma(x,t,y)&=\sigma_0(x,t,y)+\varepsilon\,\sigma_1(x,t,y)+\varepsilon^2\sigma_2(x,t,y)+\cdots,\\
  u(x,t,y)&=u_0(x,t,y)+\varepsilon\,u_1(x,t,y)+\varepsilon^2u_2(x,t,y)+\cdots;
\end{align}
\end{subequations}
\item[(ii)] all functions are $1$-periodic in the fast variable, that is, for
all $x$ and~$t$,
\begin{equation}\label{perassumption}
  \sigma_j(x,t,\cdot),\ u_j(x,t,\cdot),\ L,\ \text{and }\rho\ \text{are $1$-periodic}\qquad(j=0,1,2,\dots);
\end{equation}
\item[(iii)] these functions are sufficiently smooth, so that integrals
over~$y$ and derivatives in $x$ and~$t$ can be interchanged.
\end{itemize}
\end{assumption}

The expansion is meaningful for long waves: as we shall see, each power
of~$\varepsilon$ comes with one more derivative in $x$ or~$t$, so the terms
become smaller as long as the wavelength is large compared with the
period~$\varepsilon$.

\subsection{Averages and the double bracket}\label{sec:notation}

The coefficients $L$ and~$\rho$, the terms of the
expansion~\eqref{epsilon-series}, and all functions built from them below are
$1$-periodic in the fast variable~$y$; they may also depend on $x$ and~$t$. To
eliminate~$y$, we use two operations on such functions. The first is the
\emph{cell average}
\[
  \ol{f}:=\int_0^1 f(y)\,dy ,
\]
which depends on $x$ and~$t$ only.

\begin{rem}[Notation for averages]
While \cite{yong2003solitary} employs an underline notation for averaging, we
adopt the more traditional overline notation; in this paper, the overline never
denotes complex conjugation. For clarity, the explicit integral
$\int_0^1(\cdot)\,dy$ is sometimes kept.
\end{rem}

The second operation removes the average from a function and integrates what
is left. With the \emph{fluctuating part}
\begin{equation}\label{fluctpartdef}
  \fluct{f}:=f-\ol{f},
\end{equation}
which has zero average, the \emph{double bracket} (or cell integration) of~$f$
is the fluctuating part of an antiderivative of~$\fluct{f}$:
\begin{equation}\label{dbopdef}
  \db{f}(y):=\left\{\!\!\!\left\{\int_0^y \fluct{f}\right\}\!\!\!\right\}.
\end{equation}
In other words, $\db{f}$ is the antiderivative of $f-\ol{f}$ with zero
average:
\begin{equation}\label{bracketyaveragevanishes}
  \pd_y\db{f}=f-\ol{f},\qquad \int_0^1\db{f}=0 .
\end{equation}

Since $f-\ol{f}$ has zero average, its antiderivative is again $1$-periodic,
so the double bracket can be applied repeatedly, with multiplications by $L$
and $\rho$ in between. It acts in the fast variable only: functions of $x$
and~$t$ alone behave like constants, so their double bracket vanishes and they
can be taken outside the bracket. The double bracket is used, e.g.,
in~\cite{KevorkianBosley1998,yong2002solving,yong2003solitary}; further properties are
collected in \cite[Section~2.1 and Appendix~A]{ketcheson2025multiscale} and in
Section~\ref{sec:averagingproperties}.

\begin{rem}[Layered media]\label{rem:regularity}
The smoothness assumption~(iii) of Assumption~\ref{ass:twoscale} concerns the dependence on $x$ and~$t$. In the fast
variable, the coefficients $L$ and $\rho$ need only be piecewise continuous and bounded
above and below by positive constants: the double bracket of such a function is Lipschitz
continuous, with derivative $f-\ol{f}$ except at finitely many points, so all
identities for the double bracket remain valid, and the formulae of
Theorem~\ref{thm:homogenized} apply verbatim to layered media. We use this in
Section~\ref{sec:numerics} and in Proposition~\ref{prop:twolayer}. In the
equality case of Lemma~\ref{lem:r1nonpositive}, ``constant'' then means
constant except at these points.
\end{rem}

\subsection{The homogenized equations up to second order}\label{sec:N2}

We now eliminate the fast variable. For a solution of the two-scale
system~\eqref{dy}, we write $\ul{\sigma}$ and $\ul{u}$ for the cell averages
of $\sigma$ and~$u$. They depend on $x$ and~$t$ only, and they are the
unknowns of the homogenized equations; functions without an overline may still
depend on~$y$. Averaging~\eqref{epsilon-series} term by term gives
\begin{subequations} \label{underlinedseries}
\begin{align}
    \ul{\sigma}(x,t)&=\ul{\sigma}_{0}(x,t)+\varepsilon \ul{\sigma}_{1}(x,t)+\varepsilon^2 \ul{\sigma}_{2}(x,t)+\cdots,\label{underlinedsigmaseries}\\
    \ul{u}(x,t)&=\ul{u}_{0}(x,t)+\varepsilon \ul{u}_{1}(x,t)+\varepsilon^2 \ul{u}_{2}(x,t)+\cdots.\label{underlineduseries}
\end{align}
\end{subequations}

We substitute the expansions~\eqref{epsilon-series} into~\eqref{dy} and
collect the terms with equal powers of~$\varepsilon$. On the one hand, the only negative power,
$\varepsilon^{-1}$, gives $\pd_y u_0=0=\pd_y\sigma_0$, so the leading terms
do not depend on the fast variable:
\begin{subequations}\label{basicrecursioninitialconditions}
  \begin{empheq}[left=\empheqlbrace]{align}
   u_0  &  = \ul{u}_0, \\
   \sigma_0 &  =  \ul{\sigma}_0.
  \end{empheq}
\end{subequations}
On the other hand, for every integer $q\ge1$, the power $\varepsilon^{q-1}$ gives
\begin{subequations} \label{collection}
\begin{align}
    \pd_y u_q & = L\, \pdt \sigma_{q-1} - \pdx u_{q-1}, \\
    \pd_y \sigma_q & = \rho\, \pdt u_{q-1} - \pdx \sigma_{q-1}.
\end{align}
\end{subequations}

We solve these equations order by order, using two facts. First, by the
fundamental theorem of calculus, the derivative $\pd_y f$ of a $1$-periodic, absolutely continuous
function~$f$ has zero average, so averaging~\eqref{collection} over a cell
removes $u_q$ and~$\sigma_q$ and leaves an equation for the terms of the
previous order:
\begin{subequations}\label{eq:avgcollection}
\begin{align}
  \avg{L\,\pdt\sigma_{q-1}}-\pdx\ul{u}_{q-1}&=0,\\
  \avg{\rho\,\pdt u_{q-1}}-\pdx\ul{\sigma}_{q-1}&=0.
\end{align}
\end{subequations}
Second, for a $1$-periodic, absolutely continuous function~$f$, the function $f$ itself is an
antiderivative of~$\pd_y f$, so $\db{\pd_y f}=f-\ol{f}$ (see also
Proposition~\ref{dbofdy}). Applying the double bracket
to~\eqref{collection}, we can therefore express $u_q$ and~$\sigma_q$ through
their averages and the terms of the previous order. This gives the
\emph{basic recursion}
\begin{subequations}\label{basicrecursion}
  \begin{empheq}[left=\empheqlbrace]{align}
    u_q  &  = \ul{u}_q + \db{L\,\pdt \sigma_{q-1}} - \db{\pdx u_{q-1}}, \label{uq}\\
    \sigma_q &  =  \ul{\sigma}_q + \db{\rho\, \pdt u_{q-1}} - \db{\pdx \sigma_{q-1}}, \label{sq}
  \end{empheq}
\end{subequations}
which starts from~\eqref{basicrecursioninitialconditions}.
The terms $u_q$ and~$\sigma_q$ with $q\ge1$ are called \emph{correctors}:
the leading terms $u_0=\ul{u}_0$ and $\sigma_0=\ul{\sigma}_0$ do not depend
on the position within a cell, and the correctors add, order by order, the
variations within each cell. (The name is also used for the cell functions
that multiply derivatives of the averaged fields, such as $\db{L}$
and~$\db{\rho}$ below.)

The averaged equations~\eqref{eq:avgcollection} and the basic
recursion~\eqref{basicrecursion} are used independently of each other. At each step~$q$, the terms $u_{q-1}$ and~$\sigma_{q-1}$ are already
expressed through averages (by~\eqref{basicrecursioninitialconditions}
for $q=1$, and by the previous step otherwise); inserting them into the former gives an equation for the
averages $\ul{\sigma}_{q-1}$ and~$\ul{u}_{q-1}$, and inserting them into the
latter gives the next correctors $u_q$ and~$\sigma_q$.

For $q=1$, the terms $\sigma_0$ and $u_0$ do not depend on~$y$,
so~\eqref{eq:avgcollection} is the averaged system for the leading terms,
\begin{subequations}\label{eq:avg-q1}
\begin{align}
  \ol{L}\,\pdt\ul{\sigma}_0-\pdx\ul{u}_0&=0,\\
  \ol{\rho}\,\pdt\ul{u}_0-\pdx\ul{\sigma}_0&=0,
\end{align}
\end{subequations}
and since functions of $x$ and~$t$ alone can be taken outside the double
bracket, and their double bracket vanishes, the basic recursion gives the
first correctors
\[
  u_1=\ul{u}_1+\db{L}\,\pdt\ul{\sigma}_0,\qquad
  \sigma_1=\ul{\sigma}_1+\db{\rho}\,\pdt\ul{u}_0 .
\]
For $q=2$, inserting the first correctors into~\eqref{eq:avgcollection} gives
\begin{subequations}\label{eq:avg-q2}
\begin{align}
  \ol{L}\,\pdt\ul{\sigma}_1+\avg{\db{\rho}L}\,\pdt^{\,2}\ul{u}_0-\pdx\ul{u}_1&=0,\\
  \ol{\rho}\,\pdt\ul{u}_1+\avg{\db{L}\rho}\,\pdt^{\,2}\ul{\sigma}_0-\pdx\ul{\sigma}_1&=0,
\end{align}
\end{subequations}
and inserting them into the basic recursion gives the second correctors
\begin{align*}
  u_2&=\ul{u}_2+\db{L}\,\pdt\ul{\sigma}_1+\db{\db{\rho}L}\,\pdt^{\,2}\ul{u}_0
       -\db{\db{L}}\,\pdx\pdt\ul{\sigma}_0,\\
  \sigma_2&=\ul{\sigma}_2+\db{\rho}\,\pdt\ul{u}_1+\db{\db{L}\rho}\,\pdt^{\,2}\ul{\sigma}_0
       -\db{\db{\rho}}\,\pdx\pdt\ul{u}_0 .
\end{align*}
For $q=3$, inserting the second correctors into~\eqref{eq:avgcollection} gives
\begin{subequations}\label{eq:avg-q3}
\begin{align}
  \ol{L}\,\pdt\ul{\sigma}_2+\avg{\db{\rho}L}\,\pdt^{\,2}\ul{u}_1
   +\avg{\db{\db{L}\rho}L}\,\pdt^{\,3}\ul{\sigma}_0
   -\avg{\db{\db{\rho}}L}\,\pdx\pdt^{\,2}\ul{u}_0-\pdx\ul{u}_2&=0,\\
  \ol{\rho}\,\pdt\ul{u}_2+\avg{\db{L}\rho}\,\pdt^{\,2}\ul{\sigma}_1
   +\avg{\db{\db{\rho}L}\rho}\,\pdt^{\,3}\ul{u}_0
   -\avg{\db{\db{L}}\rho}\,\pdx\pdt^{\,2}\ul{\sigma}_0-\pdx\ul{\sigma}_2&=0 .
\end{align}
\end{subequations}
Here the basic recursion is no longer needed: the third correctors would
enter only the averaged equation for $q=4$, which contributes at
order~$\varepsilon^3$.

Each of the averaged equations~\eqref{eq:avg-q1}--\eqref{eq:avg-q3} involves
only averages, but each describes a single order. To obtain one system for
$\ul{\sigma}$ and~$\ul{u}$, we form the linear combination
\eqref{eq:avg-q1}${}+\varepsilon\,$\eqref{eq:avg-q2}${}+\varepsilon^2\,$\eqref{eq:avg-q3},
separately for the first and for the second equations. Grouping the terms
with equal coefficients, the first equation becomes
\begin{align*}
  &\ol{L}\,\pdt\big(\ul{\sigma}_0+\varepsilon\ul{\sigma}_1+\varepsilon^2\ul{\sigma}_2\big)
   -\pdx\big(\ul{u}_0+\varepsilon\ul{u}_1+\varepsilon^2\ul{u}_2\big)
   +\varepsilon\,\avg{\db{\rho}L}\,\pdt^{\,2}\big(\ul{u}_0+\varepsilon\ul{u}_1\big)\\
  &\qquad+\varepsilon^2\Big(\avg{\db{\db{L}\rho}L}\,\pdt^{\,3}\ul{\sigma}_0
   -\avg{\db{\db{\rho}}L}\,\pdx\pdt^{\,2}\ul{u}_0\Big)=0,
\end{align*}
and the second equation is obtained by exchanging $L\leftrightarrow\rho$
and $\ul{\sigma}_j\leftrightarrow\ul{u}_j$. By~\eqref{underlinedseries}, each sum in parentheses is a partial sum of the
series for $\ul{\sigma}$ or~$\ul{u}$: the partial sums in the leading terms
differ from $\ul{\sigma}$ and~$\ul{u}$ by terms of order~$\varepsilon^3$, the
partial sum multiplied by~$\varepsilon$ by terms of order~$\varepsilon^2$,
and the single terms multiplied by~$\varepsilon^2$ by terms of
order~$\varepsilon$. Replacing each of them by $\ul{\sigma}$
or~$\ul{u}$ therefore changes the linear combination only by terms of
order~$\varepsilon^3$. Hence the averages $\ul{\sigma}$ and~$\ul{u}$ satisfy
the following system up to a remainder $\order(\varepsilon^3)$; discarding
this remainder, we obtain the \emph{homogenized equations of order~$2$}:
\begin{subequations}\label{direct2}
\begin{align}
  \avg{L}\,\pd_t\ul{\sigma}-\pd_x\ul{u} & =
   -\varepsilon\,\avg{\db{\rho}L}\ \pd_t^{\,2}\ul{u}
   +\varepsilon^2\left(\avg{\db{\db{\rho}}L}\ \pd_x\pd_t^{\,2}\ul{u}
   -\avg{\db{\db{L}\rho}L}\ \pd_t^{\,3}\ul{\sigma}\right),\\
  \avg{\rho}\,\pd_t\ul{u}-\pd_x\ul{\sigma} & =
   -\varepsilon\,\avg{\db{L}\rho}\ \pd_t^{\,2}\ul{\sigma}
   +\varepsilon^2\left(\avg{\db{\db{L}}\rho}\ \pd_x\pd_t^{\,2}\ul{\sigma}
   -\avg{\db{\db{\rho}L}\rho}\ \pd_t^{\,3}\ul{u}\right).
\end{align}
\end{subequations}
Combining equations of different orders into a single system in this way is
the step that makes the method \emph{criminal}~\cite{allaire2022crime}. The
same procedure, continued up to $q=N+1$, gives the homogenized equations of
order~$N$; we describe them next, and carry out the general step in
Sections~\ref{sec:basicrecursion} and~\ref{sec:homogenizedequations}.

\begin{rem}[A geometric viewpoint]\label{rem:geometry}
The derivation above has a simple geometric meaning. The $1$-periodic
functions split into the constants and the functions with zero average: the
cell average is the projection onto the constants, and the fluctuating
part~\eqref{fluctpartdef} is the complementary projection. The
derivative~$\pd_y$ maps the $1$-periodic functions onto the functions with
zero average, and its kernel consists of the constants. The double bracket
first projects onto the functions with zero average and then takes the
antiderivative with zero average; on the functions with zero average, it is
the inverse of~$\pd_y$.

At each order, \eqref{collection} is an equation $\pd_y w=f$ for a
$1$-periodic function~$w$ (that is, for $u_q$ or~$\sigma_q$). By the
above, it has a solution if and only if $\ol{f}=0$, and the solution is then
unique up to a function of $x$ and~$t$ alone (the Fredholm alternative
for~$\pd_y$). These two statements
are the averaged equations~\eqref{eq:avgcollection} and the basic
recursion~\eqref{basicrecursion}, respectively, so the splitting of the
derivation into these two kinds of equations is forced.

Two other features are choices. The first is the order of the steps: since
the basic recursion does not use the averaged equations, one may unroll it
completely and average only once, at the end; this is the viewpoint of the
operator form, outlined in Remark~\ref{rem:operatorviewpoint}. The
second is how the free term is fixed: we fix it by its average~$\ul{u}_q$,
which makes the cell averages the unknowns of the homogenized equations.
Fixing it differently, for instance by the value at~$y=0$, gives other
macroscopic unknowns and other homogenized equations, related to ours by a
near-identity transformation in the spirit of
Definition~\ref{dfn:asymptoticequivalence}; see also
Section~\ref{sec:constitutivelaws}.
\end{rem}

\subsection{The homogenized equations of arbitrary order}\label{sec:mainresult-homogenized}

The homogenized equations~\eqref{direct2} are a $2\times2$ system of
constant-coefficient differential equations for the cell averages
$\ul{\sigma}$ and~$\ul{u}$. Before turning to every order~$N$, we read off
what they show.

\begin{ex}[The homogenized equations for $N=2$]\label{ex:direct-N2}
Without the terms of order $\varepsilon$ and~$\varepsilon^2$, the
system~\eqref{direct2} is the averaged system~\eqref{averagedsystemintro},
whose waves all travel with the same speed $1/\sqrt{\ol{L}\,\ol{\rho}}$,
whatever their wavelength. The correction terms make the system
\emph{dispersive}: the speed of a wave now depends on its wavelength, and
as long as the wavelength is large compared with the period, shorter waves
travel more slowly
(Section~\ref{sec:dispersionresults}). The coefficients of these terms are
averages of products of $L$, $\rho$, and their double brackets; they measure
how strongly $L$ and~$\rho$ vary within a cell, and they vanish for a
homogeneous medium. Dispersion, however, is caused only by changes of the
impedance $\sqrt{\rho/L}$. If $\rho/L$ is constant, the correction terms
cancel in the dispersion relation (Remark~\ref{rem:constantimpedance}),
although the individual coefficients of order~$\varepsilon^2$ do not vanish:
for instance, $L=\kappa\rho$ with a constant $\kappa>0$ gives
$\avg{\db{\db{\rho}}L}=-\kappa\,\avg{\db{\rho}^2}$ by
Proposition~\ref{prop:IBP}.

The equations also have a simple structure. First, each power of
$\varepsilon$ comes with one more derivative, so the correction terms are
small for long waves. Second, in the first equation every derivative of
$\ul{\sigma}$ is of odd order in~$t$ ($\pd_t$ and $\pd_t^{\,3}$), and every
derivative of $\ul{u}$ is of even order in~$t$ ($\pd_x$, $\pd_t^{\,2}$ and
$\pd_x\pd_t^{\,2}$); in the second equation, the roles of $\ul{\sigma}$ and
$\ul{u}$ are exchanged. Third, the two equations are mirror images of each
other under the exchange $L\leftrightarrow\rho$,
$\ul{\sigma}\leftrightarrow\ul{u}$ (Remark~\ref{rem:swapsymmetry}), and the
coefficients are linked: integrating by parts (Proposition~\ref{prop:IBP})
gives $\avg{\db{L}\rho}=-\avg{\db{\rho}L}$ and
$\avg{\db{\db{L}}\rho}=\avg{\db{\db{\rho}}L}$, so the coefficients of
$\ul{u}$ in the first equation and of $\ul{\sigma}$ in the second agree at
order~$\varepsilon^2$ and differ by a sign at order~$\varepsilon$. Dropping
the terms of order~$\varepsilon^2$ gives the homogenized equations of
order~$N=1$, and dropping those of order~$\varepsilon$ as well gives the
averaged system~\eqref{averagedsystemintro}.
\end{ex}

Theorem~\ref{thm:homogenized} below shows that this structure persists at
every order. The coefficient of each term of order~$\varepsilon^n$ is a real
constant $\frakC^{f,g}_{n,m}$, where $(f,g)$ is $(L,\rho)$ or $(\rho,L)$,
and $m+1$ is the number of time derivatives in the term. Each such constant
is an explicit finite sum of averages of nested one-dimensional integrals, in
which double brackets, $n$ in total, alternate with multiplications by $L$
and~$\rho$, starting from~$f$. Their precise form is not needed in
Part~\ref{part:results}; to give an impression, the coefficients in the
first equation of~\eqref{direct2} are
\[
  \frakC^{\rho,L}_{1,1}=\avg{\db{\rho}L},\quad
  \frakC^{\rho,L}_{2,1}=\avg{\db{\db{\rho}}L}\quad\text{and}\quad
  \frakC^{L,\rho}_{2,2}=\avg{\db{\db{L}\rho}L}
\]
(those of the second equation follow by exchanging $L$ and~$\rho$). The
general expressions are given in Section~\ref{sec:homogenizedequations};
computing them requires only repeated integration over one cell, and no cell
problems have to be solved recursively.

\begin{thm}[Homogenized equations of arbitrary order]\label{thm:homogenized}
For every non-negative integer $N$, the homogenized equations of order~$N$ of the wave
system~\eqref{wave-equation} are
\begin{equation}\label{homogenized-compact}
  \calm_N(\varepsilon)\begin{bmatrix}\ul{\sigma}\\ \ul{u}\end{bmatrix}=0,
  \qquad\text{with}\qquad
  \calm_N(\varepsilon):=\begin{bmatrix}
    \cala_N(\varepsilon)&\calb_N(\varepsilon)\\
    \calc_N(\varepsilon)&\cald_N(\varepsilon)
  \end{bmatrix},
\end{equation}
where $\cala_N,\dots,\cald_N$ are obtained by discarding all terms of order
higher than~$\varepsilon^N$ from the formal operator power series
\begin{subequations}\label{eq:abcd}
\begin{align}
  \cala(\varepsilon)&:=\ol{L}\,\pdt+\sum_{m\ge1}\varepsilon^{2m}
    \sum_{\ell=1}^{m}\frakC^{L,\rho}_{2m,2\ell}\,\pdx^{2m-2\ell}\,\pdt^{2\ell+1},\\
  \calb(\varepsilon)&:=-\pdx-\sum_{n\ge1}(-\varepsilon)^{n}
    \sum_{1\le\ell\le(n+1)/2}\frakC^{\rho,L}_{n,2\ell-1}\,\pdx^{n+1-2\ell}\,\pdt^{2\ell},\\
  \calc(\varepsilon)&:=-\pdx-\sum_{n\ge1}(-\varepsilon)^{n}
    \sum_{1\le\ell\le(n+1)/2}\frakC^{L,\rho}_{n,2\ell-1}\,\pdx^{n+1-2\ell}\,\pdt^{2\ell},\\
  \cald(\varepsilon)&:=\ol{\rho}\,\pdt+\sum_{m\ge1}\varepsilon^{2m}
    \sum_{\ell=1}^{m}\frakC^{\rho,L}_{2m,2\ell}\,\pdx^{2m-2\ell}\,\pdt^{2\ell+1},
\end{align}
\end{subequations}
and the $\frakC^{f,g}_{n,m}$ are the real constants defined in~\eqref{eq:frakCdef}. Moreover, $\cala$ and $\cald$ are even functions of $\varepsilon$, and $\calb(\varepsilon)=\calc(-\varepsilon)$.
\end{thm}

The theorem is a formal statement: if the expansion of
Assumption~\ref{ass:twoscale} holds, then the cell averages satisfy the
homogenized equations of order~$N$ up to a remainder of
order~$\varepsilon^{N+1}$, as in Section~\ref{sec:N2}. In this sense, the
homogenized equations are consistent with~\eqref{wave-equation} to order~$N$.
We do not prove error estimates between solutions of the homogenized
equations and cell averages of solutions of~\eqref{wave-equation}; see
Section~\ref{sec:conclusions}.
The proof of Theorem~\ref{thm:homogenized} is given at the end of
Section~\ref{sec:homogenizedequations}; it carries out the derivation of
Section~\ref{sec:N2} for every order. The basic recursion is solved in closed
form in Section~\ref{sec:basicrecursion}: each corrector is a sum over the
ways of distributing double brackets between consecutive multiplications by
$L$ or~$\rho$, i.e., over integer compositions
(Lemma~\ref{lem:compositionform}). Inserting the correctors into the averaged
equations and summing over all orders gives Theorem~\ref{mainthm}, which is
Theorem~\ref{thm:homogenized} written out in full. In that form, the diagonal
entries also contain terms of odd order in~$\varepsilon$; these cancel by the
reversal identity~\eqref{reversalidentity}, which also gives the relation
between $\calb$ and~$\calc$ (Lemma~\ref{ABCDparitylemma} and
Corollary~\ref{simplifiedAD}).

\begin{rem}[An operator viewpoint]\label{rem:operatorviewpoint}
Behind these explicit formulae lies a simpler picture. If the two unknowns
are collected in one vector, the wave system~\eqref{wave-equation} becomes a
single equation: a first-order differential operator applied to this vector
vanishes. We call it the \emph{first-order wave operator}, to distinguish it
from the second-order operator $\pd_t^2-c^2\pd_x^2$, which is usually called
the wave operator. For constant coefficients $L$ and~$\rho$, the two are
closely related: composing the first-order wave operator with a suitable
second first-order operator gives $L\rho\,(\pd_t^2-c^2\pd_x^2)$ times the
identity matrix, with $c=1/\sqrt{L\rho}$, much as
$\pd_t^2-c^2\pd_x^2=(\pd_t-c\,\pd_x)(\pd_t+c\,\pd_x)$. For general
variable coefficients, the derivatives also act on the coefficients and this
calculation fails, so the first-order system is the natural object. In the first-order wave operator, the material enters only
through a diagonal matrix containing $L$ and~$\rho$, which multiplies the
time derivative, and the two equations are coupled only through a symmetric
matrix that exchanges the two components, which multiplies the space
derivative.

The basic recursion \eqref{basicrecursion} then consists of repeated applications of one fixed
operator, which is the composition of three simple ones: first the
first-order wave operator is applied, then the two components are exchanged,
and finally the double bracket is taken. Each corrector is obtained from the
previous one by one application of this composition, so the correctors are
the terms of a geometric series in it, applied to the averages. The averaged
equations, in turn, are obtained by applying the first-order wave operator
once more and taking the average. Hence the homogenized operator, i.e., the untruncated
matrix~$\calm(\varepsilon)$ from~\eqref{calmoperatormatrix}, is for all
orders at once the average of the first-order wave operator applied to this
geometric series (see~\eqref{eq:operatorform-M}), and the coefficient
of~$\varepsilon^n$ comes from the $n$-fold composition.

Two consequences can be read off from this picture. First, every correction
term contains at least two time derivatives. In the first of the $n$
compositions, the first-order wave operator acts on the averages; its
space-derivative part produces a function of $x$ and~$t$ alone, whose double
bracket vanishes, so only its time-derivative part survives. The additional
first-order wave operator, applied before averaging, acts on a double
bracket; its space-derivative part produces the derivative of a function
with zero average, so its average vanishes, and again only the
time-derivative part survives. This is why the second index~$m$ of every
coefficient $\frakC^{f,g}_{n,m}$ is at least~$1$, and why the correction
terms in~\eqref{direct2} start with~$\pd_t^{\,2}$. Second, the symmetry
statement of Theorem~\ref{thm:homogenized} follows from two facts alone: both
matrices in the first-order wave operator are symmetric, and the double
bracket changes sign when it is moved from one factor of a cell average to
the other (Proposition~\ref{prop:IBP}). The same picture is also the key to
the comparison with the exact dispersion relation in
Section~\ref{sec:bloch}. Section~\ref{sec:operatorform} makes all of this precise.
\end{rem}

\begin{rem}[Mirror symmetry]\label{rem:mirror}
In terms of the matrix of formal operator power series
\[
  \calm(\varepsilon):=\begin{bmatrix}
    \cala(\varepsilon)&\calb(\varepsilon)\\
    \calc(\varepsilon)&\cald(\varepsilon)
  \end{bmatrix},
\]
the symmetry of Theorem~\ref{thm:homogenized} reads
$\calm(-\varepsilon)=\calm(\varepsilon)^{\top}$, and it has a geometric meaning. Reflecting the cell, i.e., replacing $L(y)$ and $\rho(y)$ by $L(-y)$
and $\rho(-y)$, changes the sign of every double bracket. Since each
coefficient of order~$\varepsilon^n$ contains exactly $n$ double brackets, it
is multiplied by $(-1)^n$, so the homogenized operator of the reflected medium
is $\calm(-\varepsilon)$. The theorem thus states that reflecting the cell
transposes the homogenized operator. In particular, if $L$ and $\rho$ are symmetric about a common point of the
cell (which, after shifting the cell, we may take to be its midpoint), then
$\calm(\varepsilon)$ is an even function of~$\varepsilon$, and all terms of odd
order vanish.
\end{rem}

\section{Dispersion}\label{sec:dispersionresults}

\begin{center}
\fbox{\parbox{0.92\linewidth}{%
\textbf{Notation.} The imaginary unit is denoted by~$\imath$. Plane waves are
written as $e^{\imath(\xi x-\omega t)}$, with wavenumber~$\xi$ and
frequency~$\omega$; on them, $\pdx$ acts as multiplication by $\imath\xi$ and
$\pdt$ as multiplication by $-\imath\omega$.}}
\end{center}

The homogenized equations describe how waves propagate through the effective
medium. Their content is best seen on plane waves. For $N=0$, the homogenized equations are the averaged
system~\eqref{averagedsystemintro}, now as equations for the cell averages,
and give $\omega^2=c_0^2\xi^2$, with the
\emph{long-wave speed} $c_0:=(\ol{L}\,\ol{\rho})^{-1/2}$. The higher-order
terms make the phase speed $c=\omega/\xi$ depend on the wavenumber: the
effective medium is \emph{dispersive}. We describe this by the squared ratio
of the two speeds, $(c/c_0)^2$, as a function of the scaled wavenumber
$\varepsilon\xi$.

\begin{ex}[Dispersion for $N=2$]\label{ex:dispersion-N2}
Substituting a plane wave into the homogenized equations~\eqref{direct2} of
order~$N=2$ gives a homogeneous linear system for its two amplitudes, which has
a non-zero solution only if its determinant vanishes. For the solutions with
$\omega^2\approx c_0^2\xi^2$, this condition reads
\[
  \omega^2=c_0^2\,\xi^2\big(1+r_1\,\varepsilon^2\xi^2\big)
  +\order\big(\varepsilon^4\xi^6\big),
\]
with
\begin{equation}\label{def:r1coeff}
    r_1 := \frac{\avg{L}\left(\gamt\right)+\avg{\rho}\left(\gam\right) + \left(\alp \right)^2}{\avg{L}^2 \avg{\rho}^2} - 2 \frac{\bet}{\avg{L}\avg{\rho}}.
\end{equation}
The terms of order~$\varepsilon$ in~\eqref{direct2} do not change $\omega^2$
at order~$\varepsilon$: they enter only through the square
$\big(\alp\big)^2$, so the first deviation from the non-dispersive relation
$\omega^2=c_0^2\xi^2$ is the term $r_1\varepsilon^2\xi^2$, of order
$\varepsilon^2$. This is a consequence of the symmetry in
Theorem~\ref{thm:homogenized}.
\end{ex}

The theorem below shows that the dispersion of the homogenized equations of
every order is described by a single power series in $\varepsilon^2\xi^2$,
whose first coefficient is the $r_1$ of Example~\ref{ex:dispersion-N2}.

\begin{thm}[Dispersion ratio]\label{thm:dispersionratio}
There is a unique real formal power series
\[
  R(s)=1+\sum_{n\ge1}r_n\,s^n
\]
with the following properties.
\begin{enumerate}
\item A plane wave $e^{\imath(\xi x-\omega t)}$ for which $\omega^2/\xi^2$ is
  a formal power series in $\varepsilon\xi$ tending to $c_0^2$ as
  $\varepsilon\xi\to0$ satisfies the dispersion relation of the
  homogenized equations if and only if
  \begin{equation}\label{eq:dispersionratio-I}
    \omega^2=c_0^2\,\xi^2\,R(\varepsilon^2\xi^2).
  \end{equation}
\item Each coefficient $r_n$ depends only on the terms of the homogenized
  equations up to order~$\varepsilon^{2n}$. In particular, $r_n$ can be
  computed from the homogenized equations of order~$N$ whenever $2n\le N$, and
  $r_1$ is given by~\eqref{def:r1coeff}.
\end{enumerate}
\end{thm}

This is Proposition~\ref{prop:dispersionratio}, proved in
Section~\ref{sec:dispersionratio}. We call $R$ the \emph{dispersion ratio}: by
\eqref{eq:dispersionratio-I}, $R(\varepsilon^2\xi^2)=(c/c_0)^2$ is the squared
ratio of the phase speed of a wave with wavenumber~$\xi$ to the long-wave
speed. Equivalently, these are the plane-wave solutions of the scalar equation
\[
  \pdt^2 \ul{w}=c_0^2\,\pdx^2R(-\varepsilon^2\pdx^2)\,\ul{w},
\]
in which $\ul{w}$ stands for either of the averaged unknowns $\ul{\sigma}$
and~$\ul{u}$: formally, both satisfy this equation. It plays the role of the
classical wave equation for the effective medium
(Section~\ref{sec:dispersionratio}). The condition on $\omega^2/\xi^2$ in Claim 1 of Theorem \ref{thm:dispersionratio}
 selects the physical waves. The homogenized equations of order
$N\ge1$ also admit other plane waves, with $|\omega|$ of order
$1/\varepsilon$; these are artifacts of the truncation
(Remark~\ref{rem:spuriousmodes}). Claim 2  of Theorem \ref{thm:dispersionratio}  says that the coefficients
of $R$ do not change when the order of the homogenized equations is
increased: each new order adds new coefficients but does not modify the
previous ones. 

The dispersion ratio is defined algebraically, from the homogenized equations
alone. A periodic medium also has an exact dispersion relation, which
describes its time-harmonic waves without any expansion in~$\varepsilon$: a
\emph{Bloch wave} with wavenumber~$\xi$ and frequency~$\omega$ is a solution
$(\sigma,u)=e^{-\imath\omega t}\big(\hat\sigma(x),\hat u(x)\big)$
of~\eqref{wave-equation} that is reproduced from cell to cell up to a phase,
$(\hat\sigma,\hat u)(x+\varepsilon)=e^{\imath\varepsilon\xi}(\hat\sigma,\hat u)(x)$.
For long waves, the two descriptions agree.

\begin{thm}[Agreement with the exact dispersion relation]\label{thm:bloch-I}
Let $L$ and $\rho$ be positive, continuous, and $1$-periodic. Then the
dispersion ratio~$R$ has a positive radius of convergence, and there is a
$\delta>0$ such that, for all real $\xi$ and $\omega$ with
$\varepsilon(|\xi|+|\omega|)<\delta$, a Bloch wave with wavenumber~$\xi$ and
frequency~$\omega$ exists if and only if
$\omega^2=c_0^2\,\xi^2R(\varepsilon^2\xi^2)$.
\end{thm}

This is Theorem~\ref{thm:bloch}, proved in Section~\ref{sec:bloch}, where the
exact dispersion relation is written with \textit{Hill's discriminant}. Thus, the
coefficients $r_n$ are the Taylor coefficients of the acoustic branch of the
exact dispersion relation, and the homogenized equations reproduce this
branch to all orders. The reason is that, for a single long wave, the
two-scale ansatz is itself a Bloch wave, and summing the hierarchy of
homogenized equations solves the cell problem exactly. 
Table~\ref{tab:dictionary} in Section~\ref{sec:bloch} summarizes the
correspondence between the two descriptions.
That the two
descriptions should agree was anticipated by Santosa and
Symes~\cite[Remark~3]{santosa1991}; for unit density, agreement at the first
dispersive order, that is, for the coefficient~$r_1$ of the fourth-order
term, was shown by Allaire, Briane, and
Vanninathan~\cite[Section~6]{allaire2016comparison} (see
also~\cite{abdulle2016effective}), and agreement at all orders follows from
the work of Duerinckx, Gloria, and Ruf~\cite[Section~3.3]{duerinckx2024spectral}.

The sign of $r_1$ determines whether, at long wavelengths, shorter waves
travel faster or slower. It is always the same, and it vanishes only in a very special
class of media.

\begin{lem}[Sign of $r_1$]\label{lem:r1nonpositive}
For $r_1$ defined in~\eqref{def:r1coeff}, we have $r_1\le0$, with equality if
and only if $\rho/L$ is constant, i.e., if and only if the impedance
$Z:=\sqrt{\rho/L}$ is constant.
\end{lem}

The proof, which writes $r_1$ as the negative of a weighted variance, is given in Section~\ref{sec:r1}. Thus, near $\xi=0$, the phase speed decreases with the wavenumber: in a
periodic medium, among waves that are long compared with the period, shorter
ones travel more slowly.
This effect is bounded: $r_1>-\tfrac1{12}$ for every medium. The bound is
sharp; it is the value for a chain of point masses connected by massless
springs, which is the limit of a layered medium with infinite impedance
contrast (Proposition~\ref{prop:spectralbounds}).

\begin{rem}[Constant impedance]\label{rem:constantimpedance}
The equality case has a simple physical explanation. Reflections in the medium
are caused by changes of the impedance, so a medium with constant impedance is
reflectionless. In the travel-time coordinate
$\tau(y)=\int_0^y\sqrt{L\rho}$, it is in fact equivalent to a homogeneous
medium: the exact (Bloch) dispersion relation is
$\cos(\varepsilon\xi)=\cos(\varepsilon\omega/c_0)$, whose acoustic branches
are $\omega=\pm c_0\,\xi$, without dispersion and without band gaps, since in
this case
$\int_0^1\sqrt{L\rho}=\ol{\rho}/Z=(\ol{L}\,\ol{\rho})^{1/2}$. Consistently, $r_1=0$, and by Theorem~\ref{thm:bloch-I}, in fact $R\equiv1$:
a medium with constant impedance is non-dispersive at every order of the
homogenized equations, and it is the only such medium
(Corollary~\ref{cor:constantimpedance}). In two dimensions, by contrast, dispersion
occurs even for constant impedance \cite{quezada_dispersion}.
\end{rem}

\begin{rem}[Unit density]\label{rem:unitdensity}
For $\rho\equiv1$, all averages in~\eqref{def:r1coeff} that contain
$\db{\rho}$ vanish, and integrating by parts gives
\[
  r_1=-\frac{\avg{\db{L}^2}}{\ol{L}^{\,2}}=-\avg{\chi^2},
  \qquad \chi:=\frac{\db{L}}{\ol{L}} ,
\]
where $\chi$ is the classical first-order corrector, normalized to zero mean.
Thus $-r_1$ is the variance of the corrector, which agrees with the dispersive
coefficient of the one-dimensional effective equations
in~\cite{abdulle2016effective} and with the formula of Allaire, Briane, and
Vanninathan~\cite{allaire2016comparison}; its sign was proved, in several
dimensions, by Conca, Orive, and Vanninathan~\cite{conca2006burnett}. Lemma~\ref{lem:r1nonpositive} extends this to
variable density: in general, $-r_1$ is the variance of
$\db{L}/\ol{L}-\db{\rho}/\ol{\rho}$ with respect to a positive weight with
average~$1$ (see~\eqref{eq:r1variance} in Section~\ref{sec:r1}).
\end{rem}

\section{A stable form at every order}\label{sec:stableresults}

For $N\ge1$, the homogenized equations contain time derivatives of order
higher than one, and their truncations can be unsuitable as evolution equations: for $N=1$,
they admit plane waves that grow exponentially, at a rate that is unbounded
in the wavenumber, as soon as the term of order~$\varepsilon$ is present
(Remark~\ref{rem:spuriousmodes}). The scalar equation of
Section~\ref{sec:dispersionresults} has a similar defect after truncation. For $N=2$, it reads
$\pdt^2\ul{w}=c_0^2\pdx^2\big(1-r_1\varepsilon^2\pdx^2\big)\ul{w}$, whose plane waves
satisfy $\omega^2=c_0^2\xi^2\big(1+r_1\varepsilon^2\xi^2\big)$; since $r_1<0$
unless the impedance is constant, $\omega^2$ becomes negative for large
wavenumbers (Example~\ref{ex:dispersionratio-N2}). In this section we show
that, at every order, the homogenized equations can be replaced by a system
that is equivalent to them up to the retained order and has none of these
defects. 

\begin{rem}[Three kinds of unknowns]\label{rem:threeunknowns} From now on, three pairs of unknowns appear. First, $\sigma$ and~$u$ denote the solution of the heterogeneous problem~\eqref{wave-equation}; they vary on the scale~$\varepsilon$, and computing them requires resolving this scale. Second, $\ol{\sigma}$ and~$\ol{u}$ denote their cell averages (Section~\ref{sec:N2}); they vary only on the macroscopic scale and are the unknowns of the homogenized equations of Theorem~\ref{thm:homogenized}, which they satisfy formally, up to a remainder of order~$\varepsilon^{N+1}$. Third, $\stb{\sigma}$ and~$\stb{u}$ denote the solution of the stable system~\eqref{eq:stableform-I} below; these are the quantities that are computed. Up to the retained order, $\stb{u}$ approximates~$\ol{u}$, and $\stb{\sigma}$ approximates~$\ol{\sigma}$ after an explicit near-identity transformation (Claim~3 of Theorem~\ref{thm:stableform}). Solutions of truncated homogenized equations, such as $\ul{w}$ above, are also written with an overline, but they need not be close to cell averages of solutions of~\eqref{wave-equation}, since these truncated equations can be ill-posed. \end{rem}

We first make precise the two requirements on this system: asymptotic
equivalence and stability.

\begin{dfn}[Asymptotic equivalence]\label{dfn:asymptoticequivalence}
Two linear systems of partial differential equations with constant
coefficients, for unknowns $V$ and $W$, are \emph{asymptotically equivalent
to order~$N$} if there is a near-identity transformation
$V=\Tmap(\varepsilon\pdx)\,W$, where $\Tmap$ is a matrix of polynomials with
$\Tmap(0)=I$, such that the following holds for smooth solutions whose
derivatives are bounded independently of~$\varepsilon$: if $W$ solves the
second system, then $V$ satisfies the first system up to a residual of
order~$\varepsilon^{N+1}$; conversely, if $V$ solves the first system, then
$W=\Tmap^{[-1]}(\varepsilon\pdx)\,V$ satisfies the second system up to a
residual of the same order, where $\Tmap^{[-1]}$ denotes the Taylor
polynomial of degree~$N$ of~$\Tmap^{-1}$. Here a \emph{residual of
order~$\varepsilon^{N+1}$} is $\varepsilon^{N+1}$ times a fixed finite linear
combination of derivatives of the solution, with coefficients bounded
independently of~$\varepsilon$.
\end{dfn}

This notion is in the spirit of the families of Boussinesq systems
in~\cite{bona2002boussinesq}, which agree up to the retained order and are
related by near-identity transformations, and of the families of effective
equations in~\cite{abdulle2020effective}. Here ``near-identity'' means that $\Tmap(\varepsilon\pdx)W=W+\order(\varepsilon)$
for every $W$ whose derivatives are bounded independently of~$\varepsilon$;
on plane waves, $\Tmap$ acts as multiplication by $\Tmap(\imath\varepsilon\xi)$,
which is close to~$I$ only for wavelengths much longer than the period.

\begin{dfn}[Stability]\label{dfn:stability}
A linear evolution system with constant coefficients, posed on the real line
or on a periodic interval, is \emph{stable} if, for every $k\ge0$, its
initial value problem is well posed in the Sobolev space~$H^k$ and its
solutions are bounded in time, i.e.,
$\|W(t)\|_{H^k}\le C\,\|W(0)\|_{H^k}$ for all $t$, with a constant $C$
independent of $t$ and of the initial data.
\end{dfn}

For well-posedness of constant-coefficient problems, see,
e.g.,~\cite{gustafsson2013time}. Well-posedness alone allows solutions to
grow like $e^{\alpha t}$; the uniform bound in time is a stronger
requirement, which is natural for the long times considered here.

Our construction keeps the structure of the original
system~\eqref{wave-equation}: one time derivative in each equation, with the
stress equation driven by the velocity and vice versa. The medium enters only
through two operators acting on the time derivatives, which are mirror images
of each other:
\begin{equation}\label{eq:stableform-I}
  F(\varepsilon\pdx)\,\pdt\stb{\sigma}=\Lbarinv\pdx\stb{u},\qquad
  F(-\varepsilon\pdx)\,\pdt\stb{u}=\rbarinv\pdx\stb{\sigma},
\end{equation}
with a real polynomial $F$ satisfying $F(0)=1$. We write $\stb{\sigma}$ and
$\stb{u}$ for the unknowns, to distinguish them from the averages
$\ul{\sigma}$ and $\ul{u}$; the two pairs are closely related but do not
coincide in general. Plane waves of~\eqref{eq:stableform-I} satisfy
$\omega^2\,|F(\imath\varepsilon\xi)|^2=c_0^2\xi^2$, so $\omega$ is real for
every real wavenumber, and finite as long as $F$ has no zeros on the
imaginary axis. Comparing with Theorem~\ref{thm:dispersionratio}, the system
reproduces the dispersion ratio if $|F(\imath\varepsilon\xi)|^2$ approximates
$1/R(\varepsilon^2\xi^2)=(c_0/c)^2$. Thus $|F(\imath\varepsilon\xi)|$ plays
the role of the slowness of a wave, relative to the long-wave speed, and $F$
is obtained by taking a square root of $1/R$.

\begin{ex}[The stable system for $N=2$]\label{ex:stable-N2-I}
Since $1/R(\varepsilon^2\xi^2)=1-r_1\varepsilon^2\xi^2+\order(\varepsilon^4\xi^4)$,
we take $F=F_2$ in~\eqref{eq:stableform-I}, where $F_2(z):=1+\tfrac{r_1}{2}z^2$
is obtained by truncating the square root of $1/R$ after its term of
order~$z^2$; indeed,
$F_2(\imath\varepsilon\xi)^2=\big(1-\tfrac{r_1}{2}\varepsilon^2\xi^2\big)^2$
agrees with $1/R$ up to order $\varepsilon^2\xi^2$. The resulting system
\[
  \Big(1+\tfrac{r_1}{2}\varepsilon^2\pdx^2\Big)\pdt\stb{\sigma}=\Lbarinv\pdx\stb{u},
  \qquad
  \Big(1+\tfrac{r_1}{2}\varepsilon^2\pdx^2\Big)\pdt\stb{u}=\rbarinv\pdx\stb{\sigma}
\]
is a first-order analogue of the Benjamin--Bona--Mahony form
\cite{benjamin1972model} of the Boussinesq equation. Its plane waves satisfy
$\omega=\pm c_0\xi\big/\big(1-\tfrac{r_1}{2}\varepsilon^2\xi^2\big)$, which is
real for all real~$\xi$, because $r_1\le0$ (Lemma~\ref{lem:r1nonpositive}).
If $r_1=0$, i.e., for constant impedance, then $F_2\equiv1$ and the system
reduces to the averaged system~\eqref{averagedsystemintro}, as it should
(Remark~\ref{rem:constantimpedance}); in the rest of this example, we assume
$r_1<0$.
The energy
\[
  \cale=\tfrac12\int\Big(\ol{L}\,\stb{\sigma}^2+\ol{\rho}\,\stb{u}^2\Big)\,dx
\]
is conserved, and so is
$\tfrac12\int\big(\ol{L}\,(\stb{\sigma}^2-\tfrac{r_1}{2}\varepsilon^2(\pdx\stb{\sigma})^2)
+\ol{\rho}\,(\stb{u}^2-\tfrac{r_1}{2}\varepsilon^2(\pdx\stb{u})^2)\big)\,dx$.
The system contains no terms of order~$\varepsilon$, whereas the homogenized
equations~\eqref{direct2} do. This difference is absorbed by the variables:
the averages are recovered as
\[
  \ul{\sigma}=\stb{\sigma}-\frac{\alp}{\ol{L}\,\ol{\rho}}\,\varepsilon\pdx\stb{\sigma}
  +\order(\varepsilon^2),\qquad \ul{u}=\stb{u}
\]
(Example~\ref{ex:reconstruction-N2} gives the term of order~$\varepsilon^2$). As for the Benjamin--Bona--Mahony equation, the frequency stays bounded,
$|\omega|\le c_0/(\varepsilon\sqrt{-2r_1})$, and tends to zero as
$|\xi|\to\infty$: short waves do not grow but propagate slowly. Hence no
filtering of high wavenumbers is needed, in contrast to the approach
of~\cite{allaire2022crime}, where the ill-posed high-order homogenized equations
are combined with a Fourier cutoff and the Boussinesq trick is mentioned as the
classical alternative.
\end{ex}

For general~$N$, the square root of $1/R$ is taken as a truncated power
series. Since $R(0)=1$, the series
\[
  G(s):=R(s)^{-1/2}=1+\sum_{n\ge1}g_n\,s^n
\]
is a well-defined real formal power series. We denote by
$G_N(s):=1+\sum_{1\le n\le N/2}g_n\,s^n$ its truncation that keeps all terms
up to order~$\varepsilon^N$ when $s=\varepsilon^2\xi^2$, i.e., the terms with
$2n\le N$. For $N=2$, $G_2(s)=1-\tfrac{r_1}{2}s$, and $F_2(z)=G_2(-z^2)$ is
the polynomial of Example~\ref{ex:stable-N2-I}.

\begin{thm}[Stable form of arbitrary order]\label{thm:stableform}
Let $N\ge0$, let $N'$ be the smallest odd integer larger than~$N$, and let
\[
  F_N(z):=G_N(-z^2)+\delta\,z^{N'},
\]
where $\delta\ge0$, and $\delta>0$ if $G_N$ has a zero on $[0,\infty)$. Then
system~\eqref{eq:stableform-I} with $F=F_N$ has the following properties.
\begin{enumerate}
\item It is stable. Its plane waves satisfy
  $\omega=\pm c_0\,\xi/|F_N(\imath\varepsilon\xi)|$, which is real and finite
  for every real~$\xi$, and it conserves the energy
  $\cale=\tfrac12\int\big(\ol{L}\,\stb{\sigma}^2+\ol{\rho}\,\stb{u}^2\big)\,dx$.
\item It reproduces the dispersion ratio up to the retained order:
  $\omega^2/(c_0^2\xi^2)=R(\varepsilon^2\xi^2)+\order\big((\varepsilon\xi)^{N+1}\big)$,
  and even $\order\big((\varepsilon\xi)^{N+2}\big)$ for even~$N$, since both
  sides are even in~$\xi$.
\item It is asymptotically equivalent to order~$N$ to the homogenized
  equations of order~$N$, via the transformation
  $\ul{\sigma}=T_N(\varepsilon\pdx)\,\stb{\sigma}$, $\ul{u}=\stb{u}$, where
  $T_N$ is an explicit real polynomial of degree at most~$N$ with $T_N(0)=1$.
\end{enumerate}
The safeguard term $\delta z^{N'}$ is never needed for $N\le3$, i.e., one may
take $\delta=0$.
\end{thm}

The theorem combines Lemma~\ref{lem:spectralfactor},
Theorem~\ref{thm:stablesystem} and Proposition~\ref{prop:reconstruction},
which are proved in Sections~\ref{sec:spectralfactor}--\ref{sec:constitutivelaws}.
The three claims correspond to three requirements on an effective model:
stability, accuracy, and a clear meaning of the unknowns.
The first claim holds for every real polynomial without zeros on the imaginary
axis: since the two operators in~\eqref{eq:stableform-I} are mirror images of
each other, the system conserves an energy of the same form as the original
system, and each Fourier mode keeps its energy. As in Example~\ref{ex:stable-N2-I}, neither a filtering of high
wavenumbers nor a tuning parameter is needed.
The second claim fixes $F_N$ by the dispersion ratio alone, apart from the
safeguard term, whose coefficient $\delta$ may be any positive number when
it is needed (Remark~\ref{rem:safeguard-I}). The third claim
says what the unknowns represent: up to the retained order, $\stb{u}$ is the
average velocity, and $\stb{\sigma}$ is the average stress after an explicit
near-identity transformation, which starts with the term
$-\frac{\alp}{\ol{L}\,\ol{\rho}}\,\varepsilon\pdx$ of
Example~\ref{ex:stable-N2-I}. To first order, this transformation is a shift
of the stress by a distance of order~$\varepsilon$; the shift vanishes when $L$
and $\rho$ are symmetric about a common point of the cell
(Remark~\ref{rem:mirrorgauge}).

\begin{rem}[The safeguard term]\label{rem:safeguard-I}
The odd term $\delta z^{N'}$ lies beyond the retained order and does not
affect the accuracy; it only guarantees that $F_N$ has no zeros on the
imaginary axis. In all media that we tested, several thousand layered and
smooth ones, it was not needed for $N\le9$, and where it was needed for larger
$N$, the zeros of $G_N(-z^2)$ lay outside the first Brillouin zone, i.e., in a
regime in which the homogenized equations are not meaningful anyway
(Remark~\ref{rem:safeguard}). For $N\in\{4,5\}$, it is never needed if
Conjecture~\ref{conj:r2bound} holds.
\end{rem}

\section{Numerical experiments}\label{sec:numerics}

In this section, we test the predictions of
Sections~\ref{sec:dispersionresults} and~\ref{sec:stableresults} against the
exact dispersion relation of the heterogeneous problem~\eqref{wave-equation}
and against its solutions. We first check that the explicit coefficients of
Theorem~\ref{thm:homogenized} give the Taylor coefficients of the exact
dispersion relation, as Theorem~\ref{thm:bloch-I} states
(Section~\ref{sec:numerics-setup}), and the stability and accuracy of the
stable systems for plane waves, Claims~1 and~2 of
Theorem~\ref{thm:stableform} (Section~\ref{sec:numerics-dispersion}).
Claim~2 also suggests how long the stable systems remain accurate. For
even~$N$, the stable system of order~$N$ reproduces the squared phase speed of
a Fourier mode with wavenumber~$\xi$ up to a relative error of order
$(\varepsilon\xi)^{N+2}$, so after a time~$t$ the phase of this mode is wrong
by an amount of order $c_0\,\xi\,(\varepsilon\xi)^{N+2}\,t$. For initial data
that do not depend on~$\varepsilon$, the error should therefore grow like
$\varepsilon^{N+2}t$; we test this by solving the heterogeneous problem with
the same initial data for several values of~$\varepsilon$
(Section~\ref{sec:numerics-longtime}). Finally, we test Claim~3, which says how
the average stress is recovered from the stable variables
(Section~\ref{sec:numerics-stress}), and we compare the stable systems with the
effective equations of~\cite{abdulle2020effective}
(Section~\ref{sec:numerics-ap}).
Code to reproduce all the experiments can be found at \url{https://github.com/ketch/2026_linear_wave_homogenization_RR}.

\subsection{Media and reference solutions}\label{sec:numerics-setup}

We use three media. Our main example is a medium in which both coefficients
vary smoothly and the cell has no symmetry,
\[
  L(y)=e^{1.5\sin(2\pi y)},\qquad \rho(y)=e^{1.5\cos(2\pi y+0.5)},
\]
with $c_0\approx0.607$. Since $\alp\neq0$ for this medium, every term of the
theory is present: the homogenized equations contain terms of odd order
in~$\varepsilon$, and the stress variable of the stable system differs from the
average stress at first order (see Example~\ref{ex:stable-N2-I}). The second
medium consists of two layers of equal thickness, with $(L,\rho)=(1,1)$ and
$(\tfrac14,8)$; its coefficients are discontinuous
(Remark~\ref{rem:regularity}). The third is the benchmark
of~\cite{abdulle2020effective}, with $\rho=1$ and
$L=1/\big(\sqrt2-\cos(2\pi y)\big)$. The cells of the last two media are
symmetric, so for them $\alp=0$ and all terms of odd order vanish
(Remark~\ref{rem:mirror}).

Table~\ref{tab:rn} lists the first four coefficients of the dispersion ratio
of these media. We computed them in two independent ways: from the explicit
formulae of Theorem~\ref{thm:homogenized}, through the normal form of
Proposition~\ref{prop:normalform}, and as the Taylor coefficients of the
acoustic branch of the exact dispersion relation, computed from Bloch waves as
described below. The two calculations agree
to at least twelve significant digits. 
In all three media,
$g_1,\dots,g_4>0$, so by Lemma~\ref{lem:spectralfactor} the safeguard term of
Theorem~\ref{thm:stableform} is not needed for $N\le9$; we take $\delta=0$.

\begin{table}[t]
\centering
\small
\begin{tabular}{lrrrrc}
\hline
 medium & $r_1$ & $r_2$ & $r_3$ & $r_4$ & rel.\ difference\\
\hline
 smooth & $-4.5693\cdot10^{-2}$ & $-1.2242\cdot10^{-3}$ & $1.8457\cdot10^{-5}$ & $3.8365\cdot10^{-6}$ & $<10^{-14}$\\
 two layers & $-3.9547\cdot10^{-2}$ & $-1.4419\cdot10^{-3}$ & $-1.0647\cdot10^{-5}$ & $3.1881\cdot10^{-6}$ & $<10^{-12}$\\
 benchmark of~\cite{abdulle2020effective} & $-9.0963\cdot10^{-3}$ & $-7.8725\cdot10^{-4}$ & $-6.4353\cdot10^{-5}$ & $-4.9105\cdot10^{-6}$ & $<10^{-15}$\\
\hline
\end{tabular}
\caption{The coefficients $r_1,\dots,r_4$ of the dispersion ratio of the three
media, computed from the explicit formulae of Theorem~\ref{thm:homogenized}.
The last column gives the largest relative difference from the Taylor
coefficients of the exact acoustic branch.}
\label{tab:rn}
\end{table}

\paragraph{Reference solutions.} We solve the heterogeneous
problem~\eqref{wave-equation} on a periodic interval whose length is a
multiple of~$\varepsilon$. The periodic coefficients couple a Fourier mode
with wavenumber~$\xi$ only to the modes with wavenumbers
$\xi+2\pi n/\varepsilon$, $n\in\mathbb Z$. We therefore write
\[
  \sigma(x,t)=\sum_{\xi}\sum_{n\in\mathbb Z}\hat\sigma_n(\xi,t)\,
    e^{\imath(\xi+2\pi n/\varepsilon)x},\qquad
  u(x,t)=\sum_{\xi}\sum_{n\in\mathbb Z}\hat u_n(\xi,t)\,
    e^{\imath(\xi+2\pi n/\varepsilon)x},
\]
where $\xi$ runs over the wavenumbers of the periodic interval that lie in the
first Brillouin zone $-\pi/\varepsilon<\xi\le\pi/\varepsilon$. With the Fourier
coefficients $\hat L_m$ and $\hat\rho_m$ of $L$ and~$\rho$ on the unit cell,
system~\eqref{wave-equation} decouples into one system for each~$\xi$:
\begin{equation}\label{eq:blochblocks}
  \sum_{m\in\mathbb Z}\hat L_{n-m}\,\pdt\hat\sigma_m
    =\imath\Big(\xi+\frac{2\pi n}{\varepsilon}\Big)\hat u_n,\qquad
  \sum_{m\in\mathbb Z}\hat\rho_{n-m}\,\pdt\hat u_m
    =\imath\Big(\xi+\frac{2\pi n}{\varepsilon}\Big)\hat\sigma_n,
  \qquad n\in\mathbb Z .
\end{equation}
We truncate it to $|n|\le K$. With the vectors
$\hat{\bm\sigma}:=(\hat\sigma_n)_{|n|\le K}$ and
$\hat{\bm u}:=(\hat u_n)_{|n|\le K}$, the Toeplitz matrices
$\bm L:=(\hat L_{n-m})_{|n|,|m|\le K}$ and
$\bm\rho:=(\hat\rho_{n-m})_{|n|,|m|\le K}$, and the diagonal matrix
$\Lambda:=\operatorname{diag}\big(\xi+2\pi n/\varepsilon\big)_{|n|\le K}$, the
truncated system reads
\[
  \begin{bmatrix}\bm L&0\\0&\bm\rho\end{bmatrix}
  \pdt\begin{bmatrix}\hat{\bm\sigma}\\ \hat{\bm u}\end{bmatrix}
  =\imath\begin{bmatrix}0&\Lambda\\ \Lambda&0\end{bmatrix}
  \begin{bmatrix}\hat{\bm\sigma}\\ \hat{\bm u}\end{bmatrix}.
\]
Since $L$ and $\rho$ are real and positive, the matrix on the left is
Hermitian and positive definite, and the matrix on the right is real and
symmetric. The truncated system is therefore solved exactly in time through a
generalized Hermitian eigenvalue problem. Its eigenvalues are the frequencies
of the Bloch waves with wavenumber~$\xi$; the two of smallest modulus,
$\pm\omega_B(\xi)$, belong to the acoustic branch. Since there is no time
stepping, the cost of a solution does not depend on~$t$.

The cell average of the heterogeneous solution is the component with $n=0$,
\[
  \ul{u}(x,t):=\sum_{\xi}\hat u_0(\xi,t)\,e^{\imath\xi x},
\]
and likewise for~$\ul{\sigma}$. For a single Bloch wave, $e^{\imath\xi x}$
times a $1$-periodic function of the fast variable $y=x/\varepsilon$, this is
the average over~$y$, as in Section~\ref{sec:N2}.

Unless stated otherwise, we use \emph{prepared} initial data: the
heterogeneous solution consists of acoustic Bloch waves only, and its cell
averages at $t=0$ are $\ul{\sigma}=0$ and $\ul{u}=e^{-x^2}$. With the Fourier
coefficients $a_\xi$ of $e^{-x^2}$, the cell average of the velocity is then
\[
  \ul{u}(x,t)=\sum_\xi a_\xi\cos\big(\omega_B(\xi)\,t\big)\,e^{\imath\xi x},
\]
and $\ul{\sigma}$ follows from the ratio of the cell averages of $\sigma$
and~$u$ in the acoustic Bloch wave. By Claim~3 of
Theorem~\ref{thm:stableform}, the corresponding initial data of the stable
system~\eqref{eq:stableform-I} are $\stb{\sigma}=0$ and $\stb{u}=e^{-x^2}$, and
by Claim~1, its velocity is
\[
  \stb{u}(x,t)=\sum_\xi a_\xi\cos\big(\omega_N(\xi)\,t\big)\,e^{\imath\xi x},
  \qquad \omega_N(\xi):=\frac{c_0\,\xi}{|F_N(\imath\varepsilon\xi)|}.
\]
Thus the error of $\stb{u}$ is caused only by the difference between the two
frequencies. In Section~\ref{sec:numerics-unprepared}, we use instead the
initial data $u(x,0)=e^{-x^2}$ and $\sigma(x,0)=0$ for the heterogeneous
problem itself.

For the smooth medium, we take $K=24$. For the prepared data, which need only
the acoustic branch, we computed $\omega_B$ and the cell averages of the
acoustic Bloch wave in $40$-digit arithmetic with $K=16$; changing $K$ to $20$
changes $\omega_B$ by less than $10^{-35}$ in relative terms. For the layered
medium, whose Fourier coefficients decay slowly, we compute the acoustic
Bloch waves exactly with transfer matrices, i.e., from Hill's discriminant
(Section~\ref{sec:bloch}). In all experiments below, the errors of the
reference solutions are smaller than the errors we report by several orders of
magnitude.

\subsection{Dispersion}\label{sec:numerics-dispersion}

\begin{figure}[t]
\centering
\includegraphics[width=\linewidth]{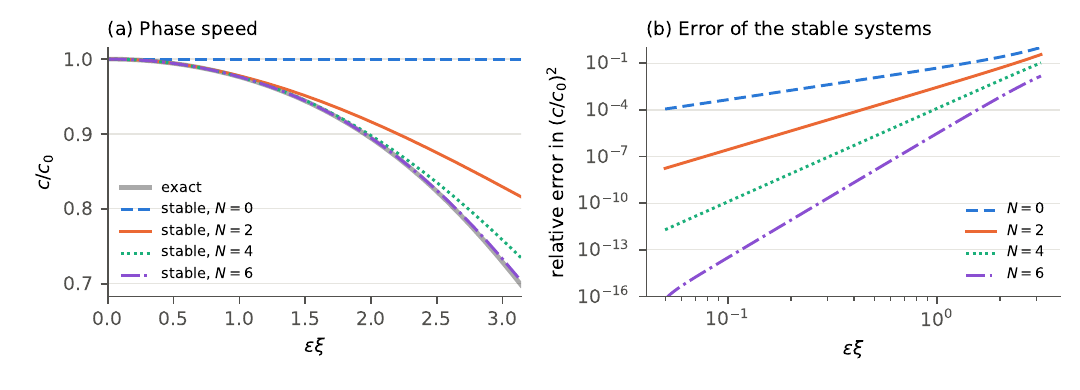}
\caption{Dispersion for the smooth medium. (a)~Phase speed $c=\omega/\xi$,
relative to the long-wave speed~$c_0$, of the acoustic branch of the exact
dispersion relation of~\eqref{wave-equation} (Theorem~\ref{thm:bloch-I}) and of
plane waves of the stable systems~\eqref{eq:stableform-I} with $F=F_N$,
$N=0,2,4,6$ (Theorem~\ref{thm:stableform}), for which
$c/c_0=1/|F_N(\imath\varepsilon\xi)|$, over the first Brillouin zone.
(b)~Relative error of $(c/c_0)^2$ of the stable systems; the slopes
are~$N+2$.}
\label{fig:dispersion}
\end{figure}

Figure~\ref{fig:dispersion}(a) compares the phase speeds of the stable
systems~\eqref{eq:stableform-I} with $F=F_N$,
$\omega_N(\xi)/\xi=c_0/|F_N(\imath\varepsilon\xi)|$ (Claim~1 of
Theorem~\ref{thm:stableform}), with the phase speed $\omega_B(\xi)/\xi$ of the
acoustic Bloch waves (Section~\ref{sec:numerics-setup}) for the smooth medium,
over the whole first Brillouin zone. The discrepancy decreases with~$N$: at
the edge $\varepsilon\xi=\pi$ of the zone, the relative error of $(c/c_0)^2$ is
$1.05$, $0.37$, $0.11$ and $0.015$ for $N=0$, $2$, $4$ and~$6$. For long waves,
$(c/c_0)^2$ is the dispersion ratio $R(\varepsilon^2\xi^2)$
of~\eqref{eq:dispersionratio-I} (Theorem~\ref{thm:bloch-I}), and the error
decreases like $(\varepsilon\xi)^{N+2}$, as stated in Claim~2 of
Theorem~\ref{thm:stableform}: on $0.1<\varepsilon\xi<0.4$, the fitted slopes in
Figure~\ref{fig:dispersion}(b) are $2.007$, $4.002$, $6.000$ and $7.997$. The
two-layer medium (Section~\ref{sec:numerics-setup}) gives the same slopes, and
errors that differ from those of the smooth medium by less than a factor
of~$1.5$ at $\varepsilon\xi=1$.

\begin{figure}[t]
\centering
\includegraphics[width=0.55\linewidth]{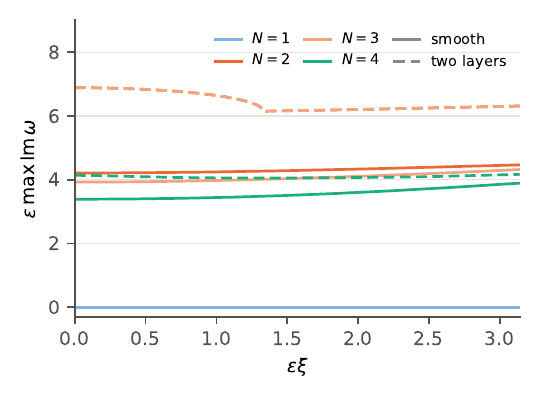}
\caption{Growth rates of plane waves of the truncated homogenized
equations~\eqref{homogenized-compact} of orders $N=1,\dots,4$: the largest
imaginary part of the roots~$\omega$ of $\det\calm_N$ at each wavenumber,
multiplied by~$\varepsilon$, for the smooth medium (solid) and the two-layer
medium (dashed). For the two-layer medium, the curves for $N=2$ and~$3$
coincide, since all terms of odd order vanish. The stable
systems~\eqref{eq:stableform-I}, by contrast, have real frequencies at every
wavenumber (Claim~1 of Theorem~\ref{thm:stableform}).}
\label{fig:growth}
\end{figure}

The truncated homogenized equations~\eqref{homogenized-compact} of
Theorem~\ref{thm:homogenized} behave very differently. Figure~\ref{fig:growth}
shows, for each wavenumber, the largest imaginary part of the roots~$\omega$ of
$\det\calm_N$, i.e., the largest growth rate of their plane waves
$e^{\imath(\xi x-\omega t)}$ (Section~\ref{sec:dispersionresults}). For $N=1$,
all roots are real in the first Brillouin zone: for the smooth medium, the
spurious roots become complex only for
$\varepsilon\xi>\ol{L}\,\ol{\rho}/(2|\alp|)\approx5.3$
(Remark~\ref{rem:spuriousmodes}), and for the two-layer medium, whose cell is
symmetric, $\alp=0$ (Remark~\ref{rem:mirror}), and there are none. For $N=2$, $3$ and~$4$, however, every wavenumber has
a root with an imaginary part between $3.3/\varepsilon$ and $4.5/\varepsilon$
for the smooth medium and between $4.0/\varepsilon$ and $6.9/\varepsilon$ for
the two-layer medium, including the longest waves. For $N=2$,
Remark~\ref{rem:spuriousmodes} shows that this happens in every medium that is
not homogeneous, and gives the growth rate at $\xi=0$: $4.209/\varepsilon$ for
the smooth medium and $6.885/\varepsilon$ for the two-layer medium, in
agreement with the computed roots. Since this growth occurs at all
wavenumbers, a filter of high wavenumbers does not remove it, and for these
media, the truncated homogenized equations of orders $2$, $3$ and~$4$ cannot
be used as evolution equations.

\subsection{Long times}\label{sec:numerics-longtime}

\begin{figure}
\centering
\includegraphics[width=\linewidth]{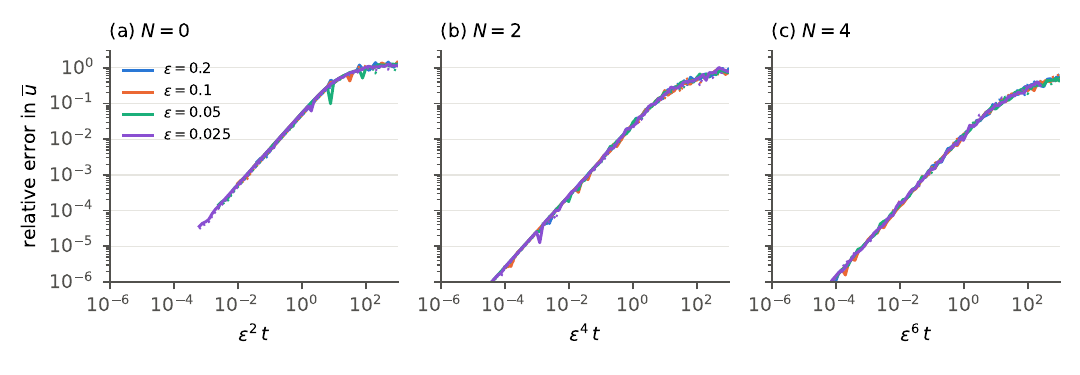}
\caption{Relative $L^2$ error of the velocity $\stb{u}$ of the stable systems
of orders $N=0,2,4$ with respect to the cell average~$\ul{u}$ of the
heterogeneous solution, against the scaled time $\varepsilon^{N+2}t$, for
$\varepsilon=0.2$, $0.1$, $0.05$ and $0.025$. Prepared initial data with
$\ul{\sigma}=0$ and $\ul{u}=e^{-x^2}$ on the periodic interval $(-40,40)$.
Solid lines: smooth medium; dotted lines, almost indistinguishable from them: two-layer medium.}
\label{fig:longtime}
\end{figure}

To test the predicted growth of the error like $\varepsilon^{N+2}t$, we keep the
initial data fixed and vary~$\varepsilon$ from $0.2$ to $0.025$. We pose the
problem on the periodic interval $(-40,40)$; at large times the waves leave
it through one end and re-enter through the other, which does not affect the
comparison, since both solutions are periodic.
Figure~\ref{fig:longtime} shows the relative $L^2$ error of $\stb{u}$ with
respect to~$\ul{u}$ against the scaled time $\varepsilon^{N+2}t$. For each~$N$,
the curves for the four values of~$\varepsilon$ coincide, for the smooth
medium as well as for the two-layer medium. Where the error is below $1\%$, it
is proportional to $\varepsilon^{N+2}t$: for the smooth medium,
the ratio of the error to $\varepsilon^{N+2}t$ is $0.054$, $0.026$ and $0.014$ for
$N=0$, $2$ and~$4$, the same for all four values of~$\varepsilon$ to within
$1.5\%$. The error therefore reaches $1\%$ at
$t\approx0.19\,\varepsilon^{-2}$, $0.38\,\varepsilon^{-4}$ and
$0.72\,\varepsilon^{-6}$, respectively; for $\varepsilon=0.1$, these are the
times $19$, $3.8\cdot10^3$ and $7.2\cdot10^5$.

\begin{figure}
\centering
\includegraphics[width=\linewidth]{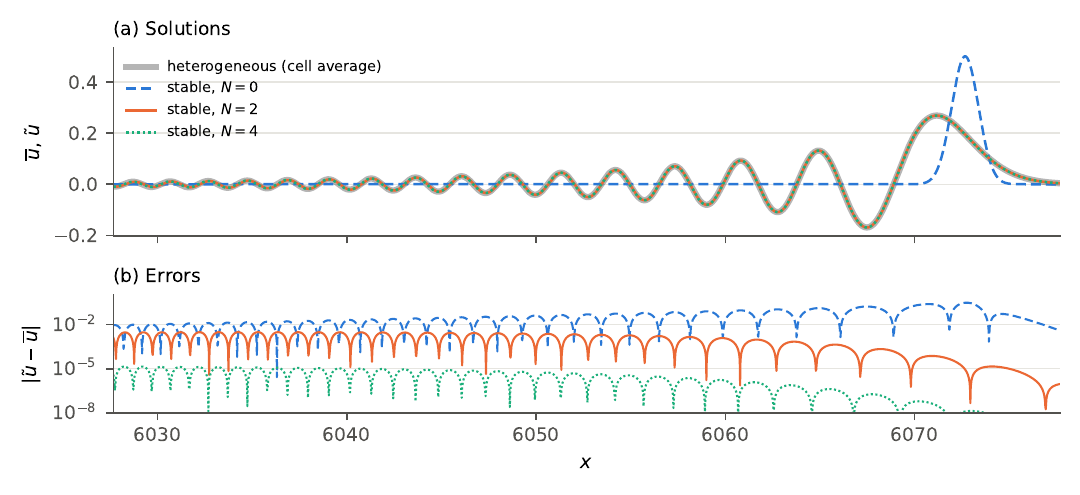}
\caption{A pulse and the dispersive wave train behind it after a long time,
$t=10^4=\varepsilon^{-4}$, for the smooth medium with $\varepsilon=0.1$ and
prepared initial data with $\ul{\sigma}=0$ and $\ul{u}=e^{-x^2}$; only the
neighborhood of the right-moving pulse is shown. (a)~Cell average $\ul{u}$ of
the heterogeneous solution and the velocity $\stb{u}$ of the stable systems of
orders $N=0,2,4$. (b)~Pointwise errors $|\stb{u}-\ul{u}|$, on a logarithmic
scale.}
\label{fig:snapshot}
\end{figure}

Figure~\ref{fig:snapshot} shows what these errors mean for the shape of a
wave. Here $\varepsilon=0.1$ and $t=10^4=\varepsilon^{-4}$, and we take a
periodic interval of length $2c_0t+200$, so that the two pulses that leave the
origin do not meet. Behind the right-moving pulse, the heterogeneous solution
has developed a train of oscillations whose wavelength decreases with the
distance from the pulse, since shorter waves travel more slowly
(Lemma~\ref{lem:r1nonpositive}). The stable system of order~$0$ misses it
entirely: its solution is the initial pulse, translated. The stable systems of
orders $2$ and~$4$ reproduce it; their largest deviations from~$\ul{u}$ in the
window shown are $3.1\cdot10^{-3}$ and $1.4\cdot10^{-5}$, while the largest
value of $\ul{u}$ is $0.27$. For both, the error is largest at the end of the
train, where the waves are shortest and $\varepsilon\xi$ is largest
(Figure~\ref{fig:snapshot}(b)).

\paragraph{Unprepared initial data.}\label{sec:numerics-unprepared}
In practice, one often knows only the initial data of the heterogeneous
problem, for instance $u(x,0)=e^{-x^2}$ and $\sigma(x,0)=0$. These data do not
oscillate on the scale~$\varepsilon$; their cell averages are again
$\ul{\sigma}=0$ and $\ul{u}=e^{-x^2}$, but they are not composed of acoustic
Bloch waves only. Figure~\ref{fig:recovery}(b) shows the error of the stable
systems for such data. The error of the system of order~$4$ is no longer small at early times: from $t\approx0.1$ on, it stays at a level that changes little in time and is
proportional to~$\varepsilon$: its median over $0.1\le t\le10^5$ is $2.5\%$,
$1.2\%$, $0.61\%$ and $0.30\%$ for $\varepsilon=0.2$, $0.1$, $0.05$ and $0.025$.
The cell averages of the heterogeneous solutions for prepared and for
unprepared data differ by the same amount: the medians of their difference
are $2.4\%$, $1.2\%$, $0.61\%$ and $0.30\%$. This suggests that the level is
set by the initial data, not by the stable system. The error of the system of
order~$0$ grows from this level as for prepared data.

\subsection{Recovering the average stress}\label{sec:numerics-stress}

\begin{figure}
\centering
\includegraphics[width=0.49\linewidth]{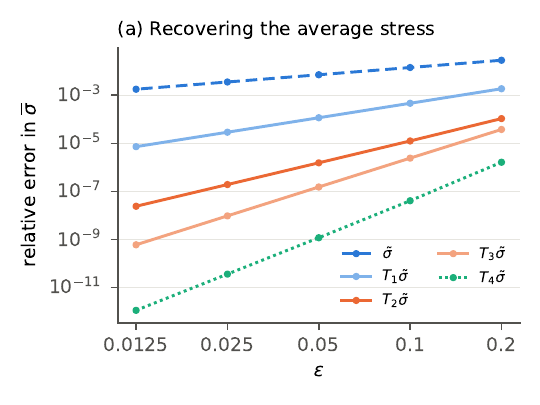}\hfill
\includegraphics[width=0.49\linewidth]{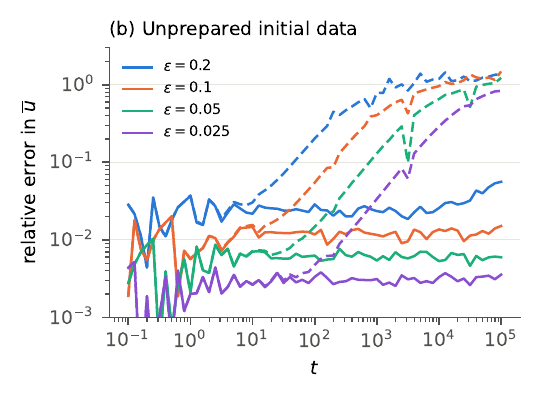}
\caption{The average stress recovered from the stable variables, and the
effect of unprepared initial data, for the smooth medium. (a)~Relative $L^2$
error of the stress variable $\stb{\sigma}$ of the stable system and of the
reconstructed stress $T_N(\varepsilon\pdx)\stb{\sigma}$ (Claim~3 of
Theorem~\ref{thm:stableform}), $N=1,\dots,4$, with respect to the average
stress~$\ul{\sigma}$, at $t=1$, for prepared initial data. Since $T_0=1$, the
curve for $\stb{\sigma}$ is that of $N=0$; for $N=1,\dots,4$, the error of
$\stb{\sigma}$ agrees with it to two digits. (b)~Relative $L^2$ error of
$\stb{u}$ with respect to~$\ul{u}$ for the unprepared initial data
$u(x,0)=e^{-x^2}$, $\sigma(x,0)=0$, for the stable systems of order $N=4$
(solid) and $N=0$ (dashed).}
\label{fig:recovery}
\end{figure}

By Claim~3 of Theorem~\ref{thm:stableform}, the velocity of the stable system
approximates the average velocity directly, whereas the average stress is
$\ul{\sigma}=T_N(\varepsilon\pdx)\,\stb{\sigma}$ up to order~$\varepsilon^{N+1}$.
To first order, $T_N$ shifts the stress by $p_1\varepsilon$
(Remark~\ref{rem:mirrorgauge}); for the smooth medium,
$p_1=\alp/(\ol{L}\,\ol{\rho})\approx0.094$. To test the claim, we compare
$\stb{\sigma}$ and $T_N(\varepsilon\pdx)\stb{\sigma}$ with~$\ul{\sigma}$ at
$t=1$, for the prepared data of Section~\ref{sec:numerics-setup} and $\varepsilon$
from $0.2$ to $0.0125$ (Figure~\ref{fig:recovery}(a)). At this time, the error due to dispersion is of order $\varepsilon^{N+2}$ for even~$N$ and of order $\varepsilon^{N+1}$ for odd~$N$, since then the stable system is that of order $N-1$ (see below); in both cases, it does not exceed the order $\varepsilon^{N+1}$ predicted for the reconstruction. The error of $\stb{\sigma}$ is proportional
to~$\varepsilon$, $1.4\%$ for $\varepsilon=0.1$, and it is the same for all~$N$
to two digits. The error of $T_N\stb{\sigma}$ decreases like
$\varepsilon^{N+1}$: for $\varepsilon\le0.1$, the fitted slopes are $2.00$,
$3.01$, $4.00$ and $5.05$ for $N=1,\dots,4$, and for $\varepsilon=0.1$ the
errors are $4.7\cdot10^{-4}$, $1.3\cdot10^{-5}$, $2.4\cdot10^{-6}$ and
$4.1\cdot10^{-8}$. For odd~$N$, the stable system is the same as for $N-1$,
since with $\delta=0$ the polynomial $F_N$ depends only on $G_N$, which has
degree $\lfloor N/2\rfloor$; the gain in accuracy comes from $T_N$ alone.

\subsection{Comparison with Abdulle \& Pouchon}\label{sec:numerics-ap}

\begin{figure}
\centering
\includegraphics[width=0.6\linewidth]{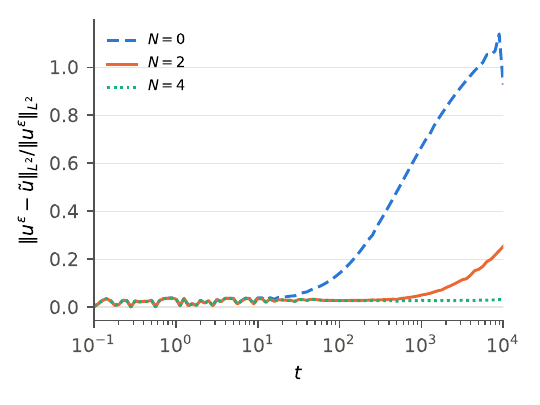}
\caption{Benchmark of~\cite{abdulle2020effective} in their setting and with
their error measure: relative $L^2$ error between the heterogeneous solution
$u^\varepsilon$, not averaged, and the stable systems of orders $N=0,2,4$, for
$\varepsilon=0.1$ on the periodic domain $(-84,84)$. The effective equations of
orders $0$, $1$ and~$2$ in~\cite{abdulle2020effective} correspond to
$N=0,2,4$; compare~\cite[Fig.~1, bottom]{abdulle2020effective}.}
\label{fig:APerrors}
\end{figure}

For their benchmark medium, we used the setting
of~\cite[Section~4]{abdulle2020effective}: $\varepsilon=0.1$, the periodic
domain $(-84,84)$, the initial displacement $e^{-4x^2}$ with zero initial
velocity, and the error measure
$\|u^\varepsilon-\stb{u}\|_{L^2}/\|u^\varepsilon\|_{L^2}$, in which
$u^\varepsilon$ denotes, as in~\cite{abdulle2020effective}, the heterogeneous
solution~$u$, not averaged. Since $\rho=1$, our
velocity $u$ satisfies the same second-order equation as their displacement,
$\pdt^2u=\pdx\big(L(x/\varepsilon)^{-1}\pdx u\big)$, so their initial data
correspond to the unprepared data $u(x,0)=e^{-4x^2}$ and $\sigma(x,0)=0$. In
this measure (Figure~\ref{fig:APerrors}), the errors of the stable systems of
orders $0$, $2$ and~$4$ are $14\%$, $2.8\%$ and $2.7\%$ at $t=10^2$, $67\%$,
$5.0\%$ and $2.9\%$ at $t=10^3$, and $93\%$, $25\%$ and $3.1\%$ at $t=10^4$.
They do not fall below about $3\%$, the relative size of the oscillating part
$u^\varepsilon-\ul{u}$ of the heterogeneous solution, which no equation for
averaged quantities can represent. This is the behavior reported
in~\cite[Fig.~1]{abdulle2020effective} for their effective equations of orders
$0$, $1$ and~$2$, which correspond to our $N=0$, $2$ and~$4$: accuracy up to
times of order $\varepsilon^{-1}$, $\varepsilon^{-3}$, and the whole interval
up to $\varepsilon^{-4}$, respectively. These time scales agree with an error
proportional to $\varepsilon^{N+2}t$, as found in
Section~\ref{sec:numerics-longtime}: such an error reaches a size of
order~$\varepsilon$, like the error due to the initial data, at times of order
$\varepsilon^{-(N+1)}$. Our systems reach this behavior with operators that are determined by the dispersion ratio alone, and they apply directly to variable density.

\section{Summary and outlook}\label{sec:conclusions}

We have derived the homogenized equations of arbitrary order for the
one-dimensional wave system with periodic compliance and density, with
coefficients given in closed form as averages of nested cell integrals
(Theorem~\ref{thm:homogenized}). Their dispersion relation is described by a single power series, the
dispersion ratio~$R$ (Theorem~\ref{thm:dispersionratio}), and summed to all
orders, the homogenized equations reproduce the acoustic branch of the exact
dispersion relation of the periodic medium (Theorem~\ref{thm:bloch-I}); in
operator form, their hierarchy is a Neumann series, which converges for long
waves (Section~\ref{sec:operatorform}). At every order, they are
asymptotically equivalent to a first-order system that is stable, conserves
energy, and reproduces~$R$ up to the retained order
(Theorem~\ref{thm:stableform}).

Three symmetries of the original system~\eqref{wave-equation} organize these
results. The first is the exchange symmetry $\sigma\leftrightarrow u$,
$L\leftrightarrow\rho$ (Remark~\ref{rem:swapsymmetry}), which maps each
equation of the system to the other; it is the reason why the entries
$\cala,\cald$ and $\calb,\calc$ of the homogenized operator come in pairs. The
second is time reversal: \eqref{wave-equation} is invariant under $t\mapsto-t$
together with $u\mapsto-u$. In the homogenized equations, it makes the
diagonal entries odd and the off-diagonal entries even in~$\pdt$
(Example~\ref{ex:direct-N2}), and in the first-order normal form of
Proposition~\ref{prop:normalform}, it ensures that the stress equation
contains only the velocity and vice versa. The third is the reflection of the
cell, $y\mapsto-y$, which maps the homogenized operator $\calm(\varepsilon)$ to
$\calm(-\varepsilon)$; by Theorem~\ref{thm:homogenized}, this equals
$\calm(\varepsilon)^{\top}$ (Remark~\ref{rem:mirror}). This is the least
obvious of the three, since it does not leave a given medium invariant but
relates it to its mirror image. Yet it has the strongest consequences: the
determinant of the homogenized operator is even in~$\varepsilon$
(Lemma~\ref{operatordeterminantparity}), so the dispersion relation depends
only on $\varepsilon^2\xi^2$, and this is what makes the spectral
factorization $F(z)F(-z)$ of Section~\ref{sec:stableresults} possible. If the
cell itself is symmetric, the reflection becomes a symmetry of the medium:
all terms of odd order vanish, and the variables of the stable system agree
with the averages up to order~$\varepsilon^2$ (Remark~\ref{rem:mirrorgauge}).

The stable system also has a physical interpretation. In
Section~\ref{sec:constitutivelaws}, we show that the homogenized equations can
be brought into a first-order normal form with a single time derivative in
each equation (Proposition~\ref{prop:normalform}): a dispersive Hooke's law
with an effective compliance operator $\ol{L}\,P(\varepsilon\pdx)$, and a
dispersive Newton's law with an effective density operator
$\ol{\rho}\,Q(\varepsilon\pdx)$. The product of the two laws is intrinsic: it
determines the phase speed, $P(z)\,Q(z)=1/R(-z^2)$
(Proposition~\ref{prop:PQR}). The individual laws, and with them the
impedance of the effective medium, depend on the choice of macroscopic
variables: a near-identity change of variables changes $P$ and $Q$, but not
their product (Lemma~\ref{lem:changeofvariables}). The stable system is the
normal form written in variables in which the two constitutive laws are
mirror images of each other, $F(z)$ and $F(-z)$. In these variables, the
impedance of every Fourier mode has the same modulus
$\sqrt{\ol{\rho}/\ol{L}}$, and all dispersion is carried by the phase speed
(Remark~\ref{rem:mirrorgauge}). From the point of view of the effective
medium, the cell averages, which are the natural variables of the
multiple-scale expansion, are thus not distinguished; they are recovered from
the stable variables by the explicit transformation of
Theorem~\ref{thm:stableform}. In numerical experiments
(Section~\ref{sec:numerics}), the errors of the stable systems of orders $N=0$, $2$ and~$4$
grew like $\varepsilon^{N+2}t$, for $\varepsilon$ from $0.2$ to $0.025$.

Several questions remain open. The first concerns the sign structure of~$R$.
Its first coefficient is never positive (Lemma~\ref{lem:r1nonpositive}), the
second has no fixed sign, but our computations suggest the bound
$r_2\le\tfrac25r_1^2$ (Conjecture~\ref{conj:r2bound}); for two-layer media,
it follows from an explicit formula for~$r_2$ (Section~\ref{sec:r2}). The
constant~$\tfrac25$ has a simple origin: it is the ratio
$\frac{1}{360}\big/\big(\frac{1}{12}\big)^2$ of the first two dispersion
coefficients of a chain of point masses connected by springs. 
With $k=\varepsilon\xi$ the phase advance per cell, the chain has
$R(k^2)=2(1-\cos k)/k^2=1-\frac{k^2}{12}+\frac{k^4}{360}-\cdots$; 
such a chain is the limit of a two-layer medium with infinite impedance
contrast. Spectral theory proves the conjecture for strongly dispersive media,
$r_1\le-\tfrac1{48}$, and gives the sharp universal bound $r_1>-\tfrac1{12}$
(Proposition~\ref{prop:spectralbounds}); the case of weak dispersion remains open, except for two-layer media and
for media of moderate impedance contrast (Remark~\ref{rem:stringcoordinate}). By Theorem~\ref{thm:bloch-I}, the coefficients $r_n$ can be expressed
through symmetric functions of the reciprocal periodic eigenvalues of the
cell, and classical inequalities between such functions, such as those of
Newton, might give bounds at every order. Whether two-layer media are extremal for these
bounds is also open; for $r_1$ and unit density, they
are, see~\cite{conca2009optimal}.

We have not proved error estimates between the solutions of the stable system
and of the heterogeneous problem over long times, as was done for other
effective equations in~\cite{abdulle2016effective,abdulle2020effective,allaire2022crime};
we expect that the energy structure of the stable system, combined with
Theorem~\ref{thm:bloch-I} and a decomposition of the initial data into Bloch
waves, makes such an analysis feasible. In one dimension, the stable system also offers an answer
to the question of which member of a family of asymptotically equivalent
models to choose \cite{abdulle2020effective}: the one that preserves the
structure of the original problem.

The approach extends in several directions. The homogenization of the
Schr\"odinger equation leads to the same elimination as for the wave
equation, with the second time derivative replaced by a first one
\cite{allaire2022crime}. In that case, the truncated effective equation has a
real symbol and is therefore unitary at every order, so the stability problem
addressed in Section~\ref{sec:stableresults} does not arise. Systems with matrix-valued $L$ and $\rho$, which arise for example in chiral
media, offer another natural extension; for systems of wave equations in
several space dimensions, dispersive effective equations on time scales of
order~$\varepsilon^{-2}$ were recently derived with Bloch waves
in~\cite{allaire2026systems}. In several space dimensions, the explicit cell
integration that underlies our formulae is no longer available, but layered
media, in which the coefficients depend on one variable only, are a natural
next step \cite{quezada_dispersion}. Finally, the criminal approach has been
applied to non-linear hyperbolic systems
\cite{yong2003solitary,ketcheson2025dispersive,ketcheson2025multiscale,ketcheson2026solitary,busaleh2024homogenized};
whether stable first-order forms with mirror-image operators exist in the
non-linear setting is an interesting open question.

\clearpage

\part{Derivations and proofs}\label{part:proofs}

Part~\ref{part:results} stated the results; this part derives and proves them.
We start again from the derivation in Sections~\ref{sec:multiplescale}
and~\ref{sec:N2}: the two-scale system~\eqref{dy} with the
expansions~\eqref{epsilon-series}, the averaged
equations~\eqref{eq:avgcollection}, and the basic
recursion~\eqref{basicrecursion}. There, we carried out the computation up to
second order; here we carry it out for every order.
Section~\ref{sec:averagingproperties} collects the properties of the averaging
operators. Section~\ref{sec:basicrecursion} solves the basic recursion in
closed form, which gives the correctors of every order, and
Section~\ref{sec:homogenizedequations} inserts them into the averaged
equations and sums over all orders, which proves
Theorem~\ref{thm:homogenized}. Section~\ref{sec:operatorform} derives the same
equations in operator form, Section~\ref{sec:properties} proves the results of
Sections~\ref{sec:dispersionresults} and~\ref{sec:stableresults}, and
Sections~\ref{sec:r1} and~\ref{sec:r2} study the first two dispersion
coefficients in more detail.

\section{Properties of the averaging operators}\label{sec:averagingproperties}

We use the fluctuating part~\eqref{fluctpartdef} and the double
bracket~\eqref{dbopdef} of Section~\ref{sec:notation}, and collect here their
properties needed later; for a geometric interpretation, see
Remark~\ref{rem:geometry}.

\begin{rem}[Earlier form of the double bracket]
The double bracket has also been written as
$\db{f}(y)=\int_c^y(f-\ol{f})$, with a point~$c$ chosen so that the average
vanishes~\cite{yong2002solving}. For real-valued~$f$,
such a point exists by the intermediate value theorem, and the two forms
agree. For complex-valued~$f$, which we need in Section~\ref{sec:bloch}, it
need not exist: for $f(y)=e^{2\pi\imath y}$, for example, the condition becomes
$e^{2\pi\imath c}=0$, which has no solution~$c$, whereas~\eqref{dbopdef}
applies unchanged.
\end{rem}

The double bracket %
is understood to operate on functions of the fast variable, so for functions $\ul{f}$ being independent of $y$ and depending only on $x$ and $t$ we have 
    \begin{equation}\label{bracketofunderlinedvanishes}
        \db{ \,\ul{f}\,}=0
    \end{equation}
together with the linearity property %
       \begin{equation}\label{linearityofbracket}
        \db{\, \ul{f_1}\,g_1+\ul{f_2}\,g_2}= \ul{f_1}\,\db{g_1}+ \ul{f_2}\,\db{g_2}.
    \end{equation}

The following observations will be useful.

\begin{prop}[Periodicity]\label{dbperiodicity} Assume that the function $f$ is $1$-periodic. Then $\db{f}$ is also $1$-periodic.
\end{prop}
\begin{proof}
    The elementary proof of this fact is found, e.g., in \cite[Appendix A]{ketcheson2025multiscale}. 
\end{proof}
\begin{prop}[Double bracket of a derivative]\label{dbofdy} Assume that the function $f$ is $1$-periodic and absolutely continuous. Then
   $\db{\pd_y f}=\fluct{f}$.
\end{prop}
\begin{proof}
     The fundamental theorem of calculus (FTC) and the $1$-periodicity of $f$ imply that
     \begin{equation}\label{intpdyvanishes}
         \int_0^1 \pd_y f=0,
     \end{equation}
     so due to \eqref{fluctpartdef} we have $\fluct{\pd_y f}=\pd_y f-\int_0^1 \pd_y f=\pd_y f$. By using \eqref{dbopdef}, the FTC again, and with $\int_0$ denoting the antiderivative which vanishes at $0$, we get that
    \[
    \db{\pd_y f}=\left\{\!\!\!\left\{\int_0 \fluct{\pd_y f}
\right\}\!\!\!\right\}=\left\{\!\!\!\left\{\int_0 \pd_y f
\right\}\!\!\!\right\}=\fluct{f-f(0)}=\fluct{f}.
    \]
\end{proof}
\begin{prop}[Decoupling of averages]\label{prop:bracket_decoupling}
Let $f$ be a $1$-periodic function and let $g: \mathbb{R} \to \mathbb{R}$ be a continuous function. Then
\[
\overline{f \, (g\circ\db{f})} = \overline{f}\, \left( \overline{g\circ\db{f}}\right).
\]
\end{prop}
\begin{proof}
From \eqref{bracketyaveragevanishes} we get that  $f = \partial_y \llbracket f \rrbracket + \overline{f}$, so
\[
\overline{f \, (g\circ\db{f})} =
 \overline{(\partial_y \llbracket f \rrbracket + \overline{f}) \, (g\circ\db{f})} = 
 \overline{(\partial_y \db{f}) ( g\circ\db{f})} + \overline{f}\, \left( \overline{g\circ\db{f}}\right).
\]
But with $G$ denoting an antiderivative of $g$, we have---using the FTC and the 1-periodicity of $\db{f}$ (see Proposition \ref{dbperiodicity})---that
\[ \overline{(\partial_y \db{f}) ( g\circ\db{f})}=G(\db{f}(1))-G(\db{f}(0))=0.\]
\end{proof}

\begin{prop}[Reduction of cross terms]\label{prop:cross_term_reduction}
Let $f$ and $g$ be $1$-periodic functions. Then
\[
\overline{f \llbracket f \rrbracket \llbracket g \rrbracket} = \left(-\frac{1}{2}\right)\overline{g \llbracket f \rrbracket^2} + \left(\frac{1}{2}\overline{g} \right) \overline{\llbracket f \rrbracket^2} + \overline{f} \left(\overline{\llbracket f \rrbracket \llbracket g \rrbracket}\right).
\]
\end{prop}
\begin{proof}
Using the identity $f = \partial_y \llbracket f \rrbracket + \overline{f}$ again, we expand the average as
\[
\overline{f \llbracket f \rrbracket \llbracket g \rrbracket} = \overline{\left( \partial_y \llbracket f \rrbracket + \overline{f} \right) \llbracket f \rrbracket \llbracket g \rrbracket} = \overline{(\partial_y \llbracket f \rrbracket )\llbracket f \rrbracket \llbracket g \rrbracket} + \overline{f} \left( \overline{\llbracket f \rrbracket \llbracket g \rrbracket}\right).
\]
Recognizing that $(\partial_y \llbracket f \rrbracket) \llbracket f \rrbracket = \partial_y \left( \frac{1}{2}\llbracket f \rrbracket^2 \right)$, we integrate the first term by parts
\[
\overline{\left(\partial_y \left( \frac{1}{2}\llbracket f \rrbracket^2 \right)\right) \llbracket g \rrbracket} =  \left[ \frac{1}{2}\llbracket f \rrbracket^2 \llbracket g \rrbracket \right]_0^1 - \frac{1}{2} \,\overline{\llbracket f \rrbracket^2 \partial_y \llbracket g \rrbracket}.
\]
The boundary term vanishes because the product of the two $1$-periodic functions $\frac{1}{2}\llbracket f \rrbracket^2$ and $\llbracket g \rrbracket$ is itself $1$-periodic. Next, substituting $\partial_y \llbracket g \rrbracket = g - \overline{g}$ into the integral gives
\[
-\frac{1}{2}\, \overline{\llbracket f \rrbracket^2 (g - \overline{g})} = -\left(\frac{1}{2}\right)\overline{g \llbracket f \rrbracket^2} + \left(\frac{1}{2}\overline{g} \right) \overline{\llbracket f \rrbracket^2}.
\]
\end{proof}

For $j \in \mathbb{N}^+$, let $\llbracket \cdot \rrbracket_j$ denote the $j$-fold application of the double bracket operator; e.g., $\llbracket f \rrbracket_3 := \llbracket\llbracket\llbracket f \rrbracket\rrbracket\rrbracket$. To capture the nested application of $\llbracket \cdot \rrbracket_j$ combined with function multiplications, we define the \textit{multi-argument double bracket operator} for real functions $f_j$ and positive integers $k_j\in\mathbb{N}^+$ recursively by
\[
\llbracket f_1, f_2 \rrbracket_{(k_1, k_2)} :=  \llbracket \llbracket f_1 \rrbracket_{k_1} \,f_2 \rrbracket_{k_2},
\]
and, for $\ell > 2$, by
\[
\llbracket f_1, \dots, f_\ell \rrbracket_{(k_1, \dots, k_\ell)} := \llbracket \llbracket f_1, \dots, f_{\ell-1} \rrbracket_{(k_1, \dots, k_{\ell-1})}\, f_\ell \rrbracket_{k_\ell}.
\]

In fact, in what follows we will not require the multi-argument double bracket operator in its full generality, but only a restricted form where the functional arguments strictly alternate between $\rho$ and $L$. For $\ell \in \mathbb{N}^+$, two representative cases illustrate this notation:
\[
\llbracket \rho, L, \dots, \rho \rrbracket_{(k_1, k_2, \dots, k_{2\ell-1})} 
\qquad \text{and} \qquad 
\llbracket L, \rho, \dots, \rho \rrbracket_{(k_1, k_2, \dots, k_{2\ell})}.
\]
Here, the ellipses in the double brackets $\llbracket \cdot \rrbracket$ denote \textit{strict alternation} between $\rho$ and $L$ throughout the entire sequence. Because any such sequence is uniquely determined by its starting function and index tuple length, the remaining parity and initial-function combinations are defined completely analogously. For the special case $\ell = 1$, expressions such as $\llbracket \rho, L, \dots, \rho \rrbracket_{(k_1)}$ and $\llbracket L, \rho, \dots, L \rrbracket_{(k_1)}$ are to be understood simply as $\llbracket \rho \rrbracket_{k_1}$ and $\llbracket L \rrbracket_{k_1}$, respectively.

Integrals containing these (multi-argument) double brackets will appear frequently starting in Section~\ref{sec:homogenizedequations};  %
accordingly, we define the shorthand notation $\fraki^{\rho,L}$ and $\fraki^{L,\rho}$ as follows
\begin{equation}\label{abiORLconcrete}
    \abiORL := \int_{0}^{1}\Big( \llbracket \rho, L, \dots, \rho \rrbracket_{(k_1, k_2, \dots, k_{2\ell-1})} \,L \Big) = \overline{\llbracket \rho, L, \dots, \rho \rrbracket_{(k_1, k_2, \dots, k_{2\ell-1})} \,L},
\end{equation}
\[
    \abiELR := \int_{0}^{1}\Big( \llbracket L, \rho, \dots, \rho \rrbracket_{(k_1, k_2, \dots, k_{2\ell})} \,L \Big) = \overline{\llbracket L, \rho, \dots, \rho \rrbracket_{(k_1, k_2, \dots, k_{2\ell})} \,L},
\]
\[
    \abiERL := \int_{0}^{1}\Big( \llbracket \rho, L, \dots, L \rrbracket_{(k_1, k_2, \dots, k_{2\ell})} \,\rho \Big) = \overline{\llbracket \rho, L, \dots, L \rrbracket_{(k_1, k_2, \dots, k_{2\ell})} \,\rho},
\]
and
\begin{equation}\label{abiOLRconcrete}
    \abiOLR := \int_{0}^{1}\Big( \llbracket L, \rho, \dots, L \rrbracket_{(k_1, k_2, \dots, k_{2\ell-1})} \,\rho \Big) = \overline{\llbracket L, \rho, \dots, L \rrbracket_{(k_1, k_2, \dots, k_{2\ell-1})} \,\rho}.
\end{equation}
Note that each integral contains not only the bracketed expression itself, but also an extra factor of $L$ or $\rho$ that seamlessly completes the alternating pattern.

With the multi-argument double bracket at hand, we can state the two identities
behind all symmetries of the homogenized equations. The first one says that a
double bracket can be moved from one factor of an average to the other at the
cost of a sign.

\begin{prop}[Integration by parts]\label{prop:IBP}
For $1$-periodic functions $f$ and $g$,
\begin{equation}\label{dbIBPproperty}
    \int_0^1(\db{f} g)=-\int_0^1(f\db{g}).
\end{equation}
\end{prop}
\begin{proof}
See~\cite[Section~5]{yong2003solitary}; for
convenience, we give a direct proof here. By~\eqref{bracketyaveragevanishes}, $g=\pd_y\db{g}+\ol{g}$, and $\db{f}$ has
zero mean, so $\ol{\db{f}g}=\ol{\db{f}\,\pd_y\db{g}}$. Integrating by parts,
using Proposition \ref{dbperiodicity} and $\pd_y\db{f}=f-\ol{f}$, we get
$\ol{\db{f}g}=-\ol{(f-\ol{f})\,\db{g}}=-\ol{f\db{g}}$, since $\db{g}$ has zero
mean as well.
\end{proof}

Applying~\eqref{dbIBPproperty} repeatedly moves all double brackets of a nested
expression from one end to the other. This reverses the order of the functions
and of the indices, and produces one sign for each bracket.

\begin{prop}[Reversal identity]\label{prop:reversal}
For $1$-periodic functions $f_1,\dots,f_{\ell+1}$ and positive integers
$k_1,\dots,k_\ell$, we have
\begin{equation}\label{reversalidentity}
    \int_0^1\Big(\db{f_1,f_2,\ldots,f_\ell}_{(k_1,k_2,\ldots,k_\ell)} \  f_{\ell+1}\Big) = (-1)^{\sum_{j=1}^\ell k_j} \int_0^1\Big(\db{f_{\ell+1},f_\ell,\ldots,f_2}_{(k_\ell,k_{\ell-1},\ldots,k_1)} \  f_{1}\Big).
\end{equation}
\end{prop}
\begin{proof}
By induction on $\ell$: applying~\eqref{dbIBPproperty} $k_\ell$ times moves the
outermost group of brackets onto $f_{\ell+1}$, and the resulting factor
$f_\ell\,\db{f_{\ell+1}}_{k_\ell}$ takes the place of $f_\ell$ in a nested
expression one level shorter.
\end{proof}

The formulae in the following sections will also involve linear combinations of  (multi-argument) double brackets. To describe these linear combinations, we recall the following concept from combinatorics. 
Given some $n\in\mathbb{N}^+$, a \textit{composition} %
is a way of writing $n$ as an ordered sequence of positive integers that sum to $n$, where---unlike in partitions---the order of parts matters. For example, for $n=5$ there are $2^4$ compositions:
    \[{5}= {4+1}={1+ 4}= {3+ 2}= {2+ 3}= {3+ 1+ 1}=\ldots=\]
\[{2+ 2+ 1}=\ldots={2+ 1+ 1+ 1}=\ldots= {1+1+ 1+ 1+ 1}.\]
The \textit{length} of a composition is the number of its addends. A composition is \textit{even} (\textit{odd}), if its length is even (odd).
Note that in this work $\mathbb{N}:=\{0,1,\ldots\}$. As usual, sums $\sum_{m=n_1}^{n_2}(\ldots)$ with $n_2<n_1$ are considered zero.
Finally, we recall that the $\lfloor \mathrm{floor} \rfloor$  and $\lceil \mathrm{ceiling} \rceil$  functions 
satisfy 
    \begin{equation}\label{floorceilingprop}
        \left\lfloor \frac{n+1}{2} \right\rfloor=\left\lceil \frac{n}{2} \right\rceil\quad\text{and}\quad \left\lceil \frac{n+1}{2} \right\rceil=\left\lfloor \frac{n}{2} \right\rfloor+1\quad\quad(n\in\mathbb{N}).
    \end{equation}

\section{The basic recursion and its explicit form}\label{sec:basicrecursion}

In Section~\ref{sec:N2}, we applied the double bracket to~\eqref{collection}
and used Proposition~\ref{dbofdy} to obtain the basic
recursion~\eqref{basicrecursion}: for $q\in\mathbb{N}^+$,
\begin{subequations}\label{basicrecursionagain}
  \begin{empheq}[left=\empheqlbrace]{align}
      u_q  &  = \ul{u}_q + \db{L\,\pdt \sigma_{q-1}} - \db{\pdx u_{q-1}}, \label{uqagain}\\
    \sigma_q &  =  \ul{\sigma}_q + \db{\rho\, \pdt u_{q-1}} - \db{\pdx \sigma_{q-1}}, \label{sqagain}
  \end{empheq}
\end{subequations}
with initial condition
\begin{subequations}\label{basicrecursioninitialconditionsagain}
  \begin{empheq}[left=\empheqlbrace]{align}
   u_0  &  = \ul{u}_0, \\
   \sigma_0 &  =  \ul{\sigma}_0.
  \end{empheq}
\end{subequations}

The recursion~\eqref{basicrecursionagain}--\eqref{basicrecursioninitialconditionsagain}
determines each corrector $u_q$, $\sigma_q$ from the averaged quantities
$\ul{u}_j$, $\ul{\sigma}_j$ with $j\le q$. Our next goal is to solve it in
closed form, that is, to express $u_q$ and $\sigma_q$ explicitly in terms of
these averaged quantities; the result is Lemma~\ref{lem:compositionform} below.

To this end, we apply the recursion~\eqref{basicrecursionagain}
$q$ times; each application produces terms that are $y$-independent (i.e., involving $\avg{u}_q, \avg{\sigma}_q$) and terms that have index lowered by one.  Due to \eqref{basicrecursioninitialconditionsagain}, after $q$ applications all terms will involve only $y$-independent quantities.
Each application of the recursion expands each individual
term into three new ones, indicated by the three terms on the right hand side of each equation in \eqref{basicrecursionagain}.  The first is obtained by taking the
average and the other two are obtained by the following
substitution rules (sometimes called rewriting rules):
\begin{subequations}\label{phipsi}
\begin{align}
\ruleA:\quad&
u_j\mapsto\db{L\,\partial_t\sigma_{j-1}},
&\sigma_j&\mapsto\db{\rho\,\partial_tu_{j-1}},\\
\ruleB:\quad&
u_j\mapsto-\db{\partial_xu_{j-1}},
&\sigma_j&\mapsto-\db{\partial_x\sigma_{j-1}}.
\end{align}
\end{subequations}
Each term generated by successive applications of the recursion contains a single factor $u_j$ or $\sigma_j$ to which the next rule is applied; all surrounding operations are left unchanged.
We encode a sequence of these substitutions by a word over the two-letter alphabet $\{\ruleA,\ruleB\}$: each letter records which of the two substitutions is made at one stage of the recursion. 
For a word
\[
w=w_nw_{n-1}\cdots w_1,
\qquad w_j\in\{\ruleA,\ruleB\},
\]
we apply the indicated substitutions from right to left.  Given a starting quantity \(\mu_q\), with \(\mu\in\{u,\sigma\}\), let \(T_{\mu_q}(w)\) denote the term obtained by first applying the $n$ substitutions specified by $w$, and then replacing the remaining factor $u_{q-n}$ or $\sigma_{q-n}$ by its averaged part.

Repeated application of %
\eqref{basicrecursionagain}
therefore gives
\[
\mu_q
=
\avg{\mu}_q
+
\sum_{n=1}^q
\sum_{w\in\{\ruleA,\ruleB\}^n}
T_{\mu_q}(w).
\]
Indeed, the first term is obtained by taking the averaged part immediately.  Every other term is obtained uniquely by making $n\geq1$ successive choices of one of the two non-averaged substitutions and then, at index $q-n$, taking the averaged part.  Conversely, every such sequence of choices occurs once in the recursive expansion.  When $n=q$, the final replacement has no effect since $u_0=\avg{u}_0$ and $\sigma_0=\avg{\sigma}_0$.

For instance, for $q=1$ we apply the recursion once to obtain
\begin{align*}
    u_1 & = \ul{u}_1 + \db{L\,\pdt \ul{\sigma}_{0}} - \db{\partial_x \avg{u}_0}, \\
    \sigma_1 & = \ul{\sigma}_1 + \db{\rho\,\pdt\ul{u}_0} - \db{\partial_x \avg{\sigma}_0}.
\end{align*}
The last two terms on the right hand side of each equation correspond to the words $w=\ruleA$ and $w=\ruleB$, respectively.
Noting that $\avg{u}_0$ and $\avg{\sigma}_0$ are independent of $y$, we find that
the last term in each equation vanishes identically, while the second-to-last term may be simplified, resulting in
\begin{align*}
    u_1 & = \ul{u}_1 + \db{L}\pdt \ul{\sigma}_{0}, \\
    \sigma_1 & = \ul{\sigma}_1 + \db{\rho}\pdt\ul{u}_0.
\end{align*}
Indeed, for every word with leftmost letter $\ruleB$, the corresponding term $T(w)$ vanishes since its innermost part is
the double-bracket applied to a $y$-independent quantity:
\[
    \db{\pdx\ul{u}_{q-n}}
    \quad\text{or}\quad
    \db{\pdx\ul{\sigma}_{q-n}}.
\]
Thus, we need only consider words whose leftmost letter is $\ruleA$.
Each such word produces exactly one term in the expansion.
Since there are $2^{n-1}$ such words of length~$n$, the expanded form of
$u_q$, and likewise of $\sigma_q$, consists of
$1+\sum_{n=1}^{q}2^{n-1}=2^q$ addends.
So, for $q=2$ we have two new terms in each equation, corresponding to the words $\ruleA\ruleB$ and $\ruleA\ruleA$:
\begin{equation*}
\begin{aligned}
  u_2 & = \ul{u}_2 + \db{L}  \pdt\ul{\sigma
   }_1
  +  \db{\rho,L}_{(1,1)}\pdt^2\ul{u}_0  -
   \db{L}_2  \pdx\pdt\ul{\sigma
   }_0,\\
    \sigma_2 & = \ul{\sigma }_2 +\db{\rho}  \pdt\ul{u}_1
    +  \db{L,\rho}_{(1,1)} \pdt^2\ul{\sigma }_0
   -\db{\rho}_2 
   \pdx\pdt\ul{u}_0.
\end{aligned}
\end{equation*}
For $q=3$, the terms containing $\ul{u}_1$, $\ul{\sigma}_1$, $\ul{u}_2$,
$\ul{\sigma}_2$ come from the words of length one and two, as for $q=1$ and
$q=2$, while the four words $\ruleA\ruleA\ruleA$, $\ruleA\ruleA\ruleB$,
$\ruleA\ruleB\ruleA$, and $\ruleA\ruleB\ruleB$ of length three produce the
terms containing $\ul{u}_0$ and $\ul{\sigma}_0$:
\begin{align} \label{recursion-example-3}
\begin{aligned}
    u_3 & = \ul{u}_3
   +\db{L}  \pdt\ul{\sigma}_2
   -\db{L}_2 \pdx\pdt\ul{\sigma}_1
   +\db{\rho,L}_{(1,1)} \pdt^2\ul{u}_1 
   - \Big(\db{\rho,L}_{(1,2)} +\db{\rho,L}_{(2,1)} \Big)\pdx\pdt^2\ul{u}_0\\
   &\quad 
   + \db{ L}_3  \pdx^2\pdt \ul{\sigma}_0
   + \db{L,\rho,L}_{(1,1,1)} \pdt^3\ul{\sigma }_0,\\
   & \\
    \sigma_3 & = \ul{\sigma }_3
    +\db{ \rho }  \pdt\ul{u}_2
   +\db{L,\rho}_{(1,1)} \pdt^2\ul{\sigma}_1
   -\db{ \rho}_2 \pdx\pdt\ul{u}_1
   - \Big(\db{L,\rho}_{(1,2)} +\db{L,\rho}_{(2,1)} \Big)\pdx\pdt^2\ul{\sigma
   }_0
   \\
   &\quad 
    +\db{ \rho}_3 \pdx^2\pdt\ul{u}_0+
    \db{\rho,L,\rho}_{(1,1,1)} \pdt^3\ul{u}_0.
\end{aligned}
\end{align}
Here, for the first time, two different words, $\ruleA\ruleA\ruleB$ and
$\ruleA\ruleB\ruleA$, produce terms with the same derivatives and the same
averaged variable, so their coefficients add up. Their subscripts $(1,2)$ and
$(2,1)$ are the two ways of writing $3$ as a sum of two positive integers in
order; we now describe this pattern in general.

Given a word $w$ of length $n\le q$, let \(\ell \geq 1\) denote the number of occurrences
of $\ruleA$ in \(w\).
Let us determine the exact form of the term corresponding to $T_{\mu_q}(w)$.
From \eqref{phipsi} we see that
the sign of the term is \((-1)^{n-\ell}\), its slow
derivatives are
\[
    \pdx^{\,n-\ell}\pdt^{\,\ell},
\]
and its final averaged variable is the same as $\mu_q$ if
\(\ell\) is even and the opposite variable if \(\ell\) is odd.
Since $L$ and $\rho$ depend only on $y$, while the double-bracket operator acts only in $y$, the slow derivatives $\partial_x$ and $\partial_t$ commute with all double-bracket operations and do not act on $L$ or $\rho$.
Moreover, the final averaged factor $\avg{u}_{q-n}$ or $\avg{\sigma}_{q-n}$ is independent of $y$, so it can be taken outside all double-bracket operations.

It remains to determine the coefficient, involving $\rho$, $L$, and nested $\db{\cdot}$ operators.
Observe that \(w\) has a unique representation
\begin{align}
    w
    & =\ruleA
    \ruleB^{k_1-1}\ruleA
    \ruleB^{k_2-1}\ruleA\,
    \cdots
    \ruleB^{k_\ell-1}\,
    & k_j\ge 1, \qquad \sum_{j=1}^\ell k_j=n. \label{eq:word-composition}
\end{align}
Thus, the words of length $n$ with $\ell$ occurrences of $\ruleA$ whose leftmost letter is $\ruleA$ are in bijection with the compositions of $n$ into $\ell$ positive parts.
Each application of $\ruleA$ contributes one double bracket
together with a multiplication by \(L\) or \(\rho\), and the
\(k_j-1\) adjacent \(\ruleB\)-steps in \eqref{eq:word-composition} contribute
\(k_j-1\) further double brackets before the next multiplication is
encountered.  
The coefficient produced by the word $w$ is therefore
\begin{align}
\begin{cases}
    & \db{\rho,L,\dots,L}_{(k_1,k_2,\dots,k_\ell)} \text{ if } \mu_q = u_q \text{ and  $\ell$ is even}, \\
    & \db{L,\rho,\dots,L}_{(k_1,k_2,\dots,k_\ell)} \text{ if } \mu_q = u_q \text{ and  $\ell$ is odd}, \\
    & \db{L,\rho,\dots,\rho}_{(k_1,k_2,\dots,k_\ell)}  \text{ if } \mu_q = \sigma_q \text{ and $\ell$ is even}, \\
    & \db{\rho,L,\dots,\rho}_{(k_1,k_2,\dots,k_\ell)} \text{ if } \mu_q = \sigma_q \text{ and  $\ell$ is odd}.
\end{cases}
\end{align}
For fixed $n$ and $\ell$, summing over all such words is therefore equivalent, by \eqref{eq:word-composition}, to summing over all compositions $(k_1,\ldots,k_\ell)$ of $n$. 

The argument above proves the following lemma.

\begin{lem}[Explicit form via compositions]\label{lem:compositionform}
Let $u_q$ and $\sigma_q$ be defined by \eqref{basicrecursionagain}.
Then, for $q\in\mathbb{N}$, we have
\begin{subequations}\label{explicitform}
\begin{align}
u_q & = \ul{u}_q \ + \sum_{n=1}^{q} 
\sum_{\ell=1}^n (-1)^{n-\ell} \pd_x^{n-\ell}\, \pd_t^{\,\ell}
\ucoeff_{q,n,\ell},  \\
\sigma_q & = \ul{\sigma}_q + \sum_{n=1}^{q} 
\sum_{\ell=1}^n (-1)^{n-\ell} \pd_x^{n-\ell}\, \pd_t^{\,\ell}
\scoeff_{q,n,\ell},
\end{align}
\end{subequations}
where
\begin{align*}
\ucoeff_{q,n,\ell} & := \begin{dcases}
\ul{u}_{q-n} \sum_{ \stackrel{k_j\in\mathbb{N}^+\emph{ and}}{\sum_{j=1}^{\ell}k_j=n} }
\db{\rho,L,\ldots,L}_{(k_1, k_2,\ldots,k_{\ell})}
& \textup{for even } \ell,  \\
\ul{\sigma}_{q-n} \sum_{ \stackrel{k_j\in\mathbb{N}^+ \emph{ and}}{\sum_{j=1}^{\ell}k_j=n} }
\db{L,\rho,\ldots, L}_{(k_1,k_2,\ldots,k_{\ell})}
& \textup{for odd } \ell,
\end{dcases} \\
\scoeff_{q,n,\ell} & := \begin{dcases}
\ul{\sigma}_{q-n} \sum_{ \stackrel{k_j\in\mathbb{N}^+\emph{ and}}{\sum_{j=1}^{\ell}k_j=n} }
\db{L,\rho,\ldots,\rho}_{(k_1, k_2,\ldots,k_{\ell})}
& \textup{for even } \ell,  \\
\ul{u}_{q-n} \sum_{ \stackrel{k_j\in\mathbb{N}^+ \emph{ and}}{\sum_{j=1}^{\ell}k_j=n} }
\db{\rho,L,\ldots, \rho}_{(k_1,k_2,\ldots,k_{\ell})}
& \textup{for odd } \ell.
\end{dcases}
\end{align*}
\end{lem}

\medskip

Lemma~\ref{lem:compositionform} is the form in which the word argument
naturally delivers the correctors. In Section~\ref{sec:homogenizedequations},
however, the terms of $u_q$ and $\sigma_q$ have to be sorted by the averaged
variable they contain, since this sorting produces the entries of the matrix
in Theorem~\ref{thm:homogenized}. Because each letter~$\ruleA$ switches the
variable and contributes one time derivative, the variable is determined by
the parity of~$\ell$: for even~$\ell$, it is the variable on the left-hand
side, and the number of time derivatives is even; for odd~$\ell$, it is the
other variable, and the number of time derivatives is odd. The next lemma
therefore splits the sum over~$\ell$ in~\eqref{explicitform} by parity,
writing $2\ell$ or $2\ell-1$ for the length of the composition. Since this
length cannot exceed~$n$, the sum over~$\ell$ ends at
$\lfloor n/2\rfloor$ for even and at $\lceil n/2\rceil$ for odd lengths. The
two lemmas contain exactly the same terms; the second is merely more
convenient for the computations that follow. The next example shows one of
the resulting sums.
\begin{ex}[Reading the composition sums]
 Subexpressions in Lemma~\ref{recursionexplicitdescriptionlemma} below have the form, e.g.,
\begin{equation}\label{summationexample}
    \sum_{\ell=1}^{2}\left(\mathlarger{\mathlarger{\sum}}_{k_j\in\mathbb{N}^+ \emph{ and } \sum_{j=1}^{2\ell}k_j=5}
    \db{\rho,L,\ldots,L}_{(k_1, k_2,\ldots,k_{2\ell})}\right)\pd_x^{5-2\ell}\, \pd_t^{\,2\ell} \ {\ul{u}_0}.
\end{equation}
In \eqref{summationexample}, the condition under the largest summation sign tells us to take all possible compositions of $5$ having an even length and consider the corresponding summands, so an expanded form of \eqref{summationexample} reads as
\[
\Big(\db{\rho,L}_{(1,4)}+
\db{\rho,L}_{(4,1)}+\db{\rho,L}_{(2,3)}+\db{\rho,L}_{(3,2)}\Big)\pd_x^{3}\,\pd_t^{2} \ {\ul{u}_0}
+
\]
\[\Big(\db{\rho,L,\rho,L}_{(1,1,1,2)}+\db{\rho,L,\rho,L}_{(1,1,2,1)}+\db{\rho,L,\rho,L}_{(1,2,1,1)}+\db{\rho,L,\rho,L}_{(2,1,1,1)}\Big)\pd_x^{1}\,\pd_t^{4} \ {\ul{u}_0}.
\]
The upper limit $2=\lfloor 5/2\rfloor$ of the sum over~$\ell$ is the
largest~$\ell$ with $2\ell\le5$.
\end{ex}

\begin{lem}[Explicit form of the correctors]\label{recursionexplicitdescriptionlemma} Let $u_q$ and $\sigma_q$ be defined by \eqref{basicrecursionagain}--\eqref{basicrecursioninitialconditionsagain}.
Then, for $q\in\mathbb{N}$,  $u_q$ is explicitly given by  
\begin{flalign}\label{uqexplicitform}
\quad\quad &  u_q=\ul{u}_q \ + \uuterm_q - \usterm_q,
\end{flalign}
where
\begin{align*}
\uuterm_q & := \sum_{n=2}^{q} {
(-1)^{n}\sum_{\ell=1}^{\lfloor\frac{n}{2}\rfloor}\left(\mathlarger{\mathlarger{\sum}}_{
\stackrel{k_j\in\mathbb{N}^+\emph{ and}}{\sum_{j=1}^{2\ell}k_j=n}
}%
\db{\rho,L,\ldots,L}_{(k_1, k_2,\ldots,k_{2\ell})}
\right)\pd_x^{n-2\ell}\, \pd_t^{\,2\ell} \ {\ul{u}}_{q-n},
 }  \\
\usterm_q & := \sum_{n=1}^{q}{
(-1)^{n}\sum_{\ell=1}^{\lceil\frac{n}{2}\rceil}\left(\mathlarger{\mathlarger{\sum}}_{
\stackrel{k_j\in\mathbb{N}^+ \emph{ and}}{\sum_{j=1}^{2\ell-1}k_j=n}
}%
\db{L,\rho,\ldots, L}_{(k_1,k_2,\ldots,k_{2\ell-1})}
\right)\pd_x^{n-(2\ell-1)}\,\pd_t^{\,2\ell-1} \ {\ul{\sig}_{q-n}} 
 }.
\end{align*}
Analogously, for $q\in\mathbb{N}$, the explicit form of $\sigma_q$ is 
\begin{flalign}\label{sigmaqexplicitform}
\quad\quad & \sigma_q=\ul{\sigma}_q \ - \suterm_q + \ssterm_q,
\end{flalign}
where
\begin{align*}
\suterm_q & := \sum_{n=1}^{q}{
    (-1)^{n}\sum_{\ell=1}^{\lceil\frac{n}{2}\rceil}\left(\mathlarger{\mathlarger{\sum}}_{
    \stackrel{k_j\in\mathbb{N}^+ \emph{ and}}{\sum_{j=1}^{2\ell-1}k_j=n}
    }%
    \db{\rho,L,\ldots, \rho}_{(k_1,k_2,\ldots,k_{2\ell-1})}
    \right)\pd_x^{n-(2\ell-1)}\,\pd_t^{\,2\ell-1} \ {\ul{u}_{q-n}},
} \\
\ssterm_q & := \sum_{n=2}^{q}{
 (-1)^{n}\sum_{\ell=1}^{\lfloor\frac{n}{2}\rfloor}\left(\mathlarger{\mathlarger{\sum}}_{
 \stackrel{k_j\in\mathbb{N}^+ \emph{ and}}{\sum_{j=1}^{2\ell}k_j=n}
 }%
 \db{L,\rho,\ldots,\rho}_{(k_1, k_2,\ldots,k_{2\ell})}
 \right)\pd_x^{n-2\ell}\, \pd_t^{\,2\ell} \ {\ul{\sig}_{q-n}}
}.&
\end{align*}
\end{lem}

\begin{proof}
We split the sum over $\ell$ in Lemma~\ref{lem:compositionform} according to
the parity of~$\ell$. Since each letter $\ruleA$ switches the variable, the
final variable equals the initial one for even $\ell$ and is the other one for
odd $\ell$. For $u_q$ and even $\ell=2m$, the sign is $(-1)^{n-2m}=(-1)^n$, the
derivatives are $\pdx^{n-2m}\pdt^{2m}$, the variable is $\ul{u}_{q-n}$, and the
coefficient is a sum over the compositions of $n$ of length $2m$; the
constraint $2m\le n$ gives $1\le m\le\lfloor n/2\rfloor$, which requires
$n\ge2$. Renaming $m$ as $\ell$, these terms form $\uuterm_q$. For odd
$\ell=2m-1$, the sign is $(-1)^{n-2m+1}=-(-1)^n$, the derivatives are
$\pdx^{n-(2m-1)}\pdt^{2m-1}$, the variable is $\ul{\sigma}_{q-n}$, and the
constraint $2m-1\le n$ gives $1\le m\le\lceil n/2\rceil$; these terms form
$-\usterm_q$. The formula for $\sigma_q$ follows in the same way, with the
roles of $u$ and $\sigma$, and of $L$ and $\rho$, exchanged.
\end{proof}

Lemmas~\ref{lem:compositionform} and~\ref{recursionexplicitdescriptionlemma}
do not yet give the homogenized equations. They express the correctors in
terms of the averaged parts $\ul{u}_j$, $\ul{\sigma}_j$ ($0\le j\le q$), which
the recursion leaves undetermined; these are the individual terms of the
expansions~\eqref{underlinedsigmaseries}--\eqref{underlineduseries}. In
Section~\ref{sec:homogenizedequations}, we obtain equations for them by
averaging~\eqref{collection}, and then (criminally) sum over all orders, which
assembles these terms into $\ul{\sigma}$ and $\ul{u}$.
\begin{rem}[Two alternative derivations]
    A direct proof of Lemma~\ref{recursionexplicitdescriptionlemma}
by induction on~$q$---which is how these formulae were first established---is
given in Appendix~\ref{sec:inductiveproof}. The recursion, its solution, and the resulting equations also have a concise
operator form, which we present in Section~\ref{sec:operatorform}.
\end{rem}

\section{The hierarchy of homogenized equations}\label{sec:homogenizedequations}

For some $N\in\mathbb{N}$, we apply the averaging functional 
$\int_{0}^{1}(\cdot) dy$
to \eqref{collection} with $q:=N+1$. As we have seen, the left-hand sides vanish due to \eqref{perassumption} and \eqref{intpdyvanishes}, and we obtain 
\begin{subequations} 
\begin{align}
     0 & =\int_{0}^{1}\Big(L(y) \pdt\sigma_{N}(x,t,y)- \pdx u_{N}(x,t,y)\Big) dy \label{averageduRHS},\\
     0 &= \int_{0}^{1}\Big(\rho(y) \pdt u_{N}(x,t,y) - \pdx \sigma_{N}(x,t,y)\Big)dy. \label{averagedsigmaRHS}
\end{align}
\end{subequations}
Let us consider \eqref{averageduRHS} and substitute the explicit forms of $\sigma_N$ and $u_N$ from Lemma \ref{recursionexplicitdescriptionlemma} with $q:=N$. 
Then, also using the notation introduced in \eqref{abiORLconcrete}--\eqref{abiOLRconcrete},
we get 
\begin{equation}\label{deltaNuhomogenizedeq}
  0 =\ol{L}\,\pd_t\ul{\sigma}_N-\sum_{n=1}^{N}
{
   (-1)^{n}\sum_{\ell=1}^{\lceil\frac{n}{2}\rceil}\left(\mathlarger{\mathlarger{\sum}}_{
    \stackrel{k_j\in\mathbb{N}^+ \text{ and}}{\sum_{j=1}^{2\ell-1}k_j=n}
    }\abiORL\right)\pd_x^{n-(2\ell-1)}\,\pd_t^{\,2\ell} \ {\ul{u}_{N-n}}
}+
\end{equation} 
\[
\sum_{n=2}^{N}{
 (-1)^{n}\sum_{\ell=1}^{\lfloor\frac{n}{2}\rfloor}\left(\mathlarger{\mathlarger{\sum}}_{
 \stackrel{k_j\in\mathbb{N}^+ \text{ and}}{\sum_{j=1}^{2\ell}k_j=n}
 }\abiELR\right)\pd_x^{n-2\ell}\, \pd_t^{\,2\ell+1} \ {\ul{\sig}_{N-n}}
}-
\pd_x\ul{u}_{N}.
\]
Indeed, when replacing $u_N$  in \eqref{averageduRHS} by \eqref{uqexplicitform}, the averaging functional $\int_{0}^{1}(\cdot)dy$ annihilates  every term in $\sum_{n=2}^{N}(\ldots)$ and $\sum_{n=1}^{N}(\ldots)$ due to \eqref{bracketyaveragevanishes}, so the only surviving term is $\int_{0}^{1}\pd_x\ul{u}_{N} dy=\pd_x\ul{u}_{N}$.

Similarly, \eqref{averagedsigmaRHS}, the explicit forms from Lemma \ref{recursionexplicitdescriptionlemma}, and an analogous simplification yield
\begin{equation}\label{deltaNsigmahomogenizedeq}
     0 = \ol{\rho}\,\pd_t\ul{u}_N+
 \sum_{n=2}^{N} {
(-1)^{n}\sum_{\ell=1}^{\lfloor\frac{n}{2}\rfloor}\left(\mathlarger{\mathlarger{\sum}}_{
\stackrel{k_j\in\mathbb{N}^+\text{ and}}{\sum_{j=1}^{2\ell}k_j=n}
}\abiERL\right)\pd_x^{n-2\ell}\, \pd_t^{\,2\ell+1} \ {\ul{u}}_{N-n}
 }   -
\end{equation}
\[
\sum_{n=1}^{N}{
(-1)^{n}\sum_{\ell=1}^{\lceil\frac{n}{2}\rceil}\left(\mathlarger{\mathlarger{\sum}}_{
\stackrel{k_j\in\mathbb{N}^+ \text{ and}}{\sum_{j=1}^{2\ell-1}k_j=n}
}\abiOLR\right)\pd_x^{n-(2\ell-1)}\,\pd_t^{\,2\ell} \ {\ul{\sig}_{N-n}} 
 }-
\pd_x\ul{\sigma}_{N}.
\]

By letting \eqref{deltaNuhomogenizedeq}$_N$ and \eqref{deltaNsigmahomogenizedeq}$_N$ denote the corresponding equations with the value of $N$ indicated by the subscript, and fixing some $N^*\in\mathbb{N}$, we now form the
linear combinations 
\[\sum_{N=0}^{N^*} \eqref{deltaNuhomogenizedeq}_N \varepsilon^N  \quad\quad\text{ and }\quad\quad 
\sum_{N=0}^{N^*} \eqref{deltaNsigmahomogenizedeq}_N \varepsilon^N.\] After exchanging the sums $\sum_{N=0}^{N^*}$ and $\sum_{n=\ldots}^{N}$, rewriting $\varepsilon^N$ as $\varepsilon^{N-n}\varepsilon^n$, and performing some natural regrouping into brackets $[\ldots]$---note that these are just parentheses, not the double bracket operator 
in \eqref{dbopdef}---we obtain
\begin{equation}\label{almostTheHomogenizedEq1DeltaOrderN*}
    0=\ol{L}\,\pd_t\left[\sum_{N=0}^{N^*}\ul{\sigma}_N \varepsilon^N\right]-
\end{equation}
\[
\sum_{n=1}^{N^*}
(-1)^{n}\mathlarger{\mathlarger{\mathlarger{\Bigg(}}}\sum_{\ell=1}^{\lceil\frac{n}{2}\rceil}\left(\mathlarger{\mathlarger{\sum}}_{
    \stackrel{k_j\in\mathbb{N}^+ \text{ and}}{\sum_{j=1}^{2\ell-1}k_j=n}
    }\abiORL\right)\varepsilon^n
    \pd_x^{n-(2\ell-1)}\,\pd_t^{\,2\ell} \left[\sum_{N=n}^{N^*}{\ul{u}_{N-n}}\varepsilon^{N-n}\right]\mathlarger{\mathlarger{\mathlarger{\Bigg)}}}+
\]
\[
\sum_{n=2}^{N^*}
(-1)^{n}\mathlarger{\mathlarger{\mathlarger{\Bigg(}}}\sum_{\ell=1}^{\lfloor\frac{n}{2}\rfloor}\left(\mathlarger{\mathlarger{\sum}}_{
 \stackrel{k_j\in\mathbb{N}^+ \text{ and}}{\sum_{j=1}^{2\ell}k_j=n}
 }\abiELR\right)\varepsilon^n
 \pd_x^{n-2\ell}\, \pd_t^{\,2\ell+1} \left[\sum_{N=n}^{N^*}{\ul{\sigma}_{N-n}\varepsilon^{N-n}}\right]\mathlarger{\mathlarger{\mathlarger{\Bigg)}}}-
\pd_x\left[\sum_{N=0}^{N^*}\ul{u}_N \varepsilon^N\right]
\]
and
\begin{equation}\label{almostTheHomogenizedEq2DeltaOrderN*}
0=\ol{\rho}\,\pd_t\left[\sum_{N=0}^{N^*} \ul{u}_N\varepsilon^N\right]+
\end{equation}
\[
\sum_{n=2}^{N^*}
(-1)^{n}\mathlarger{\mathlarger{\mathlarger{\Bigg(}}}
\sum_{\ell=1}^{\lfloor\frac{n}{2}\rfloor}\left(\mathlarger{\mathlarger{\sum}}_{
\stackrel{k_j\in\mathbb{N}^+\text{ and}}{\sum_{j=1}^{2\ell}k_j=n}
}\abiERL\right)\varepsilon^n
\pd_x^{n-2\ell}\, \pd_t^{\,2\ell+1} \left[ \sum_{N=n}^{N^*}{\ul{u}}_{N-n}\varepsilon^{N-n}\right] \mathlarger{\mathlarger{\mathlarger{\Bigg)}}}-
\]
\[
\sum_{n=1}^{N^*}
(-1)^{n}\mathlarger{\mathlarger{\mathlarger{\Bigg(}}}
\sum_{\ell=1}^{\lceil\frac{n}{2}\rceil}\left(\mathlarger{\mathlarger{\sum}}_{
\stackrel{k_j\in\mathbb{N}^+ \text{ and}}{\sum_{j=1}^{2\ell-1}k_j=n}
}\abiOLR\right)\varepsilon^n
\pd_x^{n-(2\ell-1)}\,\pd_t^{\,2\ell} \left[\sum_{N=n}^{N^*} {\ul{\sig}_{N-n}}\varepsilon^{N-n}\right] \mathlarger{\mathlarger{\mathlarger{\Bigg)}}}-
\pd_x\left[\sum_{N=0}^{N^*}\ul{\sigma}_N \varepsilon^N\right].
\]

As a last step, we use the (appropriately truncated) versions of the  expansions \eqref{underlinedsigmaseries}--\eqref{underlineduseries} to replace the brackets $[\cdots]$ in \eqref{almostTheHomogenizedEq1DeltaOrderN*}--\eqref{almostTheHomogenizedEq2DeltaOrderN*} with $\ul{\sigma}$ and $\ul{u}$. Indeed, for the variable $\ul{\sigma}$, for example, and  actual approximation order ${\order}(\varepsilon^{N^*})$, we can replace $\sum_{N=0}^{N^*}\ul{\sigma}_N \varepsilon^N$ by $\ul{\sigma}$, and $\sum_{N=n}^{N^*}{\ul{\sigma}_{N-n}\varepsilon^{N-n}}=\sum_{m=0}^{N^*-n}{\ul{\sigma}_{m}\varepsilon^{m}}$ also by $\ul{\sigma}$---due to the presence of an extra $\varepsilon^n$ in \eqref{almostTheHomogenizedEq1DeltaOrderN*}--\eqref{almostTheHomogenizedEq2DeltaOrderN*} that multiplies the corresponding bracketed sum $[\sum_{N=n}^{N^*}{\ul{\sigma}_{N-n}\varepsilon^{N-n}}]$ so the error we commit when performing this replacement is ${\order}\left(\varepsilon^{N^*+1}\right)$.\\

These manipulations complete the proof of our main theorem presented below.

\begin{thm}[Homogenized equations of arbitrary order]\label{mainthm}
For an arbitrary $N^*\in\mathbb{N}$, the homogenized equations of the linear wave equation \eqref{wave-equation} of order ${\order}(\varepsilon^{N^*})$ are 
\begin{subequations} \label{full-initial-homog-eqns}
\begin{align}\label{TheHomogenizedEq1DeltaOrderN*}
\ol{L}\,\pd_t\ul{\sigma}- \pd_x\ul{u} = 
& \sum_{n=1}^{N^*}
(-1)^{n}\mathlarger{\mathlarger{\mathlarger{\Bigg(}}}\sum_{\ell=1}^{\lceil\frac{n}{2}\rceil}\left(\mathlarger{\mathlarger{\sum}}_{
    \stackrel{k_j\in\mathbb{N}^+ \emph{ and}}{\sum_{j=1}^{2\ell-1}k_j=n}
    }\abiORL\right)
    \pd_x^{n+1-2\ell}\,\pd_t^{\,2\ell} \ul{u}\mathlarger{\mathlarger{\mathlarger{\Bigg)}}}\varepsilon^n - \\[0.5em]
& \sum_{n=2}^{N^*}
(-1)^{n}\mathlarger{\mathlarger{\mathlarger{\Bigg(}}}\sum_{\ell=1}^{\lfloor\frac{n}{2}\rfloor}\left(\mathlarger{\mathlarger{\sum}}_{
  \stackrel{k_j\in\mathbb{N}^+ \emph{ and}}{\sum_{j=1}^{2\ell}k_j=n}
  }\abiELR\right)
  \pd_x^{n-2\ell}\, \pd_t^{\,2\ell+1} \ul{\sigma}\mathlarger{\mathlarger{\mathlarger{\Bigg)}}}\varepsilon^n \nonumber \\
\ol{\rho}\,\pd_t \ul{u} - \pd_x\ul{\sigma} = 
& \sum_{n=1}^{N^*}
(-1)^{n}\mathlarger{\mathlarger{\mathlarger{\Bigg(}}}
\sum_{\ell=1}^{\lceil\frac{n}{2}\rceil}\left(\mathlarger{\mathlarger{\sum}}_{
\stackrel{k_j\in\mathbb{N}^+ \emph{ and}}{\sum_{j=1}^{2\ell-1}k_j=n}
}\abiOLR\right)
\pd_x^{n+1-2\ell}\,\pd_t^{\,2\ell}  \ul{\sigma}\mathlarger{\mathlarger{\mathlarger{\Bigg)}}}\varepsilon^n - 
\label{TheHomogenizedEq2DeltaOrderN*} \\[0.5em]
& \sum_{n=2}^{N^*}
(-1)^{n}\mathlarger{\mathlarger{\mathlarger{\Bigg(}}}
\sum_{\ell=1}^{\lfloor\frac{n}{2}\rfloor}\left(\mathlarger{\mathlarger{\sum}}_{
\stackrel{k_j\in\mathbb{N}^+\emph{ and}}{\sum_{j=1}^{2\ell}k_j=n}
}\abiERL\right)
\pd_x^{n-2\ell}\, \pd_t^{\,2\ell+1} \ul{u} \mathlarger{\mathlarger{\mathlarger{\Bigg)}}}\varepsilon^n . \nonumber
\end{align}
\end{subequations}
\end{thm}

\begin{ex}[The first few homogenized equations]\label{ex:firsthomogenized}
        For convenience, we explicitly list the first few homogenized equations of order $\mathcal{O}\left(\varepsilon^{N^*}\right)$. To facilitate the presentation in Section \ref{sec:properties} and guide the reader's eye, the equations are rearranged with zero on the right-hand side, and expressions involving different variables are distinguished using distinct \sigmaterm{underline} \uterm{styles}. Starting at order $N^*=3$, internal cancellations occur due to the reversal identity \eqref{reversalidentity}: the $\boxed{\text{boxed}}$ terms mutually cancel.
\begin{itemize}
    \item \textbf{\emph{Order}} \bm{$N^*=0$}
    \[ \ol{L}\,\pd_t\ul{\sigma} -\pd_x\ul{u}=0\]
    and
    \[
    -\pd_x\ul{\sigma}    +     \ol{\rho}\,\pd_t \ul{u}=0.
    \]

\item \textbf{\emph{Order}} \bm{$N^*=1$}
    \[ 
    \sigmaterm{\ol{L}\,\pd_t\ul{\sigma}}
   \  \  \uterm{-\pd_x\ul{u}+
     \varepsilon \ \ol{ \llbracket\rho\rrbracket  L} \ \pd_t^{\,2} \ul{u}}
    = 0
    \]
    and
    \[
    \sigmaterm{-\pd_x\ul{\sigma}
    + \varepsilon \ \ol{ \llbracket L \rrbracket  \rho }\  \pd_t^{\,2} \ul{\sigma}}
    \ \  \uterm{+\ol{\rho}\,\pd_t \ul{u}}
    = 0.
    \]

    \item \textbf{\emph{Order}} \bm{$N^*=2$}
    \[ \sigmaterm{\ol{L}\,\pd_t\ul{\sigma}
    +\varepsilon^2\ \ol{ \llbracket\llbracket L\rrbracket\rho\rrbracket L}\  \pd_t^{\,3}\ul{\sigma}}\ \ 
    \uterm{-\pd_x\ul{u}+\varepsilon
     \ \ol{ \llbracket\rho\rrbracket  L}\  
    \pd_t^{\,2} \ul{u}-\varepsilon^2\ \ol{ \llbracket\llbracket\rho\rrbracket\rrbracket L}\  \pd_x\pd_t^{\,2}\ul{u}}=0\]
    and 
    \[
    \sigmaterm{-\pd_x\ul{\sigma}+\varepsilon
     \ \ol{ \llbracket L \rrbracket  \rho }\ 
    \pd_t^{\,2} \ul{\sigma}-\varepsilon^2  
    \ \ol{ \llbracket\llbracket L \rrbracket\rrbracket \rho}\  \pd_x\pd_t^{\,2}\ul{\sigma}}\ \ \uterm{+
    \ol{\rho}\,\pd_t \ul{u}+\varepsilon^2\ \ol{ \llbracket\llbracket\rho\rrbracket L \rrbracket \rho}\  \pd_t^{\,3}\ul{u}}
    =0.
     \]

\item \textbf{\emph{Order}} \bm{$N^*=3$}
\end{itemize}
    {\small
    \begin{align*}
    & \sigmaterm{\ol{L}\,\pd_t\ul{\sigma} 
    + \varepsilon^2\ \ol{ \llbracket\llbracket L\rrbracket\rho\rrbracket L}\  \pd_t^{\,3}\ul{\sigma} \ 
     \boxed{
    - \varepsilon^3\ \ol{ \llbracket\llbracket\llbracket L\rrbracket \rho\rrbracket\rrbracket L}\  \pd_x\pd_t^{\,3}\ul{\sigma} 
    - \varepsilon^3\ \ol{ \llbracket\llbracket\llbracket L\rrbracket \rrbracket\rho\rrbracket L}\  \pd_x\pd_t^{\,3}\ul{\sigma}} } \\[0.5em]
    & \uterm{-\pd_x\ul{u} 
    + \varepsilon\ \ol{ \llbracket\rho\rrbracket L}\  \pd_t^{\,2} \ul{u} 
    - \varepsilon^2\ \ol{ \llbracket\llbracket\rho\rrbracket\rrbracket L}\  \pd_x\pd_t^{\,2}\ul{u} 
    + \varepsilon^3\ \ol{ \llbracket\llbracket\llbracket\rho\rrbracket\rrbracket\rrbracket L}\  \pd_x^{\,2}\pd_t^{\,2}\ul{u} 
    + \varepsilon^3\ \ol{ \llbracket\llbracket\llbracket\rho\rrbracket L\rrbracket \rho\rrbracket L}\  \pd_t^{\,4}\ul{u}} = 0
    \end{align*}
    and 
    \begin{align*}
    & \sigmaterm{-\pd_x\ul{\sigma} 
    + \varepsilon\ \ol{ \llbracket L \rrbracket \rho }\  \pd_t^{\,2} \ul{\sigma} 
    - \varepsilon^2\ \ol{ \llbracket\llbracket L \rrbracket\rrbracket \rho}\  \pd_x\pd_t^{\,2}\ul{\sigma} 
    + \varepsilon^3\ \ol{ \llbracket\llbracket\llbracket L \rrbracket\rrbracket\rrbracket \rho}\  \pd_x^{\,2}\pd_t^{\,2}\ul{\sigma} 
    + \varepsilon^3\ \ol{ \llbracket\llbracket\llbracket L\rrbracket \rho\rrbracket L \rrbracket \rho}\  \pd_t^{\,4}\ul{\sigma}} \\[0.5em]
    & \uterm{+\ol{\rho}\,\pd_t \ul{u} 
    + \varepsilon^2\ \ol{ \llbracket\llbracket\rho\rrbracket L \rrbracket \rho}\  \pd_t^{\,3}\ul{u} \ 
   \boxed{ - \varepsilon^3\ \ol{ \llbracket\llbracket\llbracket \rho\rrbracket L\rrbracket\rrbracket \rho}\  \pd_x\pd_t^{\,3}\ul{u} 
    - \varepsilon^3\ \ol{ \llbracket\llbracket\llbracket \rho\rrbracket \rrbracket L\rrbracket \rho}\  \pd_x\pd_t^{\,3}\ul{u}}} = 0.
    \end{align*}
    }

\end{ex}

Although the boxed cancellations observed in the above example could have been applied directly throughout Section~\ref{sec:homogenizedequations},
we deferred the use of the reversal identity \eqref{reversalidentity} to separate the core derivation from subsequent algebraic simplifications. 
 In the following lemma, 
we express the equations \eqref{TheHomogenizedEq1DeltaOrderN*}--\eqref{TheHomogenizedEq2DeltaOrderN*} in terms of differential operators to capture the internal cancellations as well as $\varepsilon$-parity, paving the way for the operator determinant property in Section \ref{sec:properties}.

\begin{lem}[Parity structure]\label{ABCDparitylemma} 
For any $N^*\in\mathbb{N}$, the system \eqref{TheHomogenizedEq1DeltaOrderN*}--\eqref{TheHomogenizedEq2DeltaOrderN*} can be written in the form
\begin{equation}\label{ABCDsystem}
\left\{
\begin{aligned}
    \cala_{N^*}(\varepsilon)\ul{\sigma} + \calb_{N^*}(\varepsilon)\ul{u} &= 0,\\[0.5em]
    \calc_{N^*}(\varepsilon)\ul{\sigma} + \cald_{N^*}(\varepsilon)\ul{u} &= 0,
\end{aligned}
\right.
\end{equation}
where $\cala_{N^*},\dots,\cald_{N^*}$ are obtained by discarding all terms of
order higher than~$\varepsilon^{N^*}$ from the formal operator power series
\begin{align*}
\cala(\varepsilon) &:= \ol{L}\,\pd_t + \sum_{n\ge2}%
(-1)^{n}\mathlarger{\mathlarger{\mathlarger{\Bigg(}}}\sum_{\ell=1}^{\lfloor\frac{n}{2}\rfloor}\left(\mathlarger{\mathlarger{\sum}}_{ \stackrel{k_j\in\mathbb{N}^+ \emph{ and}}{\sum_{j=1}^{2\ell}k_j=n} }\abiELR\right) \pd_x^{n-2\ell}\, \pd_t^{\,2\ell+1}\mathlarger{\mathlarger{\mathlarger{\Bigg)}}}\varepsilon^n, \\[0.8em]
\calb(\varepsilon) &:= -\pd_x - \sum_{n\ge 1} (-1)^{n}\mathlarger{\mathlarger{\mathlarger{\Bigg(}}}\sum_{\ell=1}^{\lceil\frac{n}{2}\rceil}\left(\mathlarger{\mathlarger{\sum}}_{ \stackrel{k_j\in\mathbb{N}^+ \emph{ and}}{\sum_{j=1}^{2\ell-1}k_j=n} }\abiORL\right) \pd_x^{n+1-2\ell}\,\pd_t^{\,2\ell}\mathlarger{\mathlarger{\mathlarger{\Bigg)}}}\varepsilon^n, \\[0.8em]
\calc(\varepsilon) &:= -\pd_x - \sum_{n\ge 1} (-1)^{n}\mathlarger{\mathlarger{\mathlarger{\Bigg(}}}\sum_{\ell=1}^{\lceil\frac{n}{2}\rceil}\left(\mathlarger{\mathlarger{\sum}}_{ \stackrel{k_j\in\mathbb{N}^+ \emph{ and}}{\sum_{j=1}^{2\ell-1}k_j=n} }\abiOLR\right) \pd_x^{n+1-2\ell}\,\pd_t^{\,2\ell}\mathlarger{\mathlarger{\mathlarger{\Bigg)}}}\varepsilon^n, \\[0.8em]
\cald(\varepsilon) &:= \ol{\rho}\,\pd_t + \sum_{n\ge2} (-1)^{n}\mathlarger{\mathlarger{\mathlarger{\Bigg(}}}\sum_{\ell=1}^{\lfloor\frac{n}{2}\rfloor}\left(\mathlarger{\mathlarger{\sum}}_{ \stackrel{k_j\in\mathbb{N}^+ \emph{ and}}{\sum_{j=1}^{2\ell}k_j=n} }\abiERL\right) \pd_x^{n-2\ell}\, \pd_t^{\,2\ell+1}\mathlarger{\mathlarger{\mathlarger{\Bigg)}}}\varepsilon^n.
\end{align*}
Then the series satisfy the parity relations
\[
\cala(\varepsilon) = \cala(-\varepsilon), \quad \cald(\varepsilon) = \cald(-\varepsilon), \quad \text{and} \quad \calb(\varepsilon) = \calc(-\varepsilon).
\]
Equivalently, the matrix of formal operator power series
\begin{equation}\label{calmoperatormatrix}
\calm(\varepsilon):=\begin{bmatrix}\cala(\varepsilon)&\calb(\varepsilon)\\ \calc(\varepsilon)&\cald(\varepsilon)\end{bmatrix}
\end{equation}
satisfies $\calm(-\varepsilon)=\calm(\varepsilon)^{\top}$. The same relations
hold for the truncations, since truncation acts on each power of $\varepsilon$
separately; in particular,
$\calm_{N^*}(-\varepsilon)=\calm_{N^*}(\varepsilon)^{\top}$ for
$\calm_{N^*}:=\begin{bsmallmatrix}\cala_{N^*}&\calb_{N^*}\\ \calc_{N^*}&\cald_{N^*}\end{bsmallmatrix}$.
\end{lem}
\begin{proof}

\textbf{Even parity of $\cala$ and $\cald$.} 
Consider the terms of order $\varepsilon^n$ in $\mathcal{A}(\varepsilon)$ for an \textit{odd} integer $n \ge 3$. For each fixed $\ell \in [1, \lfloor n/2 \rfloor]$, the coefficient of the differential operator $\partial_x^{n-2\ell}\partial_t^{2\ell+1}\varepsilon^n$ is given by summing 
$\abiELR$
over all index tuples $(k_1, \ldots, k_{2\ell})$ satisfying $\sum_{j=1}^{2\ell} k_j = n$. Now the map $(k_1, \dots, k_{2\ell}) \mapsto (k_{2\ell}, \dots, k_1)$ defines a bijection on this set of tuples. By the reversal identity \eqref{reversalidentity}, %
each pair satisfies
\[
\abiELR = 
- {\fraki^{L,\rho}_{( k_{2\ell},\ldots,k_1)}}.
\]
Summing over all tuples therefore yields zero. Because this cancellation holds independently for each fixed $\ell$, all odd powers of $\varepsilon$ in $\cala(\varepsilon)$ vanish, establishing $\cala(\varepsilon) = \cala(-\varepsilon)$. By the exchange symmetry \eqref{transformPair}, $\cald(\varepsilon)$ inherits the parity property of $\cala(\varepsilon)$, giving $\cald(\varepsilon) = \cald(-\varepsilon)$.

\textbf{The relation $\calb(\varepsilon) = \calc(-\varepsilon)$.}
Let $n$ denote the exponent of $\varepsilon$ in the expansions; the case $n=0$ is clear.
 For any fixed $n \ge 1$ and fixed $\ell \in [1, \lceil n/2 \rceil]$, consider a single term in $\calb(\varepsilon)$ corresponding to an index tuple $(k_1, \ldots, k_{2\ell-1})$ satisfying $\sum_{j=1}^{2\ell-1} k_j = n$:
\[
 -(-1)^n\, \abiORL \partial_x^{n+1-2\ell}\partial_t^{2\ell} \varepsilon^n.
\]
Using the reversal map $(k_1, \dots, k_{2\ell-1}) \mapsto (k_{2\ell-1}, \dots, k_1)$ as a bijection, there is a corresponding term
\[
- (-1)^n \, {\fraki^{L,\rho}_{( k_{2\ell-1},\ldots,k_1 )}} \partial_x^{n+1-2\ell}\partial_t^{2\ell} (-\varepsilon)^n
\]
in $\calc(-\varepsilon)$. But by the reversal identity \eqref{reversalidentity}, %
we have
\[
\abiORL = (-1)^n \, {\fraki^{L,\rho}_{( k_{2\ell-1},\ldots,k_1 )}},
\]
so the extra $(-1)^n$ factor from $(-\varepsilon)^n$ is directly absorbed, rendering the paired terms in $\calb(\varepsilon)$ and $\calc(-\varepsilon)$ identical.

\end{proof}

By taking into account the internal cancellations, the operators $\cala(\varepsilon)$ and $\cald(\varepsilon)$ have the following simplified form.

\begin{cor}[Simplified diagonal entries]\label{simplifiedAD}
The homogenized system in Theorem~\ref{mainthm} can equivalently be written
as~\eqref{ABCDsystem}, with $\calb$ and $\calc$ as in
Lemma~\ref{ABCDparitylemma}, and with the formal operator power series
$\cala$ and $\cald$ given by

\begin{align*}
\cala(\varepsilon) &= \ol{L}\,\pd_t + \sum_{m\ge1} \mathlarger{\mathlarger{\mathlarger{\Bigg(}}}\sum_{\ell=1}^{m}\left(\mathlarger{\mathlarger{\sum}}_{ \stackrel{k_j\in\mathbb{N}^+ \emph{ and}}{\sum_{j=1}^{2\ell}k_j=2m} }\abiELR\right) \pd_x^{2m-2\ell}\, \pd_t^{\,2\ell+1}\mathlarger{\mathlarger{\mathlarger{\Bigg)}}}\varepsilon^{2m}, \\[0.8em]
\cald(\varepsilon) &= \ol{\rho}\,\pd_t + \sum_{m\ge1} \mathlarger{\mathlarger{\mathlarger{\Bigg(}}}\sum_{\ell=1}^{m}\left(\mathlarger{\mathlarger{\sum}}_{ \stackrel{k_j\in\mathbb{N}^+ \emph{ and}}{\sum_{j=1}^{2\ell}k_j=2m} }\abiERL\right) \pd_x^{2m-2\ell}\, \pd_t^{\,2\ell+1}\mathlarger{\mathlarger{\mathlarger{\Bigg)}}}\varepsilon^{2m}.
\end{align*}

\end{cor}

In the notation of Theorem~\ref{thm:homogenized}, the coefficients are the sums
of the integrals~\eqref{abiORLconcrete}--\eqref{abiOLRconcrete} over all
compositions of~$n$ of length~$m$: for $(f,g)=(L,\rho)$ or $(\rho,L)$,
\begin{equation}\label{eq:frakCdef}
  \frakC^{f,g}_{n,m}:=\sum_{\substack{k_j\in\mathbb{N}^+\\ k_1+\dots+k_m=n}}
  \fraki^{f,g}_{(k_1,\dots,k_m)} .
\end{equation}

\begin{proof}[Proof of Theorem~\ref{thm:homogenized}]
By Lemma~\ref{ABCDparitylemma} and Corollary~\ref{simplifiedAD}, the
homogenized equations of order~$N^*$ are the system~\eqref{ABCDsystem}. By the
definition~\eqref{eq:frakCdef}, the coefficients of the series $\cala,\dots,\cald$
in these two statements are exactly the constants $\frakC^{f,g}_{n,m}$
of~\eqref{eq:abcd}: in $\calb$ and $\calc$, we use
$(-1)^n\varepsilon^n=(-\varepsilon)^n$, and in $\cala$ and $\cald$ only the
even orders $n=2m$ occur. The parity relations are those of
Lemma~\ref{ABCDparitylemma}.
\end{proof}

\section{The homogenized equations in operator form}\label{sec:operatorform}

Sections~\ref{sec:basicrecursion} and~\ref{sec:homogenizedequations} derived
the homogenized equations componentwise, keeping track of every coefficient.
The same derivation can be written in a few lines if we collect the two
unknowns in a vector and the two equations in one operator. This operator form
does not replace the explicit coefficients, but it shows the structure behind
them: the words of Section~\ref{sec:basicrecursion} are the terms of a power
of a single operator, the hierarchy of homogenized equations is a Neumann
series, and the symmetry of Theorem~\ref{thm:homogenized} becomes a
consequence of integration by parts. It is also the key to the comparison
with the exact dispersion relation in Section~\ref{sec:bloch}.

\begin{center}
\fbox{\parbox{0.92\linewidth}{%
\textbf{Notation.} From now on, we collect the unknowns of the two-scale
system~\eqref{dy}, their expansion terms, and their cell averages in vectors,
and we use the componentwise double bracket~$\mathfrak D$, the coefficient
matrix~$\mathbb A$, the permutation matrix~$P$, and the operator~$\mathcal G$
of the wave system:
\begin{equation}\label{eq:operatornotation}
\begin{gathered}
  W:=(\sigma,u)^\top,\quad
  W_q:=(\sigma_q,u_q)^\top,\quad
  \ul{W}_q:=(\ul{\sigma}_q,\ul{u}_q)^\top,\quad
  \ul{W}:=(\ul{\sigma},\ul{u})^\top,\quad
  \mathfrak D W:=(\db{\sigma},\db{u})^\top,\\[0.5ex]
  \mathbb A(y):=\begin{psmallmatrix}L(y)&0\\ 0&\rho(y)\end{psmallmatrix},\quad
  P:=\begin{psmallmatrix}0&1\\ 1&0\end{psmallmatrix},\quad
  \mathcal G:=\mathbb A(y)\,\pdt-P\,\pdx .
\end{gathered}
\end{equation}
}}
\end{center}

With this notation, the wave system~\eqref{wave-equation} reads
$\mathbb A(x/\varepsilon)\,\pdt W-P\,\pdx W=0$: the material enters only
through the diagonal matrix~$\mathbb A$, and the two equations are coupled only
through the matrix~$P$ in front of the spatial derivative. Both matrices are
symmetric, so the system is symmetric hyperbolic, and this is what
ultimately produces the symmetry of the homogenized equations. The two-scale
system~\eqref{dy} reads $\mathcal G W=\varepsilon^{-1}P\,\pd_y W$, that is,
$\pd_y W=\varepsilon\,P\mathcal G W$, its order-by-order
form~\eqref{collection} reads $\pd_y W_q=P\mathcal G W_{q-1}$, and the
averaged equations~\eqref{averageduRHS}--\eqref{averagedsigmaRHS} read
$\avg{\mathcal G W_N}=0$. Since $\pdx$ and $\pdt$ commute with all operations
in~$y$, we may treat them as commuting scalars when we transpose matrices or
move factors inside cell averages.

\begin{prop}[Operator form]\label{prop:operatorform}
The basic recursion~\eqref{basicrecursionagain}--\eqref{basicrecursioninitialconditionsagain}
reads $W_q=\ul{W}_q+\mathfrak D P\mathcal G\,W_{q-1}$ for $q\ge1$, with
$W_0=\ul{W}_0$, and its solution is
\begin{equation}\label{eq:operatorform-correctors}
  W_q=\sum_{n=0}^{q}(\mathfrak D P\mathcal G)^n\,\ul{W}_{q-n}.
\end{equation}
Moreover, for every $y$-independent vector~$\mathsf v$, the operator
matrix~$\calm(\varepsilon)$ from~\eqref{calmoperatormatrix} satisfies
\begin{equation}\label{eq:operatorform-M}
  \calm(\varepsilon)\,\mathsf v=\sum_{n\ge0}\varepsilon^n\,\calm_{(n)}\,\mathsf v,
  \qquad\text{with}\quad
  \calm_{(n)}\,\mathsf v:=\avg{\mathcal G(\mathfrak D P\mathcal G)^n\mathsf v},
\end{equation}
that is, formally,
$\calm(\varepsilon)\,\mathsf v
=\avg{\mathcal G\,(I-\varepsilon\mathfrak D P\mathcal G)^{-1}\mathsf v}$,
where $I$ is the identity.
\end{prop}

\begin{proof}
The two components of $W_q=\ul{W}_q+\mathfrak D P\mathcal G\,W_{q-1}$ are
\eqref{sqagain} and~\eqref{uqagain}. Formula~\eqref{eq:operatorform-correctors} follows
by induction on~$q$:
\[
  W_q=\ul{W}_q+\mathfrak D P\mathcal G\sum_{n=0}^{q-1}(\mathfrak D P\mathcal G)^n\,\ul{W}_{q-1-n}
  =\sum_{n=0}^{q}(\mathfrak D P\mathcal G)^n\,\ul{W}_{q-n}.
\]
Inserting~\eqref{eq:operatorform-correctors} into the averaged equations
$\avg{\mathcal G W_N}=0$ gives
$\sum_{n=0}^{N}\calm_{(n)}\ul{W}_{N-n}=0$. Multiplying by $\varepsilon^N$,
summing over~$N$, and replacing
$\sum_{k}\varepsilon^k\ul{W}_k$ by~$\ul{W}$ as in
Section~\ref{sec:homogenizedequations}, we obtain
$\sum_n\varepsilon^n\calm_{(n)}\ul{W}=0$. This is the computation of
Section~\ref{sec:homogenizedequations} without coordinates; hence the
coefficient of $\varepsilon^n$ in $\calm(\varepsilon)$ is~$\calm_{(n)}$.
\end{proof}

For $n=0$, the proposition gives
$\calm_{(0)}=\ol{\mathbb A}\,\pdt-P\,\pdx$, the averaged
system~\eqref{averagedsystemintro} with the cell averages $\ol{L}$
and~$\ol{\rho}$; each further power of $\mathfrak D P\mathcal G$ adds one order
in~$\varepsilon$. Since $P^2=I$, the two summands of
$\mathfrak D P\mathcal G=\pdt\,\mathfrak D P\mathbb A-\pdx\,\mathfrak D$ are
exactly the substitution rules $\ruleA$ and $\ruleB$ of
Section~\ref{sec:basicrecursion}. Expanding $(\mathfrak D P\mathcal G)^n$
therefore produces one term for each word of length~$n$, with the letters in
reverse order, because the first substitution produces the outermost bracket.
Applied to a $y$-independent vector, every term whose innermost factor is
$\pdx\mathfrak D$ vanishes, since $\mathfrak D$ annihilates constants; these are
the words with leftmost letter~$\ruleB$. Lemma~\ref{lem:compositionform} is
thus the evaluation of $(\mathfrak D P\mathcal G)^n$ on $y$-independent
vectors, and the constants $\frakC^{f,g}_{n,m}$ of
Theorem~\ref{thm:homogenized} are the entries of~$\calm_{(n)}$, sorted by
powers of $\pdx$ and~$\pdt$.

In this form, the symmetry of the homogenized equations has a short proof. It
uses only two facts: the operator $\mathcal G$ is symmetric, because
$\mathbb A$ and $P$ are, and by Proposition~\ref{prop:IBP}, the double bracket
changes sign when it is moved from one factor of a cell average to the other.

\begin{prop}[Symmetry]\label{prop:operatorsymmetry}
For every $n\ge0$, $\calm_{(n)}^\top=(-1)^n\,\calm_{(n)}$. Equivalently,
$\calm(-\varepsilon)=\calm(\varepsilon)^\top$.
\end{prop}

\begin{proof}
We regard $\pdx$ and $\pdt$ as commuting indeterminates, i.e., we work with
the symbols of the operators. Let $\mathsf v_1$ and $\mathsf v_2$ be constant
vectors, and let $F_1$ and $F_2$ be $1$-periodic vector functions of~$y$. Applying
Proposition~\ref{prop:IBP} to each component, and using that $P$ is symmetric
and commutes with~$\mathfrak D$, gives
$\avg{F_2^\top\mathfrak D P F_1}=-\avg{(\mathfrak D P F_2)^\top F_1}$. Moreover,
$\mathcal G^\top=\mathcal G$. Moving the $n+1$ factors $\mathcal G$ and the
$n$ factors $\mathfrak D P$ one by one from~$\mathsf v_1$ to~$\mathsf v_2$, we
obtain
\[
  \mathsf v_2^\top\,\avg{\mathcal G(\mathfrak D P\mathcal G)^n\mathsf v_1}
  =(-1)^n\,\mathsf v_1^\top\,\avg{\mathcal G(\mathfrak D P\mathcal G)^n\mathsf v_2},
\]
that is, $\calm_{(n)}^\top=(-1)^n\calm_{(n)}$.
\end{proof}

Proposition~\ref{prop:operatorsymmetry} contains the parity statements of
Lemma~\ref{ABCDparitylemma}: the diagonal entries of $\calm_{(n)}$ vanish for
odd~$n$, and its off-diagonal entries $\calb_{(n)}$ and $\calc_{(n)}$ satisfy
$\calb_{(n)}=(-1)^n\calc_{(n)}$. The componentwise proof of that lemma, via the
reversal identity of Proposition~\ref{prop:reversal}, is the same argument
written in coordinates.

\section{Properties of the homogenized equations}\label{sec:properties}

\subsection{Construction of higher-order homogenized scalar wave equations}

\begin{center}
\fbox{\parbox{0.92\linewidth}{%
\textbf{Notation.} From now on, we fix the approximation order and denote it
simply by~$N$; it plays the role of $N^*$ in
Section~\ref{sec:homogenizedequations}, where $N$ served as a running index.
With the vector $\ul{W}=(\ul{\sigma},\ul{u})^{\top}$ of averaged unknowns
from~\eqref{eq:operatornotation}, the homogenized equations of order~$N$ read
$\calm_N(\varepsilon)\,\ul{W}=0$. Both components of $\ul{W}$ will satisfy the
same scalar equation, and we use $\ul{w}$ to denote either of them.}}
\end{center}

Given the approximation order ${\order}(\varepsilon^{N})$, we
decouple the homogenized system in Lemma \ref{ABCDparitylemma} 
and transform it to a pair of  scalar equations. The resulting scalar operator acting on $\ul{\sigma}$ (or $\ul{u}$) can be interpreted as a d'Alembertian wave operator augmented with higher-order dispersive correction terms ($\pd_x^4, \pd_x^6, \dots$). 

Since the differential operators $\pd_t$ and $\pd_x$ and the constant
coefficients {commute} with one another, the entries of
$\calm_N=\begin{bsmallmatrix}\cala_N&\calb_N\\ \calc_N&\cald_N\end{bsmallmatrix}$
can be multiplied like polynomials in the two variables $\pd_t$ and $\pd_x$
(with $\varepsilon$ as a parameter). Hence we can use the classical concept of
the {adjugate matrix} from linear algebra:
\[
  \operatorname{adj}(\calm_N):=\begin{bmatrix}\cald_N&-\calb_N\\ -\calc_N&\cala_N\end{bmatrix}
  \quad\text{satisfies}\quad
  \operatorname{adj}(\calm_N)\,\calm_N=\det(\calm_N)\,I,
  \qquad
  \det(\calm_N):=\cala_N\cald_N-\calb_N\calc_N .
\]
So when the system
\begin{equation}\label{operatormatrixequation}
  \calm_N\,\ul{W}=0
\end{equation}
is left multiplied by $\operatorname{adj}(\calm_N)$, we get the
\textit{decoupled} pair of equations
\[
  \det(\calm_N)\,\ul{\sigma}=0,\qquad \det(\calm_N)\,\ul{u}=0.
\]

The following lemma describes a symmetry property of the operator determinant $\det\calm_N$.

\begin{lem}[Even determinant]\label{operatordeterminantparity}
For every $N$, $\det\calm_N$ contains only even powers of~$\varepsilon$. The
same holds for $\det\calm:=\cala\cald-\calb\calc$, the determinant of the
matrix of formal operator power series of Lemma~\ref{ABCDparitylemma}.
\end{lem}
\begin{proof}
By Lemma~\ref{ABCDparitylemma}, $\cala_N$ and $\cald_N$ are even functions
of~$\varepsilon$ and $\calb_N(\varepsilon)=\calc_N(-\varepsilon)$. Hence
\[
  \det\calm_N(-\varepsilon)
  =\cala_N(\varepsilon)\cald_N(\varepsilon)-\calc_N(\varepsilon)\calb_N(\varepsilon)
  =\det\calm_N(\varepsilon),
\]
since the entries commute. The same computation applies to $\calm$.
\end{proof}
\begin{rem}[Truncation and determinant]\label{rem:truncdet}
The determinant $\det\calm_N$ is not the truncation of $\det\calm$ at
order~$\varepsilon^N$: products of terms of $\calm_N$ produce powers of
$\varepsilon$ up to~$\varepsilon^{2N}$. Since $\calm_N$ and $\calm$ agree up to
order~$\varepsilon^N$, so do $\det\calm_N$ and $\det\calm$; the higher-order
terms of $\det\calm_N$ are incomplete and carry no information about the
medium beyond order~$\varepsilon^N$. This is why the dispersion ratio in Section~\ref{sec:dispersionratio} is
defined from $\det\calm$, and why only its coefficients up to
order~$\varepsilon^N$ can be computed from~$\calm_N$.
\end{rem}

\subsubsection{${\order}\left(\varepsilon^2\right)$  approximation}\label{sec:homogenizedwaveequationseps12}

Taking $N=1$ in 
Lemma \ref{ABCDparitylemma},
the operator matrix in \eqref{operatormatrixequation} is 
\[
\calm_1 = \begin{bmatrix} 
\ol{L}\, \partial_t & -\partial_x + \varepsilon \ \ol{ \llbracket\rho\rrbracket L }\  \partial_t^2 \\[10pt] 
-\partial_x + \varepsilon \ \ol{ \llbracket L\rrbracket \rho } \  \partial_t^2 & \ol{\rho}\, \partial_t 
\end{bmatrix},
\]
so the scalar equation $\det({\calm_1})\ul{w}=0$ becomes
\begin{equation}\label{scalarwaveeps2}
    \ol{L}\ol{\rho}\, \pd_t^2 \ul{w}= \pd_x^2 \ul{w}+{{\order}(\varepsilon^2)},
\end{equation}
where we have taken into account that the terms linear in $\varepsilon$ must cancel due to Lemma \ref{operatordeterminantparity}.

\subsubsection{${\order}\left(\varepsilon^4\right)$  approximation}\label{sec:homogenizedwaveequationseps4}

For $N=2$, the equations of Example~\ref{ex:direct-N2} give the operator matrix
\[
\calm_2=\begin{bmatrix} 
\ol{L}\, \partial_t + \varepsilon^2 \ \ol{ \llbracket \llbracket L \rrbracket \rho \rrbracket L }\  \partial_t^3 
& -\partial_x + \varepsilon \ \ol{\llbracket\rho\rrbracket L }\  \partial_t^2 - \varepsilon^2 \ \ol{ \llbracket \llbracket \rho \rrbracket \rrbracket L }\  \partial_x \partial_t^2 \\[14pt] 
-\partial_x + \varepsilon \ \ol{ \llbracket L\rrbracket \rho }\  \partial_t^2 - \varepsilon^2 \ \ol{ \llbracket \llbracket L \rrbracket \rrbracket \rho} \  \partial_x \partial_t^2 
& \ol{\rho}\, \partial_t + \varepsilon^2 \ \ol{ \llbracket \llbracket \rho \rrbracket L \rrbracket \rho} \  \partial_t^3 
\end{bmatrix},
\]
from which---using Lemma \ref{operatordeterminantparity} again---we get 
\[
\det({\calm_2})= \ol{L}\  \ol{\rho}\, \partial_t^2 - \partial_x^2 
+ 2\varepsilon^2 \  \ol{ \llbracket \rho \rrbracket \db{L} } \  \partial_x^2 \partial_t^2 +\]
\[
  \varepsilon^2 \left[ \ol{L} \left(\ol{ \llbracket \llbracket \rho \rrbracket L \rrbracket \rho}\right) + \ol{\rho} \left(\ol{ \llbracket \llbracket L \rrbracket \rho \rrbracket L}\right)  
  + \left( \ol{ \llbracket\rho\rrbracket L }\right)^2  \right] \partial_t^4 +  {{\order}(\varepsilon^4)}.
\]
Now we apply the following transformation: we keep the leftmost $\partial_t^2$ operator but convert the other even-order time derivatives to spatial ones by using the relations 
\begin{equation}\label{DT2toDX2conversion}
    \pd_t^2 = \Lbarinv\rbarinv%
    \pd_x^2 +{{\order}(\varepsilon^2)} \quad\text{ and} \quad \pd_t^4 = \Lbarinvsq\rbarinvsq%
    \,\pd_x^4 +{{\order}(\varepsilon^2)} 
\end{equation}
which follow from~\eqref{scalarwaveeps2}. These relations are not operator
identities: they hold when both sides are applied to a solution~$\ul{w}$ with
$\varepsilon$-bounded derivatives
(Definition~\ref{dfn:asymptoticequivalence}). Since the coefficients of
$\pd_x^2\pd_t^2$ and $\pd_t^4$ in $\det({\calm_2})$ already include
$\varepsilon^2$, the substitutions change $\det({\calm_2})\ul{w}$ only by
$\order(\varepsilon^4)$, so on such solutions we obtain the following
equivalent form, in which both sides are understood as applied to~$\ul{w}$:
\begin{equation}\label{scalarwaveeps3}
    \det({\calm_2})= \ol{L}\, \ol{\rho}\, \partial_t^2 - \partial_x^2 +
\end{equation}
\[
 \varepsilon^2\left[ \frac{ 2\ \ol{ \llbracket \rho \rrbracket \db{L}}}{\ol{L}\, \ol{\rho} }  +
  \frac{ \ol{L} \left(\ol{ \llbracket \llbracket \rho \rrbracket L \rrbracket \rho}\right) + \ol{\rho} \left(\ol{ \llbracket \llbracket L \rrbracket \rho \rrbracket L}\right)  
  + \left( \ol{ \llbracket\rho\rrbracket L }\right)^2  }{\left(\ol{L}\right)^2 (\ol{\rho})^2 } \, \right]\partial_x^4+  {{\order}(\varepsilon^4)}.
\]

\begin{rem}[Comparison with Kevorkian and Bosley]
The operator \eqref{scalarwaveeps3} also appears in \cite[Section 4.2.2]{KevorkianBosley1998}, however, their coefficients $\nu$  and $\kappa$ contain a typo: instead of the fluctuating part operator, the double bracket operator is needed inside the definite integrals in their formula (4.24).
\end{rem}

\begin{rem}[Higher-order scalar equations]\label{O6approxremark}
Using the same approach, one can construct scalar equations of arbitrarily
high order by choosing $N$ in Lemma~\ref{ABCDparitylemma} (and
Corollary~\ref{simplifiedAD}) large enough; we first did this in
\textit{Mathematica}, up to order~$\varepsilon^6$.
Section~\ref{sec:dispersionratio} organizes this systematically: by
Proposition~\ref{prop:dispersionratio}, the scalar equation of every order is
determined by the coefficients $r_n$ of the dispersion ratio. For example, up
to terms of order~$\varepsilon^6$, the normal form~\eqref{eq:scalarnormalform}
reads
\[
  \pdt^2\ul{w}
  =c_0^2\left(\pdx^2-r_1\,\varepsilon^2\pdx^4+r_2\,\varepsilon^4\pdx^6\right)\ul{w},
\]
with $r_1$ and $r_2$ given explicitly in Proposition~\ref{prop:r2}.
\end{rem}

\subsection{The dispersion ratio}\label{sec:dispersionratio}

In the $\order(\varepsilon^4)$ computation above, the scalar equation
$\det(\calm_2)\,\ul{w}=0$ contained the mixed derivative $\pdx^2\pdt^2$ and the
higher time derivative $\pdt^4$, both multiplied by $\varepsilon^2$. We removed
them with the leading-order equation
$\pdt^2=\Lbarinv\rbarinv\pdx^2+\order(\varepsilon^2)$, a scalar version of the
\textit{Boussinesq trick}. What remains is an equation with a single second time
derivative and only spatial derivatives elsewhere. Repeating this order by
order, one obtains for every $N$ an equation of the form
\begin{equation}\label{eq:scalarnormalform}
  \pdt^2\ul{w}=c_0^2\,\pdx^2\,R(-\varepsilon^2\pdx^2)\,\ul{w}
  \end{equation}
with
\begin{equation}\label{c0definition}
 c_0:=\big(\ol{L}\,\ol{\rho}\big)^{-1/2},
\end{equation}
where $R(s)=1+r_1s+r_2s^2+\cdots$ is a power series; Allaire, Lamacz, and Rauch
\cite{allaire2022crime} call an equation of this type a normal form. The
meaning of $R$ is best seen for plane waves $e^{\imath(\xi x-\omega t)}$, for
which~\eqref{eq:scalarnormalform} gives $\omega^2=c_0^2\xi^2R(\varepsilon^2\xi^2)$.
Thus $c_0$ is the speed of long waves, and $R(\varepsilon^2\xi^2)=\big(c(\xi)/c_0\big)^2$
is the squared ratio of the phase speed $c(\xi)=\omega/\xi$ of a wave with
wavenumber~$\xi$ to the long-wave speed. We therefore call $R$ the
\emph{dispersion ratio}. It contains, in a single scalar series, all
information about the dispersion of the homogenized medium. We now show that $R$ exists and is unique at every order. The proof uses three
properties of $\det\calm$: each of its terms of order $\varepsilon^n$ has total
derivative order $n+2$; it contains only even powers of $\pdt$ and of
$\varepsilon$; and its leading-order part $\ol{L}\,\ol{\rho}\,\pdt^2-\pdx^2$ is
nondegenerate. Existence and uniqueness then follow from the formal implicit
function theorem.

\begin{ex}[The dispersion ratio for $N=2$]\label{ex:dispersionratio-N2}
By the integration-by-parts identity~\eqref{dbIBPproperty},
$\avg{\db{\rho}\db{L}}=-\bet$, so the coefficient of $\varepsilon^2\pdx^4$
in~\eqref{scalarwaveeps3} is exactly $r_1$ as defined in~\eqref{def:r1coeff}.
Hence, up to $\order(\varepsilon^4)$, the equation $\det(\calm_2)\,\ul{w}=0$ reads
$\pdt^2\ul{w}=c_0^2\,\pdx^2\big(1-r_1\varepsilon^2\pdx^2\big)\ul{w}$, that is,
$R(s)=1+r_1s+\order(s^2)$, and plane waves satisfy
$\omega^2=c_0^2\xi^2\big(1+r_1\varepsilon^2\xi^2\big)$. Since $r_1\le0$ by
Lemma~\ref{lem:r1nonpositive}, the phase speed decreases with the wavenumber:
short waves travel more slowly. The truncated equation, however, is ill-posed:
for $\varepsilon^2\xi^2>1/|r_1|$ we get $\omega^2<0$, and the corresponding
modes grow exponentially, at a rate that is unbounded in~$\xi$. The dispersion
ratio itself is not at fault; the defect lies in using its truncation in the
form~\eqref{eq:scalarnormalform}. Section~\ref{sec:spectralfactor} shows how
to use $R$ in a stable way.
\end{ex}

\begin{prop}[The dispersion ratio]\label{prop:dispersionratio}
There is a unique real formal power series $R(s)=1+\sum_{n\ge1}r_ns^n$ with the
following properties.
\begin{enumerate}
\item The operator $\det\calm$ vanishes, as a formal power series
  in~$\varepsilon$, when $\pdt^2$ is replaced by
  $c_0^2\pdx^2R(-\varepsilon^2\pdx^2)$. In particular, every formal solution
  of~\eqref{eq:scalarnormalform} solves $\det(\calm)\,\ul{w}=0$.
\item A plane wave $e^{\imath(\xi x-\omega t)}$ for which $\omega^2/\xi^2$ is a
  formal power series in $\varepsilon\xi$ tending to $c_0^2$ as
  $\varepsilon\xi\to0$ satisfies the dispersion relation of the homogenized
  system if and only if
  \begin{equation}\label{eq:dispersionratio}
    \omega^2=c_0^2\,\xi^2\,R(\varepsilon^2\xi^2).
  \end{equation}
\item Each coefficient $r_n$ depends only on the terms of $\calm$ up to
  order~$\varepsilon^{2n}$; in particular, it can be computed from the
  truncation~$\calm_N$ whenever $2n\le N$ (Remark~\ref{rem:truncdet}), and
  $r_1$ is the coefficient defined in~\eqref{def:r1coeff}.
\end{enumerate}
\end{prop}

\begin{proof}
The idea is to write the dispersion relation of the homogenized system as a
relation between two variables, the squared scaled wavenumber and the squared
phase speed, and to solve it for the latter order by order.

We denote Fourier symbols by a hat: $\widehat{\,\cdot\,}$ is obtained by
replacing $\pdx$ by $\imath\xi$ and $\pdt$ by $-\imath\omega$. The operator
$\det\calm=\cala\cald-\calb\calc$ contains only even powers of $\pdt$, because
$\cala,\cald$ contain only odd and $\calb,\calc$ only even powers; it contains
only even powers of $\varepsilon$ by Lemma~\ref{operatordeterminantparity}; and
by Lemma~\ref{ABCDparitylemma}, each of its terms of order $\varepsilon^n$ has
total derivative order $n+2$. Hence
\[
\det\calm=\sum_{m\ge0}\varepsilon^{2m}\sum_{j=0}^{m+1}d_{m,j}\,
  \pdx^{2(m+1-j)}\pdt^{2j}
\]
with real coefficients $d_{m,j}$; from the leading-order part
$\ol{L}\,\ol{\rho}\,\pdt^2-\pdx^2$ we read off $d_{0,0}=-1$ and
$d_{0,1}=\ol{L}\,\ol{\rho}$. Moreover, $d_{m,j}$ depends only on the terms of
$\calm$ up to order $\varepsilon^{2m}$. Taking symbols,
$\pdx^{2k}\mapsto(-\xi^2)^k$ and $\pdt^{2j}\mapsto(-\omega^2)^j$, we find
\[
\widehat{\det\calm}=-\xi^2\,\Phi\big(\varepsilon^2\xi^2,\,\omega^2/\xi^2\big),
\qquad \text{with } 
\Phi(s,c^2):=\sum_{m\ge0}(-s)^m\sum_{j=0}^{m+1}d_{m,j}\,(c^2)^j .
\]
Thus the dispersion relation of the homogenized system is $\Phi(s,c^2)=0$, a
relation between $s=\varepsilon^2\xi^2$ and the squared phase speed
$c^2=\omega^2/\xi^2$.

We now solve $\Phi\big(s,c_0^2R(s)\big)=0$ for $R(s)=1+\sum_{n\ge1}r_ns^n$.
At order $s^0$, the equation reads $\ol{L}\,\ol{\rho}\,c_0^2-1=0$, which holds due to \eqref{c0definition}.
At order $s^n$, $n\ge1$, the coefficient $r_n$ appears only through the term
$d_{0,1}c_0^2r_n=r_n$, and all other contributions involve only
$r_1,\dots,r_{n-1}$ and the coefficients $d_{m,j}$ with $m\le n$. Hence each
$r_n$ is uniquely determined, is real, and depends only on the $d_{m,j}$ with
$m\le n$, i.e., on the terms of $\calm$ up to order $\varepsilon^{2n}$. 
This is the formal implicit function theorem; the only condition it requires
is that $c_0^2$ is a simple root of $\Phi(0,\cdot\,)$, which holds since
$\Phi(0,v)=\ol{L}\,\ol{\rho}\,v-1$ is linear with non-zero slope
$\ol{L}\,\ol{\rho}>0$.
This
proves the existence and uniqueness of $R$ and the first part of Claim~3; the
second part follows from Example~\ref{ex:dispersionratio-N2}.

For Claim~1, let $\mathcal R=c_0^2\pdx^2R(-\varepsilon^2\pdx^2)$. Replacing
$\pdt^{2j}$ by $\mathcal R^j$ in $\det\calm$ gives an operator in~$x$ whose
symbol is $-\xi^2\,\Phi\big(\varepsilon^2\xi^2,c_0^2R(\varepsilon^2\xi^2)\big)=0$;
hence the operator vanishes. If $\pdt^2\ul{w}=\mathcal R\,\ul{w}$, then
$\pdt^{2j}\ul{w}=\mathcal R^j\ul{w}$ for all~$j$, and therefore
$\det(\calm)\,\ul{w}=0$.

For Claim~2, the plane wave satisfies the dispersion relation if and only if
$\Phi\big(z^2,c^2(z)\big)=0$, where $z=\varepsilon\xi$ and $c^2(z)=\omega^2/\xi^2$.
The order-by-order argument above, applied in the variable~$z$, shows that the
only formal power series $c^2(z)$ with $c^2(0)=c_0^2$ solving this equation is
$c^2(z)=c_0^2R(z^2)$, which is~\eqref{eq:dispersionratio}.
\end{proof}

\begin{rem}[Spurious modes]\label{rem:spuriousmodes}
The homogenized system of order $N\ge1$ contains time derivatives of order
higher than one, so its dispersion relation has more roots~$\omega$ than the
scalar normal form~\eqref{eq:scalarnormalform}, whose only roots are
$\omega=\pm c_0\,\xi\,R(\varepsilon^2\xi^2)^{1/2}$. For $N=1$, substituting
$e^{\imath(\xi x-\omega t)}$ into the system of
Section~\ref{sec:homogenizedwaveequationseps12} gives the dispersion relation
\[\varepsilon^2\big(\alp\big)^2\omega^4-\ol{L}\,\ol{\rho}\,\omega^2+\xi^2=0.\]
Two of its roots satisfy $\omega\approx\pm c_0\,\xi$; these are the physical,
long-wave solutions described by~$R$. When $\alp\neq0$, the other two roots have
$|\omega|$ of order $1/\varepsilon$: they are artifacts of the truncation, lie
outside the regime in which the homogenized equations are valid, and become
complex for $\varepsilon|\xi|>\ol{L}\,\ol{\rho}/(2|\alp|)$, producing unbounded
growth. These are the solutions excluded in Claim~2 of
Proposition~\ref{prop:dispersionratio}, and the scalar normal form discards them.
For $N=2$, the spurious roots are complex even for the longest waves, in
every medium in which $L$ or $\rho$ is not constant. For a solution that does not depend on~$x$, with $\pdt$ acting as multiplication
by~$\lambda$, the entries of the homogenized operator of order~$2$
(see~\eqref{direct2}) are $\cala_2=\lambda\big(\ol{L}+\varepsilon^2\gam\,\lambda^2\big)$,
$\cald_2=\lambda\big(\ol{\rho}+\varepsilon^2\gamt\,\lambda^2\big)$,
$\calb_2=\varepsilon\,\alp\,\lambda^2$ and $\calc_2=-\varepsilon\,\alp\,\lambda^2$, so
that $\det\calm_2=\lambda^2q(\varepsilon^2\lambda^2)$ with
\[
  q(\mu):=\gam\,\gamt\,\mu^2
  +\Big(\ol{L}\,\gamt+\ol{\rho}\,\gam+\big(\alp\big)^2\Big)\mu
  +\ol{L}\,\ol{\rho}.
\]
By Proposition~\ref{prop:IBP}, $\gam=-\avg{\rho\,\db{L}^2}\le0$ and
$\gamt=-\avg{L\,\db{\rho}^2}\le0$, and by the Cauchy--Schwarz inequality,
$\big(\alp\big)^2\le\ol{L}\,\avg{L\,\db{\rho}^2}$. Hence the coefficient
of~$\mu$ is at most $\ol{\rho}\,\gam$, and it is negative unless $L$ and
$\rho$ are both constant (if $L$ is constant, then $\alp=\gam=0$, and the
coefficient is $\ol{L}\,\gamt$). If $\gam\,\gamt>0$, the two roots of~$q$
have a positive product and a positive sum; otherwise $q$ is linear, with a
positive root. In either case, $q$ has a root $\mu_*$ outside $(-\infty,0]$,
and $\lambda=\mu_*^{1/2}/\varepsilon$, with the principal square root, has a
positive real part. Thus, the truncated homogenized equations of order~$2$
have spatially constant solutions $e^{\lambda t}$ that grow at a rate
proportional to $1/\varepsilon$, and by continuity of the roots, so do plane
waves of small wavenumber. This holds even for media of constant impedance,
which are non-dispersive (Remark~\ref{rem:constantimpedance}). For the
smooth and the two-layer media of Section~\ref{sec:numerics}, the same
happens for $N=3$ and~$4$, at all wavenumbers in the first Brillouin zone
(Section~\ref{sec:numerics-dispersion}).
The truncated scalar normal form has a second, different defect, a physical
branch whose frequency becomes complex at large wavenumbers
(Example~\ref{ex:dispersionratio-N2}); it is removed by the spectral factor in
Section~\ref{sec:spectralfactor}.
\end{rem}

\begin{rem}[Meaning of Proposition~\ref{prop:dispersionratio}]\label{rem:dispersionratio-meaning}
The first two claims complement each other. By Claim~1, every solution of the
scalar normal form~\eqref{eq:scalarnormalform} solves the homogenized equation
$\det(\calm)\,\ul{w}=0$. By Claim~2, conversely, the physically relevant plane
waves of the homogenized system are exactly those described by~$R$. Here
``physically relevant'' means that long waves travel with the speed $c_0$ and
that the frequency depends regularly on the wavenumber; this excludes the
spurious solutions of Remark~\ref{rem:spuriousmodes}, for which
$\omega^2/\xi^2\sim(\varepsilon\xi)^{-2}$. Thus the dispersion ratio is an
intrinsic property of the homogenized system and not an artifact of the
rewriting~\eqref{eq:scalarnormalform}: passing to the scalar normal form loses
nothing of physical relevance.
\end{rem}

\subsection{The dispersion ratio and Bloch waves}\label{sec:bloch}

The dispersion ratio (Proposition~\ref{prop:dispersionratio}) was defined algebraically, from the homogenized equations
alone. A periodic medium also has an exact dispersion relation, which describes
its time-harmonic waves without any expansion in~$\varepsilon$. In this section,
we show that in one dimension the two agree: $R$ is the Taylor series of the
acoustic branch of the exact dispersion relation, to all orders, and this
series converges. That the multiple-scale expansion and the Bloch-wave
description should lead to the same dispersion was anticipated by Santosa and
Symes~\cite[Remark~3]{santosa1991}, who could not find such a result in the
literature. For the scalar wave equation with unit density, the agreement of the
fourth-order coefficients was shown by Allaire, Briane, and
Vanninathan~\cite[Section~6]{allaire2016comparison}, and the agreement at all
orders follows, in any dimension, from the work of Duerinckx, Gloria, and
Ruf~\cite[Section~3.3]{duerinckx2024spectral}, who compare the homogenization
theorems obtained with the spectral approach and with the criminal approach.
Theorem~\ref{thm:bloch} proves it directly, for the first-order system with
both $L$ and~$\rho$ varying. In Bloch-wave homogenization, the homogenized coefficient is the Hessian of
the first Bloch eigenvalue at the origin~\cite[Proposition~3.7]{conca1997homogenization},
and the dispersive coefficients are its higher Taylor
coefficients~\cite{conca2002bloch,conca2006burnett,conca2011higher}, in practice often
computed numerically~\cite{dohnal2014bloch}; in one dimension,
Theorem~\ref{thm:bloch} gives all of them as explicit cell integrals.

We first recall the exact dispersion relation; see, e.g.,
\cite{lee1973waves,dohnal2014bloch}. For a time-harmonic solution
$\sigma=e^{-\imath\omega t}\hat\sigma(x)$, $u=e^{-\imath\omega t}\hat u(x)$
of~\eqref{wave-equation}, the vector
$Y(y):=\big(\hat\sigma(\varepsilon y),\hat u(\varepsilon y)\big)^\top$
satisfies the system of ordinary differential equations
\begin{equation}\label{eq:bloch-ode}
  Y'(y)=-\imath\,\varepsilon\omega\,P\,\mathbb A(y)\,Y(y),
\end{equation}
with $P$ and $\mathbb A$ from~\eqref{eq:operatornotation}. It depends on the
frequency only through the scaled frequency
$\varepsilon\omega$. We denote by $\mathbb T(\varepsilon\omega)$ its transfer
matrix over one period, that is, the matrix with
$Y(1)=\mathbb T(\varepsilon\omega)\,Y(0)$ for every solution. Since
$P\mathbb A=\begin{psmallmatrix}0&\rho\\ L&0\end{psmallmatrix}$ has zero trace,
$\det\mathbb T(\varepsilon\omega)=1$. A
\emph{Bloch wave} with wavenumber~$\xi$ is a non-zero solution that is
reproduced from cell to cell up to a phase, $Y(y+1)=e^{\imath\varepsilon\xi}Y(y)$.
Such a solution exists if and only if $e^{\imath\varepsilon\xi}$ is an
eigenvalue of $\mathbb T(\varepsilon\omega)$. As the two eigenvalues of
$\mathbb T(\varepsilon\omega)$ have product~$1$, this is equivalent to
\begin{equation}\label{eq:hill}
  \cos(\varepsilon\xi)=\tfrac12\operatorname{tr}\mathbb T(\varepsilon\omega),
\end{equation}
the exact dispersion relation of the periodic medium; the function
$\frac12\operatorname{tr}\mathbb T$ is known as \textit{Hill's discriminant}. Frequencies
with $\big|\frac12\operatorname{tr}\mathbb T(\varepsilon\omega)\big|\le1$ form
the pass bands, in which waves propagate; between them lie the band gaps, in
which~\eqref{eq:hill} has no real solution~$\xi$. For small $\varepsilon\omega$,
integrating~\eqref{eq:bloch-ode} twice gives
$\frac12\operatorname{tr}\mathbb T(\varepsilon\omega)
=1-\frac12\,\ol{L}\,\ol{\rho}\,\varepsilon^2\omega^2+\order(\varepsilon^4\omega^4)$,
so near the origin~\eqref{eq:hill} describes a single curve through
$(\xi,\omega)=(0,0)$ with $\omega\approx\pm c_0\,\xi$, the \emph{acoustic
branch}.

The connection with the homogenized equations becomes visible if we write a
Bloch wave as $Y(y)=e^{\imath\varepsilon\xi y}\,V(y)$; the phase condition says
precisely that $V$ is $1$-periodic. In the original variables, the Bloch wave
is then
\[
  \begin{pmatrix}\sigma\\ u\end{pmatrix}(x,t)
  =e^{\imath(\xi x-\omega t)}\,V(x/\varepsilon),
\]
a plane wave in the slow variables multiplied by a periodic function of the
fast variable. This is exactly the form of the two-scale functions
in~\eqref{dy}, for a single Fourier mode. It is therefore natural to expect
that the homogenized equations, which describe the cell averages of such
solutions, have the acoustic branch as their dispersion relation. The only
obstacle is that the homogenized equations are formal power series
in~$\varepsilon$; for a single plane wave, however, the series converges.

\begin{thm}[Dispersion ratio and Bloch waves]\label{thm:bloch}
Let $L$ and $\rho$ be positive, continuous, and $1$-periodic. Then the
dispersion ratio $R$ has a positive radius of convergence, and there is a
$\delta>0$ such that for all real $\xi$ 
and $\omega$ with $\varepsilon(|\xi|+|\omega|)<\delta$,
\[
  \cos(\varepsilon\xi)=\tfrac12\operatorname{tr}\mathbb T(\varepsilon\omega)
  \quad\Longleftrightarrow\quad
  \omega^2=c_0^2\,\xi^2\,R(\varepsilon^2\xi^2).
\]
In particular, the coefficients $r_n$ are the Taylor coefficients of the
acoustic branch of the exact dispersion relation.
\end{thm}

The proof below uses only that $L$, $\rho$, $1/L$, and $1/\rho$ are bounded, so the
theorem also holds for layered media such as those of
Proposition~\ref{prop:twolayer}.

The proof rests on two observations. First, the formal series of
Proposition~\ref{prop:operatorform} can be summed: for a single plane wave,
$\varepsilon\,\mathfrak D P\mathcal G$ becomes a bounded operator on periodic
functions of~$y$ with norm proportional to $\varepsilon(|\xi|+|\omega|)$, so
the series is a Neumann series, which converges for long waves. Second, a function of this form solves the
two-scale equations exactly if and only if it is a Bloch wave. The
determinant of the resulting $2\times2$ matrix is then an analytic function
whose zero set near the origin is, at the same time, the acoustic branch of
the exact dispersion relation and the curve described by~$R$.
 
\begin{proof}[Proof of Theorem~\ref{thm:bloch}]
We use the notation~\eqref{eq:operatornotation} and
Proposition~\ref{prop:operatorform}.
 
\textbf{Step 1.} \emph{Plane waves and convergence.}
For a function of the form $e^{\imath(\xi x-\omega t)}V(y)$, the operator
$\mathcal G$ acts on $V$ as multiplication by the matrix
$\widehat{\mathcal G}(y):=-\imath\omega\,\mathbb A(y)-\imath\xi\,P$, and
$\mathfrak D$ commutes with the factor $e^{\imath(\xi x-\omega t)}$. Hence, by
Proposition~\ref{prop:operatorform}, for a constant vector
$\mathsf v\in\mathbb C^2$ the symbol of the homogenized system is
\[
  \widehat{\calm}(\varepsilon)\,\mathsf v
  =\sum_{n\ge0}\varepsilon^n\,\avg{\widehat{\mathcal G}
   \big(\mathfrak D P\widehat{\mathcal G}\big)^n\mathsf v}.
\]
We estimate this series in the space of bounded $1$-periodic functions with
values in $\mathbb C^2$, with the norm
$\|V\|:=\sup_y|V(y)|_\infty$, where $|\cdot|_\infty$ is the maximum norm
on~$\mathbb C^2$. Since $\db{f}$ is the
zero-mean antiderivative of $f-\ol{f}$, we have $\|\mathfrak D V\|\le4\|V\|$.
With $m:=\max\big(\sup L,\sup\rho,1\big)$, we have
$\|P\widehat{\mathcal G}V\|\le m\,(|\omega|+|\xi|)\,\|V\|$, so
\[
  \big\|\varepsilon\,\mathfrak D P\widehat{\mathcal G}\big\|
  \le 4m\,\varepsilon(|\xi|+|\omega|)=:q .
\]
For $\varepsilon(|\xi|+|\omega|)<\delta_0:=1/(4m)$ we have $q<1$; the Neumann
series $\sum_n(\varepsilon\mathfrak D P\widehat{\mathcal G})^n$ converges to
$(I-\varepsilon\mathfrak D P\widehat{\mathcal G})^{-1}$, and
\begin{equation}\label{eq:bloch-resolvent}
  \widehat{\calm}(\varepsilon)\,\mathsf v
  =\avg{\widehat{\mathcal G}\,
    \big(I-\varepsilon\mathfrak D P\widehat{\mathcal G}\big)^{-1}\mathsf v}.
\end{equation}
The same estimate holds for complex $\xi$ and $\omega$. The term of
order~$\varepsilon^n$ is a homogeneous polynomial of degree $n+1$ in
$(\xi,\omega)$, so $\varepsilon\,\widehat{\calm}(\varepsilon)$ is a
convergent power series in the scaled variables $z:=\varepsilon\xi$ and
$\theta:=\varepsilon\omega$, and
$D(z,\theta):=\det\big(\varepsilon\,\widehat{\calm}(\varepsilon)\big)$ is
analytic for $|z|+|\theta|<\delta_0$.
 
\textbf{Step 2.} \emph{The zeros of $D$ are the Bloch waves.}
Let $z,\theta$ be real with $|z|+|\theta|<\delta_0$. Suppose first that there
is a Bloch wave $Y$ with wavenumber~$\xi$ and frequency~$\omega$, and write
$Y(y)=e^{\imath zy}V(y)$ with $V$ $1$-periodic and non-zero.
By~\eqref{eq:bloch-ode}, $V'=-\imath\theta\,P\mathbb A\,V-\imath z\,V
=\varepsilon\,P\widehat{\mathcal G}V$. Averaging over one period gives
$\avg{P\widehat{\mathcal G}V}=0$, hence $\avg{\widehat{\mathcal G}V}=0$, and
Proposition~\ref{dbofdy} gives
$V-\ol{V}=\db{V'}=\varepsilon\,\mathfrak D P\widehat{\mathcal G}V$.
Hence $V=(I-\varepsilon\mathfrak D P\widehat{\mathcal G})^{-1}\ol{V}$, and
by~\eqref{eq:bloch-resolvent},
$\widehat{\calm}(\varepsilon)\,\ol{V}=\avg{\widehat{\mathcal G}V}=0$.
Since $\ol{V}=0$ would force $V=0$, we have $\ol{V}\ne0$, and therefore
$D(z,\theta)=0$.
Conversely, suppose that $\widehat{\calm}(\varepsilon)\,\mathsf v=0$ for some
$\mathsf v\ne0$, and set
$V:=(I-\varepsilon\mathfrak D P\widehat{\mathcal G})^{-1}\mathsf v$.
Then $V-\varepsilon\,\mathfrak D P\widehat{\mathcal G}V=\mathsf v$ is
constant; since $\db{f}$ has zero mean, $\ol{V}=\mathsf v\ne0$.
Differentiating, and using that the derivative of $\db{f}$ is $f-\ol{f}$, we
obtain
$V'=\varepsilon\,P\widehat{\mathcal G}V-\varepsilon\,P\avg{\widehat{\mathcal G}V}
=\varepsilon\,P\widehat{\mathcal G}V$, because
$\avg{\widehat{\mathcal G}V}=\widehat{\calm}(\varepsilon)\,\mathsf v=0$. Thus
$Y(y):=e^{\imath zy}V(y)$ solves~\eqref{eq:bloch-ode} and satisfies
$Y(y+1)=e^{\imath z}Y(y)$: it is a Bloch wave. Together with the discussion
before~\eqref{eq:hill}, we conclude that, for real $z,\theta$ with
$|z|+|\theta|<\delta_0$,
\[
  \cos z=\tfrac12\operatorname{tr}\mathbb T(\theta)
  \quad\Longleftrightarrow\quad D(z,\theta)=0.
\]

\textbf{Step 3.} \emph{The zeros of $D$ near the origin are described by~$R$.}
In the notation of the proof of Proposition~\ref{prop:dispersionratio},
$\varepsilon^2\,\widehat{\det\calm}=-F(z^2,\theta^2)$ with
\[
  F(s,t):=\sum_{m\ge0}(-1)^m\sum_{j=0}^{m+1}d_{m,j}\,s^{m+1-j}\,t^{j},
\]
so $D(z,\theta)=-F(z^2,\theta^2)$. Since $D$ is analytic and contains only
even powers of $z$ and of~$\theta$, the series $F$ converges near $(0,0)$. Its
linear part is $\ol{L}\,\ol{\rho}\,t-s$, so $\pd_tF(0,0)=\ol{L}\,\ol{\rho}>0$,
and the analytic implicit function theorem gives a neighborhood of $(0,0)$ in
which the zeros of $F$ form the graph $t=T(s)$ of an analytic function with
$T(0)=0$. Moreover, $F(s,c^2s)=s\,\Phi(s,c^2)$, and
$\Phi\big(s,c_0^2R(s)\big)=0$ as a formal power series by
Proposition~\ref{prop:dispersionratio}. Hence $t=c_0^2\,s\,R(s)$ is a formal
solution of $F(s,t)=0$ with $t(0)=0$; as such a solution is unique (again
because $\pd_tF(0,0)\ne0$), $T(s)=c_0^2\,s\,R(s)$. In particular, $R$ has a
positive radius of convergence. Choosing $\delta\le\delta_0$ so small that
$|z|+|\theta|<\delta$ keeps $(z^2,\theta^2)$ in this neighborhood, we obtain
for real $z,\theta$ with $|z|+|\theta|<\delta$:
\[
  D(z,\theta)=0
  \quad\Longleftrightarrow\quad
  \theta^2=c_0^2\,z^2\,R(z^2).
\]
Combined with Step~2, and with $z=\varepsilon\xi$, $\theta=\varepsilon\omega$,
this is the claim.
\end{proof}
 
The proof also explains why the multiple-scale expansion and the Bloch-wave
description agree: for a single plane wave, the two-scale ansatz \emph{is} a
Bloch wave, and summing the hierarchy of homogenized equations amounts to
solving the cell problem exactly by a convergent Neumann series. The
restriction to small $\varepsilon(|\xi|+|\omega|)$ is the familiar one of
homogenization: the waves must be long compared with the cell.

This is also why the crime pays over long times. With $\varepsilon$-independent
expansion terms, the classical ansatz expands the phase
$e^{-\imath\omega t}$ of a plane wave in powers of~$\varepsilon$, which
produces terms growing in time, whereas the criminal ansatz keeps the
dependence of the frequency on~$\varepsilon$ inside the homogenized equation,
and hence inside the phase; by Theorem~\ref{thm:bloch}, this is the exact
phase of the acoustic Bloch wave.

For a medium without reflections, the exact dispersion relation can be written
down explicitly, and the theorem settles the equality case of
Lemma~\ref{lem:r1nonpositive} for all coefficients at once.

\begin{cor}[Constant impedance]\label{cor:constantimpedance}
$R\equiv1$ if and only if the impedance $Z=\sqrt{\rho/L}$ is constant.
\end{cor}

\begin{proof}
If $Z$ is constant, then in the travel-time coordinate
$\tau(y)=\int_0^y\sqrt{L\rho}$ the system~\eqref{eq:bloch-ode} becomes
$\frac{\mathrm dY}{\mathrm d\tau}=-\imath\,\varepsilon\omega
\begin{psmallmatrix}0&Z\\ 1/Z&0\end{psmallmatrix}Y$, whose constant matrix has
eigenvalues $\pm1$. Hence
$\frac12\operatorname{tr}\mathbb T(\varepsilon\omega)=\cos\big(\varepsilon\omega\,\tau(1)\big)$
with $\tau(1)=\ol{\rho}/Z=(\ol{L}\,\ol{\rho})^{1/2}=1/c_0$
(Remark~\ref{rem:constantimpedance}), and~\eqref{eq:hill} reads
$\cos(\varepsilon\xi)=\cos(\varepsilon\omega/c_0)$. Near the origin its
solutions are $\omega=\pm c_0\,\xi$, so $R\equiv1$ by
Theorem~\ref{thm:bloch}. Conversely, $R\equiv1$ implies $r_1=0$, and hence
$Z$ is constant by Lemma~\ref{lem:r1nonpositive}.
\end{proof}

For two-layer media, this was observed by Lee and Yang~\cite[Section~4]{lee1973waves}.

Theorem~\ref{thm:bloch} and its proof give a dictionary between the two
descriptions of long waves in a periodic medium, which we collect in
Table~\ref{tab:dictionary}.

\begin{table}[ht]
\centering
\small
\renewcommand{\arraystretch}{1.3}
\begin{tabular}{p{0.45\linewidth}p{0.45\linewidth}}
\hline
\textbf{Homogenization} & \textbf{Bloch waves}\\
\hline
two-scale plane wave $e^{\imath(\xi x-\omega t)}V(x/\varepsilon)$, with $V$
$1$-periodic
& Bloch wave $Y(y)=e^{\imath\varepsilon\xi y}V(y)$, with
$Y(y+1)=e^{\imath\varepsilon\xi}Y(y)$\\
summed correctors
$V=(I-\varepsilon\mathfrak DP\widehat{\mathcal G})^{-1}\ol{V}$
& periodic part of the Bloch wave (Bloch mode)\\
cell average $\ol{V}$, i.e., the averaged unknowns $\ul{W}$
& mean of the Bloch mode\\
homogenized equations $\widehat{\calm}(\varepsilon)\,\ol{V}=0$
& the system~\eqref{eq:bloch-ode} with the Bloch condition\\
$\det\big(\varepsilon\widehat{\calm}(\varepsilon)\big)=0$
& Hill's discriminant: $\cos(\varepsilon\xi)=\tfrac12\operatorname{tr}\mathbb T(\varepsilon\omega)$\\
$\omega^2=c_0^2\,\xi^2R(\varepsilon^2\xi^2)$
& acoustic branch near the origin\\
$c_0=1/\sqrt{\ol{L}\,\ol{\rho}}$
& slope of the acoustic branch at the origin\\
$r_1$ & Burnett (dispersion) coefficient\\
$r_n$ & Taylor coefficients of the acoustic branch\\
long waves: $\varepsilon(|\xi|+|\omega|)<\delta$
& neighborhood of the origin, below the first band gap\\
constant impedance: $R\equiv1$
& no reflections: $\tfrac12\operatorname{tr}\mathbb T(\varepsilon\omega)=\cos(\varepsilon\omega/c_0)$, all gaps closed\\
$r_1+\tfrac1{12}=c_0^2\sum_{n\ge1}\lambda_n^{-1}$ (Proposition~\ref{prop:spectralbounds})
& non-zero band edges $\lambda_n$ at $\varepsilon\xi=0$ (periodic eigenvalues, the zero eigenvalue omitted)\\
\hline
\end{tabular}
\caption{Dictionary between the homogenized equations and Bloch waves, for a
single plane wave with wavenumber~$\xi$ and frequency~$\omega$. The notation
on the left is that of Section~\ref{sec:operatorform} and of the proof of
Theorem~\ref{thm:bloch}.
}
\label{tab:dictionary}
\end{table}

\subsection{The spectral factor}\label{sec:spectralfactor}

Example~\ref{ex:dispersionratio-N2} shows that the scalar
form~\eqref{eq:scalarnormalform} is unsuitable after truncation. We therefore
return to a first-order system and look for one of the form
\begin{equation}\label{eq:ABsystem}
  A(\varepsilon\pdx)\,\pdt\stb{\sigma}=\Lbarinv\pdx\stb{u},\qquad
  B(\varepsilon\pdx)\,\pdt\stb{u}=\rbarinv\pdx\stb{\sigma},
\end{equation}
with real polynomials $A$ and $B$ satisfying $A(0)=B(0)=1$. 
We write $\stb{\sigma}$ and $\stb{u}$ for the unknowns of such a system, to
distinguish them from the averages $\ol{\sigma}$ and $\ol{u}$: as we shall see
in Section~\ref{sec:constitutivelaws}, the two pairs are closely related but do
not coincide in general.
Like the original
system~\eqref{wave-equation}, it contains a single time derivative in each
equation, and the medium enters only through the operators acting on these
time derivatives. For a plane wave $e^{\imath(\xi x-\omega t)}$,
system~\eqref{eq:ABsystem} gives
$\omega^2A(\imath\varepsilon\xi)B(\imath\varepsilon\xi)=c_0^2\xi^2$. Comparing
with~\eqref{eq:dispersionratio}, the system reproduces the dispersion ratio up
to order~$N$ if
\[
  A(z)\,B(z)=\frac{1}{R(-z^2)}+\order(z^{N+1}) .
\]
For a stable model, $\omega^2$ must moreover be real and positive for every real
wavenumber, i.e., $A(\imath\varepsilon\xi)B(\imath\varepsilon\xi)$ must be real and
positive. The simplest way to guarantee this is to take $B(z)=A(-z)$: if
$A=F$ has real coefficients, then
$F(\imath\varepsilon\xi)F(-\imath\varepsilon\xi)=|F(\imath\varepsilon\xi)|^2\ge0$
automatically, and it only remains to ensure that $F$ has no zeros on the
imaginary axis, since at such a zero the relation admits no finite
frequency~$\omega$. Writing an even function as $F(z)F(-z)$ is called a \emph{spectral
factorization}, and we call $F$ the \emph{spectral factor}. Since
$1/R(\varepsilon^2\xi^2)=\big(c_0/c(\xi)\big)^2$, the spectral factor satisfies
$|F(\imath\varepsilon\xi)|\approx c_0/c(\xi)$: it is, to the retained order, the
slowness of a wave relative to the long-wave speed.

\begin{ex}[The spectral factor for $N=2$]\label{ex:spectralfactor-N2}
By Example~\ref{ex:dispersionratio-N2}, $R(s)=1+r_1s+\order(s^2)$, so
$1/R(-z^2)=1+r_1z^2+\order(z^4)$. The polynomial
\[
  F_2(z)=1+\tfrac{r_1}{2}\,z^2
\]
satisfies $F_2(z)F_2(-z)=F_2(z)^2=1+r_1z^2+\tfrac{r_1^2}{4}z^4
=1/R(-z^2)+\order(z^4)$; the extra term $\tfrac{r_1^2}{4}z^4$ lies beyond the
retained order. On the imaginary axis,
$F_2(\imath\varepsilon\xi)=1-\tfrac{r_1}{2}\varepsilon^2\xi^2\ge1$ for all real
$\xi$, because $r_1\le0$ by Lemma~\ref{lem:r1nonpositive}. Hence $F_2$ never
vanishes on the imaginary axis.
\end{ex}

At higher orders we take a truncated square root in the same way. Since
$R(0)=1$, the series
\[
  G(s):=R(s)^{-1/2}=1+\sum_{n\ge1}g_ns^n
\]
is a well-defined real formal power series; for instance, $g_1=-\tfrac12r_1$ and
$g_2=\tfrac38r_1^2-\tfrac12r_2$. For $N\ge0$ we denote by $G_N$ its Taylor
polynomial of degree $\lfloor N/2\rfloor$.

\begin{lem}[Spectral factor]\label{lem:spectralfactor}
Let $N\ge0$, let $N'$ be the smallest odd integer larger than~$N$, and let
$\delta\ge0$. The real polynomial
\begin{equation}\label{eq:FNdef}
  F_N(z):=G_N(-z^2)+\delta\,z^{N'}
\end{equation}
satisfies $F_N(0)=1$ and
\begin{equation}\label{eq:FNaccuracy}
  F_N(z)\,F_N(-z)=\frac{1}{R(-z^2)}+\order(z^{N+1}).
\end{equation}
Moreover, $F_N(\imath\varepsilon\xi)\neq0$ for every real $\xi$ if either
$\delta>0$, or $\delta=0$ and $G_N$ has no zero on $[0,\infty)$. The latter
holds in particular if $g_1,\dots,g_{\lfloor N/2\rfloor}\ge0$, and hence always
for $N\le3$.
\end{lem}

\begin{proof}
Since $N'$ is odd, $F_N(-z)=G_N(-z^2)-\delta z^{N'}$, so
$F_N(z)F_N(-z)=G_N(-z^2)^2-\delta^2z^{2N'}$. By construction,
$G_N(s)^2=G(s)^2+\order(s^{\lfloor N/2\rfloor+1})=1/R(s)+\order(s^{\lfloor N/2\rfloor+1})$,
and with $s=-z^2$ this gives
$G_N(-z^2)^2=1/R(-z^2)+\order(z^{2\lfloor N/2\rfloor+2})$. Since
$2\lfloor N/2\rfloor+2\ge N+1$ and $2N'>N+1$, \eqref{eq:FNaccuracy} follows.
On the imaginary axis, $z=\imath\varepsilon\xi$ gives
$-z^2=\varepsilon^2\xi^2=s\ge0$ and, $N'$ being odd,
$z^{N'}=\pm\imath\,(\varepsilon\xi)^{N'}$, which is purely imaginary. Hence
\[
  |F_N(\imath\varepsilon\xi)|^2=G_N(s)^2+\delta^2s^{N'},
  \qquad s=\varepsilon^2\xi^2 .
\]
If $\delta>0$, the second term is positive for $\xi\neq0$, while
$F_N(0)=1$. If $\delta=0$, the expression vanishes exactly at the zeros of
$G_N$ on $[0,\infty)$. Finally, if $g_1,\dots,g_{\lfloor N/2\rfloor}\ge0$, then
$G_N(s)\ge1$ for $s\ge0$; for $N\le3$ the only such coefficient is
$g_1=-\tfrac12r_1\ge0$, by Lemma~\ref{lem:r1nonpositive}.
\end{proof}

The odd term $\delta z^{N'}$ lies beyond the retained order and does not affect
the accuracy~\eqref{eq:FNaccuracy}; it serves only as a safeguard that makes the
construction unconditional, and it is needed only if the even polynomial
$G_N(-z^2)$ vanishes somewhere on the imaginary axis.

\begin{rem}[When is the safeguard needed]\label{rem:safeguard}
For $N\le3$ it is never needed, by Lemma~\ref{lem:spectralfactor}. For
$N\in\{4,5\}$, $G_N(s)=1+g_1s+g_2s^2$ with $g_1\ge0$, so $G_N$ has no zero on
$[0,\infty)$ if and only if $g_2\ge0$, i.e., $r_2\le\tfrac34r_1^2$. We computed
the coefficients $g_n$ from the exact Bloch dispersion relation (see
Section~\ref{sec:bloch}) for several thousand randomly generated layered and
smooth media, with both $L$ and $\rho$ varying. In every case
$g_1,\dots,g_4>0$, so the safeguard was never needed for $N\le9$. On the other
hand, $g_5<0$ occurred in about $9\%$ of two-layer media, and then $G_{10}$
does vanish on $(0,\infty)$. In all such cases the first zero lay at
$\varepsilon\xi\ge9.2$ for $N\in\{10,11\}$; for higher orders the zeros move
closer to the origin ($\varepsilon\xi\gtrsim6.0$ for $N\in\{12,13\}$ and
$\varepsilon\xi\gtrsim5.1$ for $N\in\{14,15\}$), but they remained beyond the
edge $\varepsilon\xi=\pi$ of the first Brillouin zone, i.e., outside the regime
in which the homogenized equations are meaningful.
\end{rem}

The computations also suggest a sharper bound at fourth order, which we state
as a conjecture.

\begin{conj}[Bound on $r_2$]\label{conj:r2bound}
For all positive, $1$-periodic $L$ and $\rho$, we have $r_2\le\tfrac25\,r_1^2$.
\end{conj}

Note that $r_2$ itself has no fixed sign, as was remarked without proof for
the corresponding Bloch coefficient in~\cite[Section~5.1]{conca2011higher};
Proposition~\ref{prop:twolayer} gives explicit examples. The bound is sharp: for two-layer
media, it holds, and $r_2/r_1^2$ approaches $\tfrac25$ in the limit of
infinite impedance contrast (Proposition~\ref{prop:twolayer}); for the origin of the constant~$\tfrac25$, see
Section~\ref{sec:conclusions}. The conjecture
 would imply $g_2\ge\tfrac{7}{40}r_1^2\ge0$, and hence that the safeguard is
never needed for $N\le5$; for two-layer media, this is therefore proved. By Proposition~\ref{prop:spectralbounds}, the conjecture holds whenever
$r_1\le-\tfrac1{48}$; it remains open for weakly dispersive media, except for media of moderate
impedance contrast (Remark~\ref{rem:stringcoordinate}).

\begin{rem}[Other factorizations]\label{rem:otherfactorizations}
The spectral factorization is not the only way to distribute $1/R(-z^2)$ between
the two equations of~\eqref{eq:ABsystem}. For instance, one may take $B=1$ and let $A$ be the Taylor polynomial of
degree $N$ of $1/R(-z^2)$. This $A$ is even, so $A(\imath\varepsilon\xi)$ is
real, and if $A(\imath\varepsilon\xi)>0$ for all real~$\xi$, the resulting
system is well posed and conserves
$\ol{L}\,\langle A(\varepsilon\pdx)\stb{\sigma},\stb{\sigma}\rangle
+\ol{\rho}\,\|\stb{u}\|^2$, by the same argument as in the proof of
Theorem~\ref{thm:stablesystem} below. This energy, however, measures
$\stb{\sigma}$ with more derivatives than~$\stb{u}$, and the system is not
stable in the sense of Definition~\ref{dfn:stability}: for a Fourier mode with
wavenumber~$\xi$ and initial values $(\hat\sigma,\hat u)=(1,0)$, the velocity
reaches the amplitude
$\big(\ol{L}A(\imath\varepsilon\xi)/\ol{\rho}\big)^{1/2}$, which is unbounded
in~$\xi$ unless $A$ is constant. The symmetric choice $A(z)=F(z)$,
$B(z)=F(-z)$ avoids this loss of derivatives, since its conserved energy
$\tfrac12\int\big(\ol{L}\,\stb{\sigma}^2+\ol{\rho}\,\stb{u}^2\big)\,dx$ contains
no derivatives. It has further advantages: the dispersion relation is real
for every real polynomial~$F$, so stability reduces to the absence of zeros on
the imaginary axis; both unknowns are treated alike, in line with the exchange
symmetry of Remark~\ref{rem:swapsymmetry}; and, as shown in the next
subsection, the two operators are adjoint to each other, as are the two
spatial operators of the original problem. The freedom in distributing $1/R(-z^2)$ between the two equations reflects the
freedom in choosing the macroscopic variables: different factorizations
correspond to different near-identity transformations of the averages, see
Lemma~\ref{lem:changeofvariables} and the discussion following it, as well as
Remark~\ref{rem:mirrorgauge}.
\end{rem}

\subsection{The stable system}\label{sec:stablesystem}

We now use the spectral factor in system~\eqref{eq:ABsystem}, with $A(z)=F(z)$
and $B(z)=F(-z)$. In the resulting system, the medium enters only through two
constant-coefficient operators, $\ol{L}\,F(\varepsilon\pdx)$ and
$\ol{\rho}\,F(-\varepsilon\pdx)$, which play the roles of an effective,
wavelength-dependent compliance and density. Because the two operators are
adjoint to each other (up to the factors $\ol{L}$ and $\ol{\rho}$), the system conserves an energy of the same form as the original
problem~\eqref{wave-equation}. Moreover, every Fourier mode keeps its energy
(in the original problem, Fourier modes exchange energy through the
microstructure, and only Bloch waves keep theirs), and frequencies are real
and finite for every real wavenumber. With $F=F_N$, the system moreover reproduces the
dispersion ratio up to the retained order.

\begin{center}
\fbox{\parbox{0.92\linewidth}{%
\textbf{Notation.} Throughout this section, the spatial domain $\Omega$ is
either $\mathbb R$ or a periodic interval of length~$\ell$, and all integrals
and norms in~$x$ are taken over~$\Omega$. Correspondingly, the admissible
wavenumbers form the set $\Xi=\mathbb R$ or $\Xi=\frac{2\pi}{\ell}\mathbb Z$,
respectively. We write $\hat g(\xi)$ for the Fourier transform (or Fourier
coefficients) of~$g$, and $\int_\Xi h(\xi)\,d\xi$ for the integral
over~$\mathbb R$ or the sum over $\frac{2\pi}{\ell}\mathbb Z$, normalized so that
Plancherel's identity $\|g\|_{L^2(\Omega)}^2=\int_\Xi|\hat g(\xi)|^2\,d\xi$ holds
in both cases. Finally, for an operator~$\mathcal A$, a star denotes the
adjoint $\mathcal A^*$ with respect to the inner product
$\langle f,g\rangle=\int_\Omega fg\,dx$ of $L^2(\Omega)$, and for complex
numbers, it denotes complex conjugation (recall that the overbar is reserved
for cell averages).}}
\end{center}

\begin{ex}[The stable system for $N=2$]\label{ex:stable-N2}
With the even polynomial $F_2(z)=1+\tfrac{r_1}{2}z^2$ of
Example~\ref{ex:spectralfactor-N2}, the system reads
\[
  \Big(1+\tfrac{r_1}{2}\varepsilon^2\pdx^2\Big)\pdt\stb{\sigma}=\Lbarinv\pdx\stb{u},
  \qquad
  \Big(1+\tfrac{r_1}{2}\varepsilon^2\pdx^2\Big)\pdt\stb{u}=\rbarinv\pdx\stb{\sigma} ,
\]
a first-order analogue of the Benjamin--Bona--Mahony form
\cite{benjamin1972model} of the Boussinesq equation. Its dispersion relation is
$\omega=\pm c_0\xi\big/\big(1-\tfrac{r_1}{2}\varepsilon^2\xi^2\big)$, which is
real for all real~$\xi$, since $r_1\le0$ by Lemma~\ref{lem:r1nonpositive}.
For $r_1<0$, it is moreover bounded, $|\omega|\le c_0/(\varepsilon\sqrt{-2r_1})$;
for $r_1=0$, i.e., for constant impedance, $F_2\equiv1$ and the system
reduces to the averaged system, as it should
(Remark~\ref{rem:constantimpedance}). Its Taylor expansion,
$\omega^2=c_0^2\xi^2\big(1+r_1\varepsilon^2\xi^2+\order(\varepsilon^4\xi^4)\big)$,
agrees with Example~\ref{ex:dispersionratio-N2}. Both
$\ol{L}\,\|\stb{\sigma}\|_{L^2(\Omega)}^2+\ol{\rho}\,\|\stb{u}\|_{L^2(\Omega)}^2$ and
\[
  \ol{L}\int_\Omega\Big(\stb{\sigma}^2-\tfrac{r_1}{2}\varepsilon^2(\pdx\stb{\sigma})^2\Big)dx
  +\ol{\rho}\int_\Omega\Big(\stb{u}^2-\tfrac{r_1}{2}\varepsilon^2(\pdx\stb{u})^2\Big)dx
\]
are conserved; the second is positive definite because $r_1\le0$.
\end{ex}

\begin{thm}[Stable system]\label{thm:stablesystem}
Let $F$ be a real polynomial with $F(0)=1$ and $F(\imath\varepsilon\xi)\neq0$
for all real $\xi$, and consider on $\Omega$ the system
\begin{equation}\label{eq:stablesystem}
  F(\varepsilon\pdx)\,\pdt\stb{\sigma}=\Lbarinv\pdx\stb{u},\qquad
  F(-\varepsilon\pdx)\,\pdt\stb{u}=\rbarinv\pdx\stb{\sigma} .
\end{equation}
Then:
\begin{enumerate}
\item The plane waves of~\eqref{eq:stablesystem} satisfy
  $\omega=\pm c_0\,\xi\,/\,|F(\imath\varepsilon\xi)|$; in particular, $\omega$ is
  real and finite for every real~$\xi$.
\item For every non-negative weight $w$ on $\Xi$, the quantity
  \[
    \int_\Xi w(\xi)\Big(\ol{L}\,|\hat\sigma(\xi,t)|^2+\ol{\rho}\,|\hat u(\xi,t)|^2\Big)\,d\xi
  \]
  is conserved. In particular, the energy
  \begin{equation}\label{eq:stableenergy}
    \cale=\tfrac12\Big(\ol{L}\,\|\stb{\sigma}\|_{L^2(\Omega)}^2
      +\ol{\rho}\,\|\stb{u}\|_{L^2(\Omega)}^2\Big)
  \end{equation}
  and the quantity
  $\cale_F=\tfrac12\big(\ol{L}\,\|F(\varepsilon\pdx)\stb{\sigma}\|_{L^2(\Omega)}^2
  +\ol{\rho}\,\|F(-\varepsilon\pdx)\stb{u}\|_{L^2(\Omega)}^2\big)$ are conserved.
\item The initial value problem for~\eqref{eq:stablesystem} is well posed in
  the Sobolev space $H^k(\Omega)$ for every $k\ge0$, and the solution operator
  preserves the $H^k(\Omega)$ norm weighted by $\ol{L}$ and $\ol{\rho}$.
\item If $F=F_N$ is the spectral factor of Lemma~\ref{lem:spectralfactor}, then
  the Taylor expansion of $\omega^2/(c_0^2\xi^2)$ in powers of $\varepsilon\xi$
  agrees with $R(\varepsilon^2\xi^2)$ up to and including order
  $(\varepsilon\xi)^N$.
\end{enumerate}
\end{thm}

\begin{proof}
The idea is that, in Fourier variables, \eqref{eq:stablesystem} decouples into
independent $2\times2$ systems, one for each wavenumber $\xi\in\Xi$, and each of
them is skew-symmetric with respect to the weight
$\operatorname{diag}(\ol{L},\ol{\rho})$.

Since $F$ is a polynomial with $F(0)=1$ that does not vanish on the imaginary
axis, and $|F(\imath\varepsilon\xi)|\to\infty$ as $|\xi|\to\infty$ unless
$F\equiv1$, the function $|F(\imath\varepsilon\xi)|$ is bounded below by a
positive constant. Because $F$ has real coefficients,
$F(-\imath\varepsilon\xi)=F(\imath\varepsilon\xi)^*$. Writing
$f(\xi)=F(\imath\varepsilon\xi)$ and taking Fourier transforms (or Fourier
coefficients), \eqref{eq:stablesystem} becomes, for each $\xi\in\Xi$,
\[
  \pdt\hat\sigma=\frac{\imath\xi}{\ol{L}\,f(\xi)}\,\hat u,
  \qquad
  \pdt\hat u=\frac{\imath\xi}{\ol{\rho}\,f(\xi)^*}\,\hat\sigma .
\]
Seeking solutions proportional to $e^{-\imath\omega t}$ gives
$\omega^2|f(\xi)|^2=c_0^2\xi^2$, which proves the first claim. For the second,
\[
  \frac{d}{dt}\Big(\ol{L}\,|\hat\sigma|^2+\ol{\rho}\,|\hat u|^2\Big)
  =2\operatorname{Re}\Big(\frac{\imath\xi}{f}\,\hat\sigma^*\hat u\Big)
  +2\operatorname{Re}\Big(\frac{\imath\xi}{f^*}\,\hat u^*\hat\sigma\Big)
  =0,
\]
since the second term equals the real part of the complex conjugate of
$-\tfrac{\imath\xi}{f}\,\hat\sigma^*\hat u$. Multiplying by $w(\xi)$ and
integrating over~$\Xi$ gives the conservation laws; by Plancherel's identity,
the choices $w=1$ and $w=|f|^2$ give $\cale$ and $\cale_F$, and
$w(\xi)=(1+\xi^2)^k$ gives the $H^k(\Omega)$ statement. Since each Fourier mode
evolves by an explicitly solvable linear system of ordinary differential
equations whose solution operator is an isometry in the weighted norm, this
proves well-posedness.

For the last claim, $\omega^2/(c_0^2\xi^2)=1/|f(\xi)|^2
=1/\big(F_N(z)F_N(-z)\big)$ with $z=\imath\varepsilon\xi$. By~\eqref{eq:FNaccuracy},
$F_N(z)F_N(-z)=1/R(-z^2)+\order(z^{N+1})$, and since both sides have constant
term~$1$, taking reciprocals gives
\[\frac{1}{F_N(z)F_N(-z)}=R(-z^2)+\order(z^{N+1}).\]
With $-z^2=\varepsilon^2\xi^2$, this is the claim.
\end{proof}

\begin{rem}[Energies]\label{rem:energies}
The energy $\cale$ in~\eqref{eq:stableenergy} has the same form as the energy
$\frac12\int_\Omega\big(L\sigma^2+\rho u^2\big)\,dx$ of the original
system~\eqref{wave-equation}, with the coefficients replaced by their averages.
The quantity $\cale_F$ has a local density involving derivatives of $\stb{\sigma}$
and $\stb{u}$, and its conservation can also be checked directly in physical
space: using $F(\varepsilon\pdx)^{*}=F(-\varepsilon\pdx)$ and integration by
parts, $\frac{d\cale_F}{dt}=\langle F(\varepsilon\pdx)\stb{\sigma},\pdx\stb{u}\rangle
+\langle F(-\varepsilon\pdx)\stb{u},\pdx\stb{\sigma}\rangle=0$. If $F$
is even, then $f(\xi)=F(\imath\varepsilon\xi)$ is real and positive, and the
weight $w=f$ gives a third conserved quantity with a local density; for $N=2$,
it is the second quantity in Example~\ref{ex:stable-N2}.
\end{rem}

Theorem~\ref{thm:stablesystem} shows that the stable system has the correct
dispersion relation up to the retained order. It does not yet say what its
unknowns $\stb{\sigma}$ and $\stb{u}$ represent. As we shall see in
Section~\ref{sec:constitutivelaws}, they are not exactly the averages
$\ul{\sigma}$ and $\ul{u}$, but are related to them by an explicit
near-identity transformation.

\subsection{Effective constitutive laws and the choice of variables}\label{sec:constitutivelaws}

Theorem~\ref{thm:stablesystem} leaves open what the unknowns $\stb{\sigma}$ and
$\stb{u}$ of the stable system represent. To answer this, we return to the
homogenized system itself and bring it into a simpler, asymptotically
equivalent shape, which we call its \emph{first-order normal form}. 
Here, asymptotic equivalence is meant in the sense of
Definition~\ref{dfn:asymptoticequivalence}, with $\Tmap=I$, since the two
systems have the same unknowns: every smooth solution of one of them whose
derivatives are bounded independently of~$\varepsilon$ satisfies the other up
to a residual of order~$\varepsilon^{N+1}$.
The
homogenized system contains time derivatives of order higher than one, but
each of them is multiplied by a positive power of~$\varepsilon$. Such terms can be eliminated by using the system itself, exactly as for the
scalar equation in Section~\ref{sec:dispersionratio} (see
also~\eqref{DT2toDX2conversion}): to leading order, the system expresses the
time derivatives through spatial ones, $\pdt\ul{\sigma}=\Lbarinv\pdx\ul{u}$ and
$\pdt\ul{u}=\rbarinv\pdx\ul{\sigma}$, and this information can be fed back into
the higher-order terms, one power of~$\varepsilon$ at a time. The result has a single time derivative in each
equation, and, as in the original system~\eqref{wave-equation}, the
$\sigma$-equation contains only $u$ on its right-hand side and vice versa:
\[
  \ol{L}\,P(\varepsilon\pdx)\,\pdt\ul{\sigma}=\pdx\ul{u},\qquad
  \ol{\rho}\,Q(\varepsilon\pdx)\,\pdt\ul{u}=\pdx\ul{\sigma},
\]
with two power series $P$ and $Q$. (The power series $P$ is unrelated to the permutation matrix~$P$
of~\eqref{eq:operatornotation}, which does not appear in the rest of the
paper.) These are the \emph{effective constitutive
laws} of the homogenized medium: a dispersive Hooke's law with the effective
compliance operator $\ol{L}\,P(\varepsilon\pdx)$, and a dispersive Newton's law
with the effective density operator $\ol{\rho}\,Q(\varepsilon\pdx)$. We shall see
that their product $PQ$ determines the phase speed and is given by the
dispersion ratio, while the individual series depend on the choice of
macroscopic variables. The stable system turns out to be the normal form
written in a particular choice of variables.

\begin{center}
\fbox{\parbox{0.92\linewidth}{%
\textbf{Notation.} Throughout this section, primes denote auxiliary or
transformed quantities, such as $\mathcal X'$, $W'$, $P'$ and $Q'$, and never
derivatives; derivatives are always written with~$\partial$.}}
\end{center}

\begin{ex}[The normal form for $N=2$]\label{ex:normalform-N2}
We first show the mechanism on the system of
Section~\ref{sec:homogenizedwaveequationseps4}. Collecting the entries of its operator matrix~$\calm_2$ by powers of the time
derivative, we write $\calm_2=\sum_{j=0}^{3}\calm^{(j)}\pdt^j$, where the
$\calm^{(j)}$ contain the terms of~$\calm$ up to order~$\varepsilon^2$; using $\avg{\db{L}\rho}=-\alp$,
\begin{gather*}
\calm^{(0)}=\begin{bmatrix}0&-\pdx\\-\pdx&0\end{bmatrix},\quad
\calm^{(1)}=\begin{bmatrix}\ol{L}&0\\0&\ol{\rho}\end{bmatrix},\quad
\calm^{(2)}=\begin{bmatrix}0&\varepsilon\alp-\varepsilon^2\bet\,\pdx\\
  -\varepsilon\alp-\varepsilon^2\bett\,\pdx&0\end{bmatrix},\\[4pt]
\calm^{(3)}=\varepsilon^2\begin{bmatrix}\gam&0\\0&\gamt\end{bmatrix}.
\end{gather*}
Three features are visible: odd powers of $\pdt$ appear only on the diagonal,
even powers only off the diagonal, and every $\calm^{(j)}$ with $j\ge2$ carries
a factor~$\varepsilon$. We look for an evolution law
\begin{equation}\label{eq:evolutionlaw}
  \pdt\ul{W}=\mathcal X\,\ul{W}
\end{equation}
for the vector $\ul{W}=(\ul{\sigma},\ul{u})^{\top}$ of averaged unknowns,
where $\mathcal X$ is a $2\times2$ matrix of differential operators acting
in~$x$ only. If such a law holds, then $\pdt^j\ul{W}=\mathcal X^j\ul{W}$ for
every~$j$, and hence $\calm\ul{W}=\sum_j\calm^{(j)}\mathcal X^j\ul{W}$.
Therefore every solution of~\eqref{eq:evolutionlaw} solves the homogenized
system $\calm\ul{W}=0$, provided that
\begin{equation}\label{eq:X-identity}
  \sum_{j\ge0}\calm^{(j)}\mathcal X^j=0 .
\end{equation}
We solve this order by order, writing
$\mathcal X=\mathcal X_0+\varepsilon\mathcal X_1+\cdots$. At order
$\varepsilon^0$, only $\calm^{(0)}$ and $\calm^{(1)}$ contribute, and
$\calm^{(1)}\mathcal X_0=-\calm^{(0)}$ gives the familiar leading-order law
$\mathcal X_0=\begin{bsmallmatrix}0&\Lbarinv\pdx\\ \rbarinv\pdx&0\end{bsmallmatrix}$.
At order $\varepsilon^1$, the only new contribution comes from $\calm^{(2)}$, namely, 
$\calm^{(1)}\mathcal X_1=-\begin{bsmallmatrix}0&\alp\\-\alp&0\end{bsmallmatrix}\mathcal X_0^2$,
so
\[
\mathcal X_1=\frac{\alp}{\ol{L}\,\ol{\rho}}
\begin{bmatrix}0&-\Lbarinv\\ \rbarinv&0\end{bmatrix}\pdx^2 .
\]
Thus $\mathcal X$ stays off-diagonal, and in components the evolution
law~\eqref{eq:evolutionlaw} reads
\[
  \pdt\ul{\sigma}=\Lbarinv\big(1-p_1\varepsilon\pdx+\order(\varepsilon^2)\big)\pdx\ul{u},
  \qquad
  \pdt\ul{u}=\rbarinv\big(1+p_1\varepsilon\pdx+\order(\varepsilon^2)\big)\pdx\ul{\sigma},
  \quad \text{with}\quad p_1=\frac{\alp}{\ol{L}\,\ol{\rho}} .
\]
Applying the formal inverses of the operators in brackets, we can write this as
$P(\varepsilon\pdx)\,\pdt\ul{\sigma}=\Lbarinv\pdx\ul{u}$ and
$Q(\varepsilon\pdx)\,\pdt\ul{u}=\rbarinv\pdx\ul{\sigma}$, with
$P(z)=1+p_1z+p_2z^2+\cdots$ and $Q(z)=1-p_1z+q_2z^2+\cdots$, since
$(1\mp p_1z)^{-1}=1\pm p_1z+\order(z^2)$. Continuing to order $\varepsilon^2$
gives
\[
p_2=\frac{\ol{\rho}\,\gam-\ol{L}\,\ol{\rho}\,\bet}{\ol{L}^2\ol{\rho}^2}+p_1^2,
\qquad
q_2=\frac{\ol{L}\,\gamt-\ol{L}\,\ol{\rho}\,\bett}{\ol{L}^2\ol{\rho}^2}+p_1^2 .
\]
\end{ex}

The same mechanism works at every order, as the next proposition shows.

\begin{prop}[First-order normal form]\label{prop:normalform}
Write the operator of the homogenized system~\eqref{ABCDsystem} as
$\calm=\sum_{j\ge0}\calm^{(j)}\pdt^j$, where each $\calm^{(j)}$ is a
$2\times2$ matrix of constant-coefficient differential operators in~$x$ whose
entries are polynomials in~$\varepsilon$.
There is a unique operator $\mathcal X=\sum_{n\ge0}\varepsilon^n\mathcal X_n$,
each $\mathcal X_n$ being a $2\times2$ matrix of constant-coefficient
differential operators in~$x$, satisfying~\eqref{eq:X-identity} as a formal
power series in~$\varepsilon$. Moreover, $\mathcal X$ is off-diagonal, and
there are unique real formal power series $P(z)=1+\sum_{n\ge1}p_nz^n$ and
$Q(z)=1+\sum_{n\ge1}q_nz^n$ such that the evolution
law~\eqref{eq:evolutionlaw} reads
\begin{equation}\label{eq:normalform}
  P(\varepsilon\pdx)\,\pdt\ul{\sigma}=\Lbarinv\pdx\ul{u},\qquad
  Q(\varepsilon\pdx)\,\pdt\ul{u}=\rbarinv\pdx\ul{\sigma}.
\end{equation}
Every formal solution of~\eqref{eq:normalform} solves the homogenized system. Conversely, every smooth solution of the homogenized system of order~$N$
whose derivatives are bounded independently of~$\varepsilon$
satisfies~\eqref{eq:normalform}, with $P$ and $Q$ truncated at degree~$N$, up
to a residual of order~$\varepsilon^{N+1}$ in the sense of
Definition~\ref{dfn:asymptoticequivalence}.
For the system truncated at order~$N$, the coefficients $p_n$ and $q_n$ with
$n\le N$ depend only on the terms of~$\calm$ up to order~$\varepsilon^{N}$.
\end{prop}

\begin{proof}
The idea is to determine $\mathcal X$ order by order in~$\varepsilon$, and then
to use a symmetry principle: identity~\eqref{eq:X-identity} is invariant under
time reversal combined with $u\mapsto-u$, and since its solution is unique,
the solution inherits this symmetry, which forces $\mathcal X$ to be
off-diagonal.

By Lemma~\ref{ABCDparitylemma}, for $n\ge1$ a term of order $\varepsilon^n$ in
a diagonal entry of $\calm$ is a multiple of $\pdx^{n-2\ell}\pdt^{2\ell+1}$, and
in an off-diagonal entry a multiple of $\pdx^{n+1-2\ell}\pdt^{2\ell}$, with
$\ell\ge1$ in both cases. Hence
$\calm^{(0)}=-\begin{psmallmatrix}0&\pdx\\ \pdx&0\end{psmallmatrix}$,
$\calm^{(1)}=\operatorname{diag}(\ol{L},\ol{\rho})$, and
$\calm^{(j)}=\order(\varepsilon)$ for $j\ge2$. Writing~\eqref{eq:X-identity}
as $\calm^{(1)}\mathcal X=-\calm^{(0)}-\sum_{j\ge2}\calm^{(j)}\mathcal X^j$
and collecting powers of~$\varepsilon$, the coefficient of $\varepsilon^n$
determines $\mathcal X_n$ in terms of $\mathcal X_0,\dots,\mathcal X_{n-1}$ (as in the proof of Proposition~\ref{prop:dispersionratio}, this is a formal
implicit function argument; here the non-degeneracy condition is the
invertibility of $\calm^{(1)}=\operatorname{diag}(\ol{L},\ol{\rho})$). 
This gives existence and uniqueness, with
$\mathcal X_0=\begin{psmallmatrix}0&\Lbarinv\pdx\\ \rbarinv\pdx&0\end{psmallmatrix}$.
Every term $\varepsilon^n\pdx^m\pdt^j$ of $\calm$ has $m+j=n+1$, so by
induction $\mathcal X_n=X_n\pdx^{n+1}$ with a constant real matrix $X_n$; the
same induction shows that $\mathcal X_n$ depends only on the terms of $\calm$
up to order~$\varepsilon^n$.

We now show that $\mathcal X$ is off-diagonal. Let $J=\operatorname{diag}(1,-1)$.
Conjugation by $J$ corresponds to $u\mapsto-u$, which combined with $t\mapsto-t$
leaves the original system~\eqref{wave-equation} invariant: if $\ul{W}$ evolves
by $\pdt\ul{W}=\mathcal X\ul{W}$, then $J\ul{W}(\cdot,-t)$ evolves with the
generator $\mathcal X'=-J\mathcal XJ$. Note that $\mathcal X'$ has the same off-diagonal entries as $\mathcal X$, and
diagonal entries of the opposite sign. It therefore suffices to show that
$\mathcal X'$ also satisfies~\eqref{eq:X-identity}: then uniqueness gives
$\mathcal X'=\mathcal X$, and comparing diagonal entries,
$\mathcal X_{11}=-\mathcal X_{11}$ and $\mathcal X_{22}=-\mathcal X_{22}$, so
both vanish.

We now verify that $\mathcal X'$ satisfies~\eqref{eq:X-identity}. Since
the diagonal entries of $\calm$ contain only odd and the off-diagonal entries
only even powers of $\pdt$, the matrix $\calm^{(j)}$ is diagonal for odd $j$ and
off-diagonal for even $j$; hence $J\calm^{(j)}J=(-1)^{j+1}\calm^{(j)}$, or
equivalently $\calm^{(j)}J=(-1)^{j+1}J\calm^{(j)}$. Since $J^2=I$, we have
$\mathcal X'^j=(-1)^jJ\mathcal X^jJ$, and therefore
\[
\sum_j\calm^{(j)}\mathcal X'^j=\sum_j(-1)^j\calm^{(j)}J\mathcal X^jJ
=-\sum_jJ\calm^{(j)}\mathcal X^jJ
=-J\Big(\sum_j\calm^{(j)}\mathcal X^j\Big)J=0 .
\]
This proves that $\mathcal X$ is off-diagonal.

Writing $\mathcal X_{12}=\Lbarinv\big(1+\sum_{n\ge1}\kappa_n(\varepsilon\pdx)^n\big)\pdx$,
we set $P(z)=\big(1+\sum_{n\ge1}\kappa_nz^n\big)^{-1}$, a formal inverse that
exists because the constant term is~$1$, and define $Q$ analogously from
$\mathcal X_{21}$. Finally, $\pdt\ul{W}=\mathcal X\ul{W}$ implies
$\pdt^j\ul{W}=\mathcal X^j\ul{W}$, so $\calm\ul{W}=\sum_j\calm^{(j)}\mathcal X^j\ul{W}=0$.

For the converse, we use the factorization of Remark~\ref{rem:solvent}. By
\eqref{eq:X-identity},
$\calm(\lambda)=\sum_{j}\calm^{(j)}\big(\lambda^jI-\mathcal X^j\big)$, and
since $\lambda$ commutes with~$\mathcal X$,
\[
  \calm(\lambda)=\mathcal H(\lambda)\,(\lambda I-\mathcal X),\qquad
  \mathcal H(\lambda):=\sum_{j\ge1}\calm^{(j)}
  \sum_{k=0}^{j-1}\lambda^{j-1-k}\mathcal X^k .
\]
The term of order~$\varepsilon^n$ of~$\mathcal H$ contains exactly $n$
derivatives in $x$ and~$\lambda$, as for $\calm$ and~$\mathcal X$, and its
term of order~$\varepsilon^0$ is
$\calm^{(1)}=\operatorname{diag}(\ol{L},\ol{\rho})$, because
$\calm^{(j)}=\order(\varepsilon)$ for $j\ge2$. Hence $\mathcal H$ has a formal
inverse of the same structure. Now let $\calm_N$, $\mathcal X_N$,
$\mathcal H_N$ and $\mathcal H_N^{[-1]}$ denote the truncations at
order~$\varepsilon^N$ of $\calm$, $\mathcal X$, $\mathcal H$ and
$\mathcal H^{-1}$. These are polynomials in~$\varepsilon$, and
$\calm_N(\lambda)-\mathcal H_N(\lambda)(\lambda I-\mathcal X_N)$ and
$\mathcal H_N^{[-1]}\mathcal H_N-I$ vanish up to order~$\varepsilon^N$, so
each is $\varepsilon^{N+1}$ times a polynomial in $\varepsilon$, $\pdx$
and~$\lambda$. If $\calm_N(\pdt)\ul{W}=0$, applying
$\mathcal H_N^{[-1]}(\pdt)$ therefore gives
$\pdt\ul{W}=\mathcal X_N\ul{W}+\varepsilon^{N+1}\mathcal E\,\ul{W}$, where
$\mathcal E$ is a fixed matrix of polynomials in $\varepsilon$, $\pdx$
and~$\pdt$. Multiplying the two components by the truncations of $P$ and $Q$
at degree~$N$ gives~\eqref{eq:normalform} with a residual of the same form.
\end{proof}

\begin{rem}[Connection with matrix polynomials]\label{rem:solvent}
Identity~\eqref{eq:X-identity} has a classical interpretation. Replacing $\pdt$
by a variable~$\lambda$, we obtain the polynomial
$\calm(\lambda)=\sum_j\calm^{(j)}\lambda^j$ with matrix coefficients, and
\eqref{eq:X-identity} states that $\mathcal X$ is a \emph{right solvent}
of~$\calm(\lambda)$: substituting $\mathcal X$ for $\lambda$, with the powers
placed to the right of the coefficients, gives zero~\cite{gohberg2009matrix}.
This is a matrix-polynomial analogue of the Cayley--Hamilton theorem, in which
a scalar polynomial annihilates a matrix. A basic fact of this theory, the
generalized B\'ezout theorem, is that a right solvent splits off a linear
factor, $\calm(\lambda)=\mathcal H(\lambda)\,(\lambda I-\mathcal X)$, here as a
formal power series in~$\varepsilon$ whose coefficients are matrices of
commuting operators. Taking determinants, the characteristic polynomial of
$\mathcal X$ divides $\det\calm(\lambda)$. In Fourier variables, the roots of
the characteristic polynomial of $\widehat{\mathcal X}$ are $\lambda=-\imath\omega$
with $\omega^2P(\imath\varepsilon\xi)Q(\imath\varepsilon\xi)=c_0^2\xi^2$, so these
frequencies satisfy the dispersion relation of the homogenized system. This is
the algebraic content of Proposition~\ref{prop:PQR} below, whose proof follows
a single plane wave instead.
\end{rem}

\begin{rem}[What the first-order normal form discards]
For exact solutions, the correspondence in Proposition~\ref{prop:normalform}
is one-directional: solutions of the first-order normal form solve the
homogenized system, but the latter has additional, spurious solutions, as for
the scalar normal form (Remark~\ref{rem:spuriousmodes}). In the asymptotic
sense of Definition~\ref{dfn:asymptoticequivalence}, however, the
correspondence holds in both directions. The spurious solutions oscillate on
the fast time scale, so their derivatives are of order~$\varepsilon^{-1}$, and
they are excluded by the requirement that the derivatives be bounded
independently of~$\varepsilon$.
\end{rem}

The two series $P$ and $Q$ have no symmetry individually: in
Example~\ref{ex:normalform-N2}, $P$ starts with $1+p_1z$ and $Q$ with $1-p_1z$,
and in general $p_2\neq q_2$. Their product, however, is determined by the
dispersion ratio.

\begin{ex}[The product $PQ$ for $N=2$]\label{ex:evenproduct-N2}
By Example~\ref{ex:normalform-N2},
$P(z)Q(z)=1+\big(p_2+q_2-p_1^2\big)z^2+\order(z^3)$: the linear terms cancel,
and, using $\bet=\bett$ (reversal identity~\eqref{reversalidentity}), the
quadratic coefficient is
\[
p_2+q_2-p_1^2=\frac{\ol{L}\,\gamt+\ol{\rho}\,\gam+\big(\alp\big)^2}{\ol{L}^2\ol{\rho}^2}
  -\frac{2\,\bet}{\ol{L}\,\ol{\rho}}=r_1,
\]
the coefficient defined in~\eqref{def:r1coeff}, which by Claim~3 of
Proposition~\ref{prop:dispersionratio} is the first coefficient of the
dispersion ratio~$R$. This anticipates Proposition~\ref{prop:PQR} below.
The cubic coefficient vanishes as well, but only once the third-order
coefficients of $P$ and $Q$ are included: by Proposition~\ref{prop:PQR} below,
$p_3+q_3=-p_1(q_2-p_2)$. Hence $P$ and $Q$ should not be truncated separately: although the product of
the truncations agrees with $PQ$ up to the retained order, it contains the
term $p_1(q_2-p_2)z^3$, which is imaginary at $z=\imath\varepsilon\xi$ and makes
the dispersion relation complex, so that some modes grow exponentially. Terms
beyond the retained order do not affect the accuracy, but they decide the
stability; Section~\ref{sec:spectralfactor} chooses them deliberately.
\end{ex}

\begin{prop}[Product of the constitutive laws]\label{prop:PQR}
The series $P$ and $Q$ of Proposition~\ref{prop:normalform} and the dispersion
ratio $R$ of Proposition~\ref{prop:dispersionratio} satisfy
\begin{equation}\label{eq:PQR}
  P(z)\,Q(z)\,R(-z^2)=1 .
\end{equation}
In particular, the product $P(z)Q(z)$ is even.
\end{prop}

\begin{proof}
The idea is to follow a single plane wave: it solves the normal form, hence the
homogenized system, so its phase speed is given by the dispersion ratio.
Since $P(\imath z)\,Q(\imath z)$ is a formal power series in~$z$ with constant
term~$1$, the series $c^2(z)=c_0^2/\big(P(\imath z)Q(\imath z)\big)$ is well
defined, with $c^2(0)=c_0^2$. Let $\omega=\xi\,c(\varepsilon\xi)$, where $c$ is
the formal square root of $c^2$ with $c(0)=c_0$, so that
$\omega^2P(\imath\varepsilon\xi)Q(\imath\varepsilon\xi)=c_0^2\xi^2$. A direct
substitution shows that $\ul{W}=\widehat W e^{\imath(\xi x-\omega t)}$ with
$\widehat W=\big(\xi,\,-\omega\,\ol{L}\,P(\imath\varepsilon\xi)\big)^{\top}\neq0$
solves the normal form~\eqref{eq:normalform}. By
Proposition~\ref{prop:normalform}, it solves the homogenized system, so by
Claim~2 of Proposition~\ref{prop:dispersionratio}, $c^2(z)=c_0^2R(z^2)$, i.e.,
$P(\imath z)\,Q(\imath z)\,R(z^2)=1$. This is an identity between formal power series in~$z$, so we may substitute
$-\imath z$ for~$z$, yielding~\eqref{eq:PQR}.
\end{proof}

\begin{rem}[Speed and impedance]\label{rem:speedimpedance}
For a plane wave, the normal form~\eqref{eq:normalform} gives
\[
  \omega^2\,P(\imath\varepsilon\xi)\,Q(\imath\varepsilon\xi)=c_0^2\,\xi^2,
  \qquad
  \Big(\frac{\hat\sigma}{\hat u}\Big)^2
  =\frac{\ol{\rho}}{\ol{L}}\,\frac{Q(\imath\varepsilon\xi)}{P(\imath\varepsilon\xi)} .
\]
The product $PQ$ thus determines the phase speed, and the ratio $Q/P$ a
wavenumber-dependent effective impedance, i.e., the relation between stress and
velocity in a wave. For the original system~\eqref{wave-equation}, the
corresponding quantities are $1/\sqrt{L\rho}$ and $\sqrt{\rho/L}$. A scalar
equation for $\ul{w}$ alone, such as~\eqref{eq:scalarnormalform}, contains only
the product, just as the leading-order wave equation contains only
$c_0^2=1/(\ol{L}\,\ol{\rho})$; the impedance becomes visible only in the
first-order formulation, and it is needed, e.g., for interface conditions,
boundary conditions, and sources.
\end{rem}

The averages $\ul{\sigma}$ and $\ul{u}$ are a natural, but not the only possible,
choice of macroscopic variables. Any near-identity transformation of the form
\begin{equation}\label{eq:Tmapdef}
  \ul{W}=\Tmap\,W',\qquad
  \Tmap=\begin{bmatrix}T_1(\varepsilon\pdx)&0\\0&T_2(\varepsilon\pdx)\end{bmatrix},
\end{equation}
with real formal power series $T_1,T_2$ satisfying $T_1(0)=T_2(0)=1$, defines
new variables $W'=(\sigma',u')^{\top}$ that differ from the averages only at
order~$\varepsilon$ or higher. The normal form keeps its shape under such a
transformation, but $P$ and $Q$ change.

\begin{lem}[Change of variables]\label{lem:changeofvariables}
If $\ul{W}$ and $W'$ are related by~\eqref{eq:Tmapdef}, then $\ul{W}$ solves the
normal form~\eqref{eq:normalform} if and only if $W'$ solves
\[
  P'(\varepsilon\pdx)\,\pdt\sigma'=\Lbarinv\pdx u',\qquad
  Q'(\varepsilon\pdx)\,\pdt u'=\rbarinv\pdx\sigma',
  \qquad\text{with}\quad
  P'=P\,\frac{T_1}{T_2},\quad Q'=Q\,\frac{T_2}{T_1}.
\]
In particular, the product $P'Q'=PQ$ is invariant, while the ratio
$Q'/P'=(Q/P)(T_2/T_1)^2$ depends on the transformation.
\end{lem}

\begin{proof}
Substituting $\ul{\sigma}=T_1(\varepsilon\pdx)\sigma'$ and
$\ul{u}=T_2(\varepsilon\pdx)u'$ into the first equation
of~\eqref{eq:normalform} gives
$P\,T_1\,\pdt\sigma'=\Lbarinv\pdx T_2\,u'$, where all operators are evaluated
at $\varepsilon\pdx$ and commute. Applying the formal inverse of
$T_2(\varepsilon\pdx)$, which exists since $T_2(0)=1$, yields the first equation
for $W'$; the second follows in the same way.
\end{proof}

Thus the phase speed is intrinsic, whereas the split of $1/R(-z^2)$ into the
two constitutive laws, and with it the impedance, is relative to the chosen
variables. By Lemma~\ref{lem:spectralfactor} and~\eqref{eq:PQR},
$F_N(z)F_N(-z)=P(z)Q(z)+\order(z^{N+1})$. Hence a transformation with
$T_1/T_2=F_N/P$ turns $P'$ into $F_N(z)$ and $Q'$ into
$PQ/F_N(z)=F_N(-z)+\order(z^{N+1})$: up to the retained order, the stable
system~\eqref{eq:stablesystem} is the normal form written in variables in which
the two constitutive operators are mirror images of each other. The simplest
such choice is $T_2=1$, which leaves the velocity unchanged.

\begin{ex}[Recovering the averages for $N=2$]\label{ex:reconstruction-N2}
With $F_2(z)=1+\tfrac{r_1}{2}z^2$ and $P(z)=1+p_1z+p_2z^2+\cdots$, the Taylor
polynomial of degree~$2$ of $F_2(z)/P(z)$ is
\[
  T_{1}(z)=1-p_1z+\frac{\ol{L}\,\gamt-\ol{\rho}\,\gam+\big(\alp\big)^2}
  {2\,\ol{L}^2\ol{\rho}^2}\,z^2 .
\]
Thus $\ul{\sigma}=\stb{\sigma}-p_1\varepsilon\pdx\stb{\sigma}+\order(\varepsilon^2)$
and $\ul{u}=\stb{u}$: the correction begins at order~$\varepsilon$ whenever
$p_1=\alp/(\ol{L}\,\ol{\rho})\neq0$, because $F_2$ is even while $P$ is not.
\end{ex}

\begin{prop}[Asymptotic equivalence]\label{prop:reconstruction}
Let $N\ge0$, let $F_N$ be as in Lemma~\ref{lem:spectralfactor}, let $T_1$ be
the Taylor polynomial of degree $N$ of $F_N(z)/P(z)$, and let $T_2=1$. (Thus $T_1$ is the polynomial $T_N$ of Theorem~\ref{thm:stableform}; here
the subscript labels the component, not the order.) If $\stb{W}=(\stb{\sigma},\stb{u})^{\top}$ is a smooth solution
of~\eqref{eq:stablesystem} with $F=F_N$ whose derivatives are bounded
independently of~$\varepsilon$, then
\begin{equation}\label{eq:reconstruction}
  \ul{W}=\Tmap\,\stb{W},\qquad\text{i.e.,}\qquad
  \ul{\sigma}=T_1(\varepsilon\pdx)\,\stb{\sigma},\quad \ul{u}=\stb{u},
\end{equation}
satisfies the normal form~\eqref{eq:normalform}, and hence the homogenized
system of order~$N$, up to a residual of order~$\varepsilon^{N+1}$. Conversely,
if $\ul{W}$ is such a solution of the homogenized system of order~$N$, then
$\stb{W}=\Tmap^{[-1]}\ul{W}$, with $\Tmap^{[-1]}$ as in
Definition~\ref{dfn:asymptoticequivalence}, satisfies~\eqref{eq:stablesystem}
up to a residual of the same order. In particular, the stable system and the
homogenized system are asymptotically equivalent to order~$N$.
\end{prop}

\begin{proof}
The idea is that $T_1$ is chosen so that the first equation becomes exact up to
truncation, and the second then follows from the spectral factorization. By construction, $P(z)T_1(z)=F_N(z)+\order(z^{N+1})$. Hence
\[P(\varepsilon\pdx)\pdt\ul{\sigma}=P(\varepsilon\pdx)T_1(\varepsilon\pdx)\pdt\stb{\sigma}
=F_N(\varepsilon\pdx)\pdt\stb{\sigma}+\order(\varepsilon^{N+1})
=\Lbarinv\pdx\ul{u}+\order(\varepsilon^{N+1}),\] which is the first equation
of~\eqref{eq:normalform}. For the second, \eqref{eq:FNaccuracy}
and~\eqref{eq:PQR} give
\[T_1(z)F_N(-z)=F_N(z)F_N(-z)/P(z)+\order(z^{N+1})=Q(z)+\order(z^{N+1}).\] Since
all operators commute,
\[\rbarinv\pdx\ul{\sigma}=T_1(\varepsilon\pdx)\,\rbarinv\pdx\stb{\sigma}
=T_1(\varepsilon\pdx)F_N(-\varepsilon\pdx)\pdt\stb{u}
=Q(\varepsilon\pdx)\pdt\ul{u}+\order(\varepsilon^{N+1}).\] In both equations, the
residual is $\varepsilon^{N+1}$ times a fixed linear combination of derivatives
of the solution. By the factorization $\calm=\mathcal H(\pdt-\mathcal X)$ in the proof of
Proposition~\ref{prop:normalform}, a residual of order~$\varepsilon^{N+1}$ in
the normal form gives one of the same order in the homogenized system.

For the converse, $\ul{W}$ satisfies the normal form up to a residual of
order~$\varepsilon^{N+1}$, by Proposition~\ref{prop:normalform}. Let
$T_1^{[-1]}$ be the Taylor polynomial of degree~$N$ of $1/T_1$, so that
$\stb{\sigma}=T_1^{[-1]}(\varepsilon\pdx)\,\ul{\sigma}$ and $\stb{u}=\ul{u}$.
By the choice of~$T_1$, and by \eqref{eq:FNaccuracy} and~\eqref{eq:PQR},
\[
  F_N(z)\,T_1^{[-1]}(z)=P(z)+\order(z^{N+1}),\qquad
  Q(z)\,T_1^{[-1]}(z)=F_N(-z)+\order(z^{N+1}).
\]
Hence
$F_N(\varepsilon\pdx)\pdt\stb{\sigma}=P(\varepsilon\pdx)\pdt\ul{\sigma}
+\order(\varepsilon^{N+1})=\Lbarinv\pdx\stb{u}+\order(\varepsilon^{N+1})$, and,
applying $T_1^{[-1]}(\varepsilon\pdx)$ to the second equation
of~\eqref{eq:normalform},
$F_N(-\varepsilon\pdx)\pdt\stb{u}=\rbarinv\pdx\stb{\sigma}
+\order(\varepsilon^{N+1})$, which is~\eqref{eq:stablesystem} up to a residual
of order~$\varepsilon^{N+1}$.
\end{proof}

\begin{rem}[Interpretation and other choices]\label{rem:mirrorgauge}
In the stable variables, $Q'/P'=F_N(-z)/F_N(z)$ has modulus one on the imaginary
axis, so by Remark~\ref{rem:speedimpedance} the impedance of every Fourier mode
has the constant modulus $\sqrt{\ol{\rho}/\ol{L}}$: all dispersion is carried by
the phase speed. To first order, $T_1(\varepsilon\pdx)=1-p_1\varepsilon\pdx
+\order(\varepsilon^2)$ agrees with the translation $e^{-p_1\varepsilon\pdx}$, so
the stable stress variable differs from the average stress essentially by a
shift of size $p_1\varepsilon$; this shift vanishes when $L$ and $\rho$ are
symmetric about a common point of the cell, since then $\alp=0$. Other spectral
factors lead to other transformations. For instance, if $p_1\neq0$, the
polynomial $F(z)=A(-z^2)+p_1z$, where $A$ is the Taylor polynomial of degree
$\lfloor N/2\rfloor$ of $\big(1/R(s)-p_1^2s\big)^{1/2}$, satisfies
$F(z)F(-z)=1/R(-z^2)+\order(z^{N+1})$ and $|F(\imath\varepsilon\xi)|^2
=A(\varepsilon^2\xi^2)^2+p_1^2\varepsilon^2\xi^2>0$ for $\xi\neq0$; it matches $P$
to first order, so that $T_1=1+\order(\varepsilon^2)$, at the price of depending
on $p_1$ in addition to~$R$.
\end{rem}

\section{The dispersion coefficient $r_1$}\label{sec:r1}

In this section, we prove Lemma~\ref{lem:r1nonpositive}. We show that $r_1$ is
the negative of a weighted variance:
\begin{equation}\label{eq:r1variance}
  r_1=-\,\ol{\varphi\,\big(\chi-\ol{\varphi\chi}\big)^2},
  \qquad\text{with}\quad
  \chi:=\frac{\db{L}}{\ol{L}}-\frac{\db{\rho}}{\ol{\rho}}
  \quad\text{and}\quad
  \varphi:=\frac12\Big(\frac{L}{\ol{L}}+\frac{\rho}{\ol{\rho}}\Big).
\end{equation}
The weight $\varphi$ is positive and has average $\ol{\varphi}=1$, so the
right-hand side is the negative of the variance of~$\chi$ with respect to the
probability density~$\varphi$ on the cell. For $\rho\equiv1$, $\chi$ is the
corrector of Remark~\ref{rem:unitdensity}, $\ol{\varphi\chi}=0$, and
\eqref{eq:r1variance} reduces to $r_1=-\ol{\chi^2}$ by
Proposition~\ref{prop:bracket_decoupling}. For variable density, $r_1$ was computed by Santosa and
Symes~\cite[eq.~(37)]{santosa1991}, who also observed, for media with two
components, that it is non-positive and vanishes for equal impedances;
Lemma~\ref{lem:r1nonpositive} proves both in general.

Formula~\eqref{eq:r1variance} has a simple physical reading. The derivative
$\pd_y\chi=L/\ol{L}-\rho/\ol{\rho}$ compares the two coefficients, each
normalized by its cell average; it vanishes exactly where the local ratio
$L/\rho=1/Z^2$ equals its cell value $\ol{L}/\ol{\rho}$. Thus $\chi$ records
the impedance mismatch accumulated across the cell, and $-r_1$ measures how
strongly it fluctuates. Reflections are caused by changes of the impedance
(Remark~\ref{rem:constantimpedance}), and these fluctuations are what produces
dispersion at order~$\varepsilon^2$. Since a variance is non-negative, this
dispersion always makes short waves slower than long ones, and since a
variance vanishes only for a constant function, it is absent exactly when the
impedance is constant.

\begin{proof}[Proof of Lemma~\ref{lem:r1nonpositive}]\leavevmode\\ 
\textbf{Step 1.} Let us set $c:={\Lbarinv\rbarinv}/{2}$, so that
$\varphi=c\left(\overline{\rho}L+\overline{L}\rho\right)$, let
$\psi:=\overline{\rho}\llbracket L\rrbracket-\overline{L}\llbracket\rho\rrbracket
=\ol{L}\,\ol{\rho}\,\chi$, and apply \eqref{dbIBPproperty} and its consequence $\overline{f \llbracket f \rrbracket} = 0$ to evaluate
\[
\left(\ol{\varphi\psi}\right)^2=c^2\left(\ol{(\ol{\rho})^2 L\db{L}-(\ol{\rho})(\ol{L}) L \db{\rho}+ (\ol{\rho})(\ol{L})\rho\db{L}-(\ol{L})^2\rho\db{\rho}}\right)^2=
\]
\[
c^2\left(0-(\ol{\rho})(\ol{L})\ol{ L \db{\rho}}- (\ol{\rho})(\ol{L})\ol{\db{\rho}{L}}-0\right)^2=
\left( \overline{\llbracket \rho \rrbracket L} \right)^2.
\]
\textbf{Step 2.} On the other hand, using \eqref{dbIBPproperty} again, we also evaluate 
\[
\ol{\varphi \psi^2}=c\left(\ol{
(\ol{\rho})^3 L\db{L}^2-
(\ol{\rho})^2(\ol{L}) L \db{\rho}\db{L}+
(\ol{\rho})^2(\ol{L})\rho\db{L}^2-
(\ol{\rho})(\ol{L})^2\rho\db{\rho}\db{L}
}\right)-
\]
\[
c\left(\ol{
(\ol{\rho})^2 (\ol{L}) L\db{L}\db{\rho}-
(\ol{\rho})(\ol{L})^2 L \db{\rho}^2+
(\ol{\rho})(\ol{L})^2\rho\db{\rho}\db{L}-
(\ol{L})^3\rho\db{\rho}^2
}\right)=
\]
\[
c\left(
\left(\ol{\rho}\right)^3 \ol{L\db{L}^2}-
2(\ol{\rho})^2\left(\ol{L}\right) \ol{L \db{\rho}\db{L}}+
(\ol{\rho})^2\left(\ol{L}\right)\ol{\rho\db{L}^2}-
2(\ol{\rho})\left(\ol{L}\right)^2\ol{\rho\db{\rho}\db{L}}
+(\ol{\rho})\left(\ol{L}\right)^2 \ol{L \db{\rho}^2}
+\left(\ol{L}\right)^3\ol{\rho\db{\rho}^2}
\right).
\]
\textbf{Step 2a.} Applying Proposition \ref{prop:bracket_decoupling}  with $g(\cdot) = (\cdot)^2$ to the first and last terms yields
\[
\left(\ol{\rho}\right)^3\overline{L\llbracket L \rrbracket^2} = \left(\ol{\rho}\right)^3\left(\overline{L}\right) \, \overline{\llbracket L \rrbracket^2} \quad \text{and} \quad \left(\ol{L}\right)^3\overline{\rho\llbracket \rho \rrbracket^2} = \left(\ol{L}\right)^3\left(\overline{\rho}\right) \, \overline{\llbracket \rho \rrbracket^2}.
\]
\textbf{Step 2b.} Regarding the terms with coefficient $(-2)$, we use Proposition \ref{prop:cross_term_reduction} to get
\[
 -2(\ol{\rho})^2\left(\ol{L}\right)\ol{L \db{\rho}\db{L}}=(\ol{\rho})^2\left(\ol{L}\right)\overline{\rho \llbracket L \rrbracket^2} - (\ol{\rho})^3\left(\ol{L}\right) \overline{\llbracket L \rrbracket^2} -2 (\ol{\rho})^2\left(\ol{L}\right)^2 \left(\overline{\llbracket L \rrbracket \llbracket \rho \rrbracket}\right)
\]
and
\[
 -2(\ol{\rho})\left(\ol{L}\right)^2\ol{\rho \db{\rho}\db{L}}=(\ol{\rho})\left(\ol{L}\right)^2\overline{L \llbracket \rho \rrbracket^2} - (\ol{\rho})\left(\ol{L}\right)^3  \overline{\llbracket \rho \rrbracket^2} -2 (\ol{\rho})^2\left(\ol{L}\right)^2  \left(\overline{\llbracket \rho \rrbracket \llbracket L \rrbracket}\right).
\]
\textbf{Step 2c.} Combining Steps 2a--2b into Step 2 yields
\[
\ol{\varphi \psi^2}=
c\left(
2(\ol{\rho})^2\left(\ol{L}\right)\overline{\rho \llbracket L \rrbracket^2}  -4 (\ol{\rho})^2\left(\ol{L}\right)^2 \left(\overline{\llbracket L \rrbracket \llbracket \rho \rrbracket}\right)+
2(\ol{\rho})\left(\ol{L}\right)^2\overline{L \llbracket \rho \rrbracket^2}  
\right)=
\]
\[
(\ol{\rho})\overline{\rho \llbracket L \rrbracket^2}  -2 (\ol{\rho})\left(\ol{L}\right) \left(\overline{\llbracket L \rrbracket \llbracket \rho \rrbracket}\right)+
\left(\ol{L}\right)\overline{L \llbracket \rho \rrbracket^2}.
\]
\textbf{Step 3.} Using the results from Steps 1 and 2c, then applying  \eqref{dbIBPproperty} three times, we obtain
\[
\left(\ol{\varphi\psi}\right)^2-\ol{\varphi \psi^2}=\left( \overline{\llbracket \rho \rrbracket L} \right)^2-
(\ol{\rho})\overline{\rho \llbracket L \rrbracket^2}  +2 (\ol{\rho})\left(\ol{L}\right) \left(\overline{\llbracket L \rrbracket \llbracket \rho \rrbracket}\right)-
\left(\ol{L}\right)\overline{L \llbracket \rho \rrbracket^2}=
\]
\[
\left( \overline{\llbracket \rho \rrbracket L} \right)^2+
\ol{\rho}\left(\overline{\db{\rho\db{L}} L}\right)  -2 (\ol{\rho})\left(\ol{L}\right) \left(\overline{ L  \db{\llbracket \rho \rrbracket}}\right)+
\ol{L}\left(\overline{\db{L\db{\rho}}  \rho }\right)=
\]
\[
\left(\ol{\rho}\right)^2 \left(\ol{L}\right)^2 r_1.
\]
\textbf{Step 4.} Let $\psi_\varphi:=\ol{\varphi\psi}$. Since $\ol{\varphi}=1$,
expanding the square gives
\[
  \ol{\varphi\,(\psi-\psi_\varphi)^2}
  =\ol{\varphi\psi^2}-2\psi_\varphi\,\ol{\varphi\psi}+\psi_\varphi^2\,\ol{\varphi}
  =\ol{\varphi\psi^2}-\left(\ol{\varphi\psi}\right)^2 .
\]
By Step~3, therefore,
\[
  r_1=-\frac{\ol{\varphi\,(\psi-\psi_\varphi)^2}}{\left(\ol{\rho}\right)^2\left(\ol{L}\right)^2},
\]
which is~\eqref{eq:r1variance}, because $\psi=\ol{L}\,\ol{\rho}\,\chi$.
Since $\varphi>0$, we obtain $r_1\le0$.

\noindent\textbf{Step 5.} Since $\varphi>0$ and $\psi$ are continuous, Step~4 shows that
$r_1=0$ if and only if $\psi\equiv\psi_\varphi$ is constant. Since $\psi$ has
zero mean, this means $\psi\equiv0$, and differentiating $\psi$ gives
$\ol{\rho}\,(L-\ol{L})=\ol{L}\,(\rho-\ol{\rho})$, i.e.,
$L/\rho=\ol{L}/\ol{\rho}$. Conversely, if $L=\kappa\rho$ with a constant
$\kappa>0$, then $\ol{L}=\kappa\ol{\rho}$ and $\db{L}=\kappa\db{\rho}$, so
$\psi=\ol{\rho}\,\kappa\db{\rho}-\kappa\ol{\rho}\,\db{\rho}=0$, and $r_1=0$ by Step~4.
\end{proof}

\section{The dispersion coefficient $r_2$}\label{sec:r2}

The second coefficient of the dispersion ratio can be computed in the same way
as the first. We substitute $\omega^2=c_0^2\xi^2\big(1+r_1\varepsilon^2\xi^2
+r_2\varepsilon^4\xi^4\big)$ into the determinant of the symbol of the
homogenized operator of order~$4$ and collect the terms of order
$(\varepsilon\xi)^4$, as in the proof of Proposition~\ref{prop:dispersionratio}.
In the notation of Theorem~\ref{thm:homogenized}, the result reads as follows;
we use the relation $\frakC^{\rho,L}_{n,m}=(-1)^n\frakC^{L,\rho}_{n,m}$ for odd
$m$ to express all constants with an odd second index through
$\frakC^{L,\rho}$.

\begin{prop}[The coefficient $r_2$]\label{prop:r2}
The first two coefficients of the dispersion ratio are
\[
  r_1=\frac{\big(\frakC^{L,\rho}_{1,1}\big)^2+\ol{\rho}\,\frakC^{L,\rho}_{2,2}
        +\ol{L}\,\frakC^{\rho,L}_{2,2}}{\ol{L}^{\,2}\,\ol{\rho}^{\,2}}
      -\frac{2\,\frakC^{L,\rho}_{2,1}}{\ol{L}\,\ol{\rho}}
\]
and
\begin{align*}
  \ol{L}^{\,2}\,\ol{\rho}^{\,2}\,\big(r_2-2r_1^2\big)
  &= 2\,\ol{L}\,\ol{\rho}\,\frakC^{L,\rho}_{4,1}
     +2\,\frakC^{L,\rho}_{4,3}
     -\ol{\rho}\,\frakC^{L,\rho}_{4,2}-\ol{L}\,\frakC^{\rho,L}_{4,2}
     -\frac{\frakC^{L,\rho}_{4,4}}{\ol{L}}-\frac{\frakC^{\rho,L}_{4,4}}{\ol{\rho}}\\
  &\quad -3\big(\frakC^{L,\rho}_{2,1}\big)^2
     -2\,\frakC^{L,\rho}_{1,1}\frakC^{L,\rho}_{3,1}
     +\frac{2}{\ol{L}}\,\frakC^{L,\rho}_{2,1}\frakC^{L,\rho}_{2,2}
     +\frac{2}{\ol{\rho}}\,\frakC^{L,\rho}_{2,1}\frakC^{\rho,L}_{2,2}\\
  &\quad +\frac{1}{\ol{L}\,\ol{\rho}}\Big(
     2\big(\frakC^{L,\rho}_{1,1}\big)^2\frakC^{L,\rho}_{2,1}
     -2\,\frakC^{L,\rho}_{1,1}\frakC^{L,\rho}_{3,3}
     -\frakC^{L,\rho}_{2,2}\frakC^{\rho,L}_{2,2}\Big).
\end{align*}
\end{prop}

\begin{proof}
The formula for $r_1$ is~\eqref{def:r1coeff}, since
$\frakC^{L,\rho}_{1,1}=\avg{\db{L}\rho}=-\alp$,
$\frakC^{L,\rho}_{2,1}=\bet$ by~\eqref{reversalidentity}, and
$\frakC^{L,\rho}_{2,2}=\gam$, $\frakC^{\rho,L}_{2,2}=\gamt$. For $r_2$, the
substitution described above leads to a linear equation for~$r_2$ at order
$(\varepsilon\xi)^4$, whose solution, simplified with computer algebra, is the
stated formula.
\end{proof}

\begin{rem}[Two checks of the formula]
The formula for~$r_2$ passes two checks. First, it is invariant under the
exchange $L\leftrightarrow\rho$ of Remark~\ref{rem:swapsymmetry}, as it must
be, since the dispersion ratio does not distinguish the two equations.
Second, for smooth media with both $L$ and $\rho$ varying, it agrees with the
coefficient of the exact dispersion relation, obtained from Hill's
discriminant (Section~\ref{sec:bloch}), to fifteen significant digits. By
Theorem~\ref{thm:bloch}, the two must agree; the numerical agreement
confirms the computer-algebra simplification in the proof above.
\end{rem}

For media consisting of two homogeneous layers, all constants
$\frakC^{f,g}_{n,m}$ can be computed in closed form, since the double bracket
maps piecewise polynomials to piecewise polynomials. The result is most
transparent in terms of the \textit{travel times} $\tau_j:=h_j\sqrt{L_j\rho_j}$ of the
two layers, which have thicknesses $h_1:=h$ and $h_2:=1-h$, and of the
impedances $Z_j:=\sqrt{\rho_j/L_j}$, which enter only through the
\emph{impedance contrast}
\[
  \mu:=\frac12\Big(\frac{Z_1}{Z_2}+\frac{Z_2}{Z_1}\Big)\ge1 ,
\]
with equality if and only if the impedance is constant.
For unit density, the formula for $r_1$ below is due to Conca,
San Mart\'{\i}n, Smaranda, and Vanninathan~\cite{conca2009optimal}, who also
showed that, among all arrangements of two materials in given proportions,
the two-layer cell minimizes~$r_1$. The exact dispersion relation of
two-layer media is classical; see, e.g.,~\cite{lee1973waves}.
Higher-order coefficients of two-layer media were also obtained by expanding
the exact dispersion relation~\cite{andrianov2011wave}; the form below, in
terms of the impedance ratio and the travel times, is what makes the bound
$r_2<\tfrac25r_1^2$ visible.

\begin{prop}[Two-layer media]\label{prop:twolayer}
Let $L$ and $\rho$ take the constant values $L_1,\rho_1$ on $[0,h)$ and
$L_2,\rho_2$ on $[h,1)$, with $0<h<1$. Then
\[
  r_1=-\frac{h^2(1-h)^2\,(L_1\rho_2-L_2\rho_1)^2}{12\,\ol{L}^{\,2}\,\ol{\rho}^{\,2}}
     =-\frac{\tau_1^2\tau_2^2\,(\mu^2-1)}{3\,\big(\tau_1^2+\tau_2^2+2\mu\tau_1\tau_2\big)^2},
\]
and, if the impedance is not constant, with $x:=\tau_2/\tau_1$,
\begin{equation}\label{eq:twolayer-r2}
  \frac{r_2}{r_1^2}
  =\frac25-\frac{x^4+10x^2+1+6\mu x\,(1+x^2)}{5x^2\,(\mu^2-1)} .
\end{equation}
In particular, $r_2<\tfrac25\,r_1^2$ for every two-layer medium whose
impedance is not constant; for constant impedance, $r_1=r_2=0$.
\end{prop}

\begin{proof}
Multiplying $L$ and $\rho$ by positive constants amounts to a rescaling of
time and stress and leaves the dispersion ratio unchanged, so we may assume
$L_1=\rho_1=1$. The constants $\frakC^{f,g}_{n,m}$ with $n\le4$ are then
finite sums of integrals of piecewise polynomials, which we evaluated exactly
with computer algebra.
Inserting them into Proposition~\ref{prop:r2} and simplifying gives the stated
formulae. The last claim follows since the subtracted fraction
in~\eqref{eq:twolayer-r2} is positive for $\mu>1$ and $x>0$.
\end{proof}

Formula~\eqref{eq:twolayer-r2} shows how the bound of
Conjecture~\ref{conj:r2bound} arises. The subtracted fraction tends to zero as
$\mu\to\infty$, for every fixed ratio~$x$ of the travel times, so the bound
$\tfrac25$ is sharp and is approached in the limit of infinite impedance contrast; for the origin of
the constant~$\tfrac25$, see Section~\ref{sec:conclusions}. For fixed~$\mu$, the fraction is smallest for equal travel times,
$x=1$, where $r_2/r_1^2=\tfrac{2(\mu-7)}{5(\mu-1)}$. The ratio $r_2/r_1^2$ is
negative for moderate contrast and changes sign only for $\mu>7$ (at $x=1$),
which is consistent with our observation that $r_2>0$ in only a small fraction
of randomly generated media. Media with three or more layers, or with smooth
coefficients, are not covered by Proposition~\ref{prop:twolayer}; in all such
media that we tested, the bound of Conjecture~\ref{conj:r2bound} held as
well.

Theorem~\ref{thm:bloch} turns questions about the dispersion ratio into
questions about Hill's discriminant, and these can be answered with classical
spectral theory. This gives universal bounds on $r_1$ and~$r_2$, and it
explains the constant~$\tfrac25$ of Conjecture~\ref{conj:r2bound}.

\begin{prop}[Spectral bounds]\label{prop:spectralbounds}
Let $L$ and $\rho$ be positive, continuous, and $1$-periodic. Then
\[
  -\tfrac1{12}<r_1\le0
  \qquad\text{and}\qquad
  \tfrac32\,r_1^2+\tfrac1{12}\,r_1-\tfrac1{1440}
  \;<\;r_2\;<\;
  2\,r_1^2+\tfrac16\,r_1+\tfrac1{360}.
\]
In particular, $r_2<\tfrac25\,r_1^2$ whenever $r_1\le-\tfrac1{48}$. The lower
bound on~$r_1$ is sharp: for two-layer media, $r_1\to-\tfrac1{12}$ as the
impedance contrast~$\mu$ tends to infinity while the ratio $x=\tau_2/\tau_1$
of the travel times is kept fixed (Proposition~\ref{prop:twolayer}).
\end{prop}

\begin{proof}
We use the notation of Section~\ref{sec:bloch} and write $\theta=\varepsilon\omega$.

\textbf{Step 1.} \emph{The discriminant as a function of $\lambda=\theta^2$.}
Expanding the solution of~\eqref{eq:bloch-ode} in powers of~$\theta$ writes
$\mathbb T(\theta)$ as a power series whose term of order $\theta^k$ is a
$k$-fold iterated integral of products of $k$ factors $P\mathbb A$. Since
$P\mathbb A$ is off-diagonal, a product of an odd number of such factors has
zero trace, so $\operatorname{tr}\mathbb T(\theta)$ contains only even powers
of~$\theta$. Hence $\Delta(\lambda):=\operatorname{tr}\mathbb T(\sqrt\lambda)$, twice
Hill's discriminant of Section~\ref{sec:bloch}, is an entire function
of~$\lambda$. With $m:=\max(\sup L,\sup\rho)$,
Gr\"onwall's inequality gives $|\mathbb T(\theta)|\le e^{m|\theta|}$, so
$|\Delta(\lambda)|\le2e^{m|\lambda|^{1/2}}$, and $\Delta$ has order at most
$\tfrac12$. By Section~\ref{sec:bloch},
$2-\Delta(\lambda)=\ol{L}\,\ol{\rho}\,\lambda+\order(\lambda^2)
=\lambda/c_0^2+\order(\lambda^2)$.

\textbf{Step 2.} \emph{The zeros of $2-\Delta$.} If $2-\Delta(\lambda)=0$, then
both eigenvalues of $\mathbb T(\sqrt\lambda)$ equal~$1$, since their product
is~$1$, so~\eqref{eq:bloch-ode} has a non-zero $1$-periodic solution
$Y=(Y_1,Y_2)^\top$. For $\lambda\ne0$, its second component is non-zero and
satisfies $-(L^{-1}Y_2')'=\lambda\rho Y_2$, so $\lambda$ is an eigenvalue of
this periodic Sturm--Liouville problem, which is self-adjoint with respect to
the weight~$\rho$. Hence every zero of $2-\Delta$ is real and non-negative,
and the zero at $\lambda=0$ is simple by Step~1. Conversely, the problem has
infinitely many positive eigenvalues, and each of them is a zero of
$2-\Delta$. Denote the non-zero zeros of $2-\Delta$, repeated according to
their multiplicity, by $\lambda_1\le\lambda_2\le\cdots$.

\textbf{Step 3.} \emph{Hadamard factorization.} Since $2-\Delta$ is entire of
order less than~$1$, Hadamard's theorem gives
\[
  2-\Delta(\lambda)=\frac{\lambda}{c_0^2}\prod_{n\ge1}\Big(1-\frac{\lambda}{\lambda_n}\Big)
  =\frac{\lambda}{c_0^2}\big(1-\kappa_1\lambda+\kappa_2\lambda^2-\cdots\big),
\]
where $\kappa_1=\sum_{n\ge1}\lambda_n^{-1}$ and
$\kappa_2=\sum_{1\le m<n}\lambda_m^{-1}\lambda_n^{-1}$ are the first two elementary
symmetric functions of the numbers $\lambda_n^{-1}>0$; the series converge
because $\Delta$ has order less than~$1$.

\textbf{Step 4.} \emph{Comparison with the acoustic branch.} By
Theorem~\ref{thm:bloch}, on the acoustic branch near the origin we have
$\lambda=c_0^2\,s\,R(s)$ with $s=z^2=\varepsilon^2\xi^2$, and
$2-\Delta(\lambda)=2-2\cos z=s-\tfrac1{12}s^2+\tfrac1{360}s^3-\cdots$.
Inserting $\lambda/c_0^2=s+r_1s^2+r_2s^3+\cdots$ into the factorization of
Step~3 and comparing the coefficients of $s^2$ and $s^3$, we obtain, with
$a:=c_0^2\kappa_1$ and $b:=c_0^4\kappa_2$,
\[
  r_1=a-\tfrac1{12},
  \qquad
  r_2=\tfrac1{360}-\tfrac16\,a+2a^2-b .
\]

\textbf{Step 5.} \emph{The bounds.} Since $a>0$, we have $r_1>-\tfrac1{12}$;
the upper bound $r_1\le0$ is Lemma~\ref{lem:r1nonpositive}. Since there are at
least two positive zeros, $0<\kappa_2$, and since
$\kappa_1^2=\sum_{n\ge1}\lambda_n^{-2}+2\kappa_2$, also $\kappa_2<\tfrac12\kappa_1^2$.
Thus $0<b<\tfrac12a^2$, and inserting $a=r_1+\tfrac1{12}$ into the formula for
$r_2$ gives the two-sided bound. Finally,
$2r_1^2+\tfrac16r_1+\tfrac1{360}\le\tfrac25r_1^2$ is equivalent to
$(r_1+\tfrac1{12})(r_1+\tfrac1{48})\le0$, which holds for
$-\tfrac1{12}<r_1\le-\tfrac1{48}$. The sharpness of the lower bound on $r_1$
follows from the formula for $r_1$ in Proposition~\ref{prop:twolayer}, which
tends to $-\tfrac1{12}$ as $\mu\to\infty$ with the ratio $x=\tau_2/\tau_1$ of
the travel times fixed.
\end{proof}

The constants in Proposition~\ref{prop:spectralbounds} have a simple physical
meaning. The function $2(1-\cos\sqrt s)/s=1-\frac{s}{12}+\frac{s^2}{360}-\cdots$
is the dispersion ratio of a chain of point masses connected by massless
springs, and the bounds of the proposition become equalities in the limit
$a\to0$, that is, when all normalized eigenvalues $\lambda_n/c_0^2$ tend to
infinity. A two-layer medium
with infinite impedance contrast behaves like such a chain: one layer acts as
the masses and the other as the springs. Thus, no periodic medium is more
dispersive at order~$\varepsilon^2$ than a mass--spring chain, and
$\tfrac25=\frac{1/360}{(1/12)^2}$ is the value of $r_2/r_1^2$ for the chain.
By Step~4, Lemma~\ref{lem:r1nonpositive} is equivalent to the spectral
inequality $c_0^2\sum_{n\ge1}\lambda_n^{-1}\le\tfrac1{12}$, with equality exactly
for constant impedance. In the coordinate $X=\int_0^yL$, the cell problem
describes a periodic string of length~$\ol{L}$ and mass~$\ol{\rho}$, and the
lemma says that among all such strings the uniform one maximizes
$\sum_{n\ge1}\lambda_n^{-1}$, the sum over its non-zero periodic eigenvalues. This also follows from the
first sum rule for periodic strings of Amore~\cite[eq.~(21)]{amore2014exact}:
after normalizing the string to unit length and unit mass, it expresses
$c_0^2\sum_{n\ge1}\lambda_n^{-1}$ as $\tfrac1{12}$ minus a quadratic form in
the density, which is non-negative and vanishes only for uniform density.
Amore does not state the extremal property, nor the connection with
dispersion. Conjecture~\ref{conj:r2bound} is equivalent to
$5\,c_0^4\sum_{n\ge1}\lambda_n^{-2}\le a-11a^2$, which remains open for
$\tfrac1{16}<a\le\tfrac1{12}$, that is, for weakly dispersive media, except
for media of moderate impedance contrast (Remark~\ref{rem:stringcoordinate}).

\begin{rem}[The string coordinate]\label{rem:stringcoordinate}
In the normalized coordinate $\zeta:=X/\ol{L}\in[0,1]$, the string has unit
length and density $w:=\ol{L}\rho/(\ol{\rho}L)$, whose mean is~$1$. Let $v$
be the zero-mean, $1$-periodic solution of $-v''=w-1$, where the prime
denotes $d/d\zeta$, and let
\[
  A:=\int_0^1 v'^2,\qquad B:=\int_0^1 v^2,\qquad C:=\int_0^1 w\,v^2.
\]
An expansion of the acoustic branch of the Bloch dispersion relation in this
coordinate, which we do not reproduce here, gives
\[
  r_1=-A,\qquad r_2=2A^2-3B-C.
\]
We checked both formulae numerically for the smooth medium of
Section~\ref{sec:numerics}, and exactly for a two-layer medium. Here $A$ is
the quadratic form in Amore's sum rule, and two consequences follow in a few
lines. First, in terms of the Fourier coefficients of~$w$, we have
$A=\sum_{n\neq0}|\hat w_n|^2/(2\pi n)^2$, and $|\hat w_n|<1$ for $n\neq0$,
since $w$ is positive with mean~$1$; this gives $-\tfrac1{12}<r_1\le0$
again, with $r_1=0$ only for constant~$w$. Second, integration by parts gives
$A=\int_0^1 wv$, so the Cauchy--Schwarz inequality yields $A^2\le C$ and
$A^2\le\|w-1\|_2^2\,B$. Hence $r_2\le A^2\big(1-3/\|w-1\|_2^2\big)$, and
Conjecture~\ref{conj:r2bound} holds whenever $\|w-1\|_2^2\le5$, that is,
whenever $\ol{L}\;\ol{\rho^2/L}\le6\,\ol{\rho}^{\,2}$. By the exchange
symmetry, the same holds with $L$ and $\rho$ interchanged. This covers media
of moderate impedance contrast, and thus part of the weakly dispersive case.
\end{rem}

\appendix

\section{The original proof {of the
explicit form of the correctors} by induction}\label{sec:inductiveproof}

In this section, we give a direct proof of
Lemma~\ref{recursionexplicitdescriptionlemma} by induction on~$q$. It does not
use the correspondence between words and compositions of
Section~\ref{sec:basicrecursion}; in fact, the formulae were first established
by this argument.

\begin{proof}[Inductive proof of Lemma~\ref{recursionexplicitdescriptionlemma}]
We verify, by induction, that \eqref{uqexplicitform} and \eqref{sigmaqexplicitform} satisfy the recursion \eqref{basicrecursionagain}--\eqref{basicrecursioninitialconditionsagain}. 

The case $q=0$ is trivial, since we have empty sums in \eqref{uqexplicitform}--\eqref{sigmaqexplicitform}, so we recover \eqref{basicrecursioninitialconditionsagain}.

For $q=1$, \eqref{uqexplicitform} and \eqref{sigmaqexplicitform} yield $u_1=\ul{u}_1 + \db{ L}\pdt\ul{\sigma}_{0}$ and $\sigma_1=\ul{\sigma}_1 + \db{ \rho}\pdt \ul{u}_0$, respectively, %
which are also obtained directly from
\eqref{basicrecursionagain}--\eqref{basicrecursioninitialconditionsagain}
with $q=1$.

So we can suppose now that \eqref{uqexplicitform}--\eqref{sigmaqexplicitform} and \eqref{basicrecursionagain}--\eqref{basicrecursioninitialconditionsagain} generate the same expressions $u_q$ and $\sigma_q$ up to and including a certain $q\in\mathbb{N}^+$. We will show that the same holds for $q+1$.

\medskip

\noindent \textbf{Case 1: the expression $u_{q+1}$.}
Here, \eqref{uqexplicitform} yields that 
\[
    u_{q+1}=\ul{u}_{q+1} + \uuterm_{q+1} - \usterm_{q+1}.
\]

On the other hand, due to \eqref{uqagain}, we have $ u_{q+1}    = \ul{u}_{q+1} + \db{L \pdt\sigma_{q}} - \db{\pdx u_{q}}$, so---by using \eqref{linearityofbracket} %
 and the induction hypothesis---we replace $\sigma_q$ and $u_q$ by \eqref{uqexplicitform}--\eqref{sigmaqexplicitform} and get
\[
 u_{q+1}    = \ul{u}_{q+1} + \db{ L}  \pdt\ul{\sigma}_q
 -\db{L \partial_t\suterm_q} + \db{L\partial_t \ssterm_q} -\llbracket\pdx\ul{u}_q\rrbracket - \db{\partial_x \uuterm_q} + \db{\partial_x \usterm_q}.
\]

Due to \eqref{bracketofunderlinedvanishes}, $\llbracket\pdx\ul{u}_q\rrbracket$ vanishes, so to finish the inductive proof for $u_{q+1}$, it is enough to show that %
\begin{equation}\label{1=-3-5}
   \uuterm_{q+1} = -\db{L\partial_t \suterm_q} - \db{\partial_x \uuterm_q}
\end{equation}
and %
\begin{equation}\label{-2=4+6}
- \usterm_{q+1} = \db{ L}  \pdt\ul{\sigma}_q+ \db{L \partial_t \ssterm_q} + \db{\partial_x \usterm_q}.
\end{equation}
Before proceeding---for the reader's convenience---we explicitly display the structure of the four $\db{\cdot}$ expressions in \eqref{1=-3-5}--\eqref{-2=4+6}:
\[
-\db{L\partial_t \suterm_q}=
-\sum_{n=1}^{q}{
    (-1)^{n}\sum_{\ell=1}^{\lceil\frac{n}{2}\rceil}\left(\mathlarger{\mathlarger{\sum}}_{
    \stackrel{k_j\in\mathbb{N}^+ \text{ and}}{\sum_{j=1}^{2\ell-1}k_j=n}
    }\db{\rho,L,\ldots, L}_{(k_1,k_2,\ldots,k_{2\ell-1},1)}\right)\pd_x^{n+1-2\ell}\,\pd_t^{\,2\ell} \ {\ul{u}_{q-n}}
},
\]
\[
- \db{\partial_x \uuterm_q}= 
-\sum_{n=2}^{q} {
(-1)^{n}\sum_{\ell=1}^{\lfloor\frac{n}{2}\rfloor}\left(\mathlarger{\mathlarger{\sum}}_{
\stackrel{k_j\in\mathbb{N}^+\text{ and}}{\sum_{j=1}^{2\ell}k_j=n}
}%
\db{\rho,L,\ldots,L}_{(k_1, k_2,\ldots,k_{2\ell-1},1+k_{2\ell})}
\right)\pd_x^{n+1-2\ell}\, \pd_t^{\,2\ell} \ {\ul{u}}_{q-n},
 }
\]
\[
\db{L \partial_t \ssterm_q}=
\sum_{n=2}^{q}{
 (-1)^{n}\sum_{\ell=1}^{\lfloor\frac{n}{2}\rfloor}\left(\mathlarger{\mathlarger{\sum}}_{
 \stackrel{k_j\in\mathbb{N}^+ \text{ and}}{\sum_{j=1}^{2\ell}k_j=n}
 }%
 \db{L,\rho,\ldots,L}_{(k_1, k_2,\ldots,k_{2\ell},1)}
 \right)\pd_x^{n-2\ell}\, \pd_t^{\,2\ell+1} \ {\ul{\sig}_{q-n}}
},
\]
\[
\db{\partial_x \usterm_q}=
 \sum_{n=1}^{q}{
(-1)^{n}\sum_{\ell=1}^{\lceil\frac{n}{2}\rceil}\left(\mathlarger{\mathlarger{\sum}}_{
\stackrel{k_j\in\mathbb{N}^+ \text{ and}}{\sum_{j=1}^{2\ell-1}k_j=n}
}%
\db{L,\rho,\ldots,L}_{(k_1, k_2,\ldots,k_{2\ell-2},1+k_{2\ell-1})}
\right)\pd_x^{n+1-(2\ell-1)}\,\pd_t^{\,2\ell-1} \ {\ul{\sig}_{q-n}} 
 }.
\]

\noindent \textbf{Step 1.} We prove \eqref{1=-3-5} by establishing a bijection between the terms on its left-hand side and the terms on its right-hand side. Notice first that the summands in $-\db{L\partial_t\suterm_q}$ and in %
$-\db{\partial_x\uuterm_q}$ are disjoint: in the former we have $ \db{\ldots}_{(\ldots,1)}$, while in the latter we have $ \db{\ldots}_{(\ldots,k)}$ with $k>1$. For clarity, the dummy variable $n$ and members of the compositions in $-\db{L\partial_t\suterm_q}$ and  
$-\db{\partial_x\uuterm_q}$ will be marked by $\widetilde{\text{tildes}}$. 

Let us choose an arbitrary summand 
\begin{equation}\label{summandof1}
    (-1)^n\, %
    \db{\rho,L,\ldots,L}_{(k_1, k_2,\ldots,k_{2\ell})}
    \,\pd_x^{n-2\ell}\, \pd_t^{\,2\ell} \ {\ul{u}}_{q+1-n}
\end{equation}
from $\uuterm_{q+1}$ by fixing some integers $n\in[2,q+1]$, $\ell\in\left[1,\lfloor\frac{n}{2}\rfloor\right]$, and an even composition $(k_1,k_2,\ldots,k_{2\ell})$ of $n$.
\begin{itemize}
    \item If $k_{2\ell}=1$, then \eqref{summandof1} appears in 
    $-\db{L\partial_t\suterm_q}$ with $\widetilde{n}:=n-1$.  Indeed, $1\le\wtn\le q$, $(-1)^n=-(-1)^{\wtn}$, $1\le\ell\le \left\lceil\frac{\wtn}{2}\right\rceil$ (see \eqref{floorceilingprop}), $(\widetilde{k_1},\widetilde{k_2},\ldots,\widetilde{k_{2\ell-1}}):=(k_1,k_2,\ldots,k_{2\ell-1})$ is an odd composition of $\wtn$, and we also have $n-2\ell=\wtn+1-2\ell$, and $q+1-n=q-\wtn$.
    
    \item If $k_{2\ell}>1$, then \eqref{summandof1} appears in 
    $-\db{\partial_x\uuterm_q}$ with $\widetilde{n}:=n-1$ and $(\widetilde{k_1},\widetilde{k_2},\ldots,\widetilde{k_{2\ell-1}},1+\widetilde{k_{2\ell}}):=(k_1,k_2,\ldots,k_{2\ell})$. Indeed, trivially, we again have $(-1)^n=-(-1)^{\wtn}$, $n-2\ell=\wtn+1-2\ell$, and $q+1-n=q-\wtn$. It is also seen that the tuple $(\widetilde{k_1},\widetilde{k_2},\ldots,\widetilde{k_{2\ell}})$ is an even composition of $\wtn$. Moreover, now $2\le\wtn\le q$: the case $\wtn=1$ cannot occur, since the only even composition of $n=2$ is $(1,1)$ for which the assumption $k_{2\ell}>1$ would be violated. Using a similar reasoning, we finally show that the sharper inequality $1\le\ell\le \left\lfloor\frac{\wtn}{2}\right\rfloor$ also holds. By assumption, $1\le\ell\le \left\lfloor\frac{n}{2}\right\rfloor$, and it is easily seen that $\left\lfloor\frac{n}{2}\right\rfloor>\left\lfloor\frac{\wtn}{2}\right\rfloor$ if and only if $n$ is even. So it is enough to rule out the case when $n$ is even and $\ell=\left\lfloor\frac{n}{2}\right\rfloor=\frac{n}{2}$. But, by assumption, $(k_1,k_2,\ldots,k_{2\ell})=(k_1,k_2,\ldots,k_n)$ is an even composition of $n$, so it can only be $(1,1,\ldots,1)$, violating the current assumption $k_{2\ell}>1$.
\end{itemize}
Conversely, in an analogous way, we see that any summand of 
$-\db{L\partial_t\suterm_q}$ or $-\db{\partial_x\uuterm_q}$ also appears in $\uuterm_{q+1}$. By setting $n:=\widetilde{n}+1$, we highlight only the following (the rest is immediate to check):
\begin{itemize}
    \item when an arbitrary summand of $-\db{L\partial_t\suterm_q}$ has been selected, the inequality $1\le\ell\le \left\lceil\frac{\wtn}{2}\right\rceil$ implies $1\le\ell\le \left\lfloor\frac{n}{2}\right\rfloor$ due to \eqref{floorceilingprop};
    
    \item when an arbitrary summand of $-\db{\partial_x\uuterm_q}$ has been selected, the implications $2\le \wtn\le q \Longrightarrow 2\le n \le q+1$ and $1\le\ell\le \left\lfloor\frac{\wtn}{2}\right\rfloor \Longrightarrow 1\le\ell\le \left\lfloor\frac{n}{2}\right\rfloor$ clearly hold. 
\end{itemize}
\textbf{Step 2.} 
To prove \eqref{-2=4+6} via a bijection argument, we first again notice that  $\db{ L}  \pdt\ul{\sigma}_q$, $\db{L\partial_t\ssterm_q}$, and $\db{\partial_x\usterm_q}$ appearing on the right-hand side of \eqref{-2=4+6} contain mutually disjoint summands: it is clear, for example, that $\db{L}$ cannot have a form $\db{L,\rho,\ldots,L}_{(k_1, k_2,\ldots,k_{2\ell},1)}$
(due to $\ell\ge 1$) nor a form 
$\db{L,\rho,\ldots,L}_{(k_1, k_2,\ldots,k_{2\ell-2},1+k_{2\ell-1})}$
(due to $k_{2\ell-1}>0$).

Let us choose an arbitrary summand 
\begin{equation}\label{summandof2}
    -{
(-1)^{n} 
\db{L,\rho,\ldots, L}_{(k_1,k_2,\ldots,k_{2\ell-1})}
\,\pd_x^{n-(2\ell-1)}\,\pd_t^{\,2\ell-1} \ {\ul{\sig}_{q+1-n}} 
 }
\end{equation}
from $-\usterm_{q+1}$ by fixing some integers $n\in[1,q+1]$, $\ell\in\left[1,\lceil\frac{n}{2}\rceil\right]$, and an odd composition $(k_1,k_2,\ldots,k_{2\ell-1})$ of $n$. The dummy variables $n$, $\ell$, and members of the compositions in $\db{L\partial_t\ssterm_q}$ and $\db{\partial_x\usterm_q}$ will again be marked with tildes.
Define again $\widetilde{n}:=n-1$.
\begin{itemize}
    \item If $k_{2\ell-1}=1$ and $n=1$, then $\ell=1$, hence \eqref{summandof2} is just the term $\db{L} \pdt\ul{\sigma}_q$ on the right-hand side of \eqref{-2=4+6}.  
    \item If $k_{2\ell-1}=1$ and $n=2$, then again $\ell=1$, but the only odd composition of $2$ is itself, violating $k_{2\ell-1}=1$, so this case cannot occur.
    
    \item If $k_{2\ell-1}=1$ and $n>2$, then \eqref{summandof2} appears in $\db{L\partial_t\ssterm_q}$.  Indeed, define ${\wtl}:=\ell-1$ . Then $2\le\wtn\le q$ and $-(-1)^n=(-1)^{\wtn}$. We also have $1\le \wtl$: here $\wtl=0$, that is, $\ell=1$ cannot occur because then $k_1=k_{2\ell-1}=1=n$ would be a 1-term composition of $n>2$. The upper bound 
    $\wtl\le \left\lfloor\frac{\wtn}{2}\right\rfloor$ is a consequence of the assumption $\ell\le\lceil\frac{n}{2}\rceil$ due to \eqref{floorceilingprop}. Moreover, it is clear that     
     $(\widetilde{k_1},\widetilde{k_2},\ldots,\widetilde{k_{2\wtl-1}},\widetilde{k_{2\wtl}}):=(k_1,k_2,\ldots,k_{2\ell-2})$ is an even composition of $\wtn$, since by assumption $(k_1,k_2,\ldots,k_{2\ell-1})=(k_1,k_2,\ldots,k_{2\ell-2}, 1)$ is an odd composition of $n$. Finally, we also have $n-(2\ell-1)=\wtn-2\wtl$, $2\ell-1=2\wtl+1$, and $q+1-n=q-\wtn$.
     
    \item If $k_{2\ell-1}>1$, then \eqref{summandof2} appears in $\db{\partial_x\usterm_q}$; this time $\wtl:=\ell$, so no tilde is needed here. Indeed, $1\le n\le q+1$ implies $1\le \wtn \le q$: the case $\wtn=0$, that is, $n=1$ cannot occur because then $\ell=1$ would imply that $k_1=k_{2\ell-1}>1$ is a 1-term composition of $n=1$. The sign condition $-(-1)^n=(-1)^{\wtn}$ and the bound $1\le\ell\le\lceil\frac{n}{2}\rceil$ trivially hold. It is also clear that by defining   
    $(\widetilde{k_1},\widetilde{k_2},\ldots,\widetilde{k_{2\ell-2}},1+\widetilde{k_{2\ell-1}}):=(k_1,k_2,\ldots,k_{2\ell-2},k_{2\ell-1})$, the tuple $(\widetilde{k_1},\widetilde{k_2},\ldots,\widetilde{k_{2\ell-2}},\widetilde{k_{2\ell-1}})$ becomes an odd composition of $\wtn$. 
    Finally, we have $n-(2\ell-1)=\wtn+1-(2\wtl-1)$ and $q+1-n=q-\wtn$.
\end{itemize}
Conversely, we show below that $\db{L} \pdt\ul{\sigma}_q$ and any summand of $\db{L\partial_t\ssterm_q}$ or $\db{\partial_x\usterm_q}$ also appear in $-\usterm_{q+1}$. 
\begin{itemize}
    \item We have seen above that the $n=1$, $\ell=1$, $k_1=k_{2\ell-1}=1$ special case of $-\usterm_{q+1}$ is $\db{L} \pdt\ul{\sigma}_q$.

    \item Now, let us choose an arbitrary summand from $\db{L\partial_t\ssterm_q}$. Then the inverse transformations $n:=\wtn+1$ and $\ell:=\wtl+1$ yield its corresponding term in $-\usterm_{q+1}$. Indeed, $2\le \wtn\le q\Longrightarrow 1\le n\le q+1$ is clear, and the implication $1\le \wtl \le \lfloor\frac{\wtn}{2}\rceil \Longrightarrow 1\le\ell\le\lceil\frac{n}{2}\rceil$ follows from \eqref{floorceilingprop}. We have already seen that the sign, the superscripts of $\pd_x$ and $\pd_t$, and the subscript of $\ul{\sigma}$ also match. Finally, if $(\widetilde{k_1},\widetilde{k_2},\ldots,\widetilde{k_{2\wtl-1}},\widetilde{k_{2\wtl}})$ is an even composition of $\wtn$, then $(k_1,k_2,\ldots,k_{2\ell-2},k_{2\ell-1}):=(\widetilde{k_1},\widetilde{k_2},\ldots,\widetilde{k_{2\wtl-1}},\widetilde{k_{2\wtl}},1)$ is an odd composition of $n$.
   
    \item The last case to check is when an arbitrary summand from $\db{\partial_x\usterm_q}$ has been chosen. Then $n:=\wtn+1$ and $\ell:=\wtl$ clearly yield its corresponding term in $-\usterm_{q+1}$, since if $(k_1, k_2,\ldots,k_{2\ell-2},k_{2\ell-1})$ is an odd composition of $\wtn$, then $(k_1, k_2,\ldots,k_{2\ell-2},1+k_{2\ell-1})$ is an odd composition of $n$. 
\end{itemize}

\medskip

\noindent \textbf{Case 2: the expression $\sigma_{q+1}$.}
The steps of the inductive proof for $\sigma_{q+1}$ are analogous and omitted here for brevity.
\end{proof}

\section{On the origins of this work}\label{sec:origins}

This work grew out of a series of computations and was shaped, at several
stages, by interaction with AI tools: \textbf{Gemini}, \textbf{ChatGPT}, and \textbf{Claude}. We describe this history briefly,
because it explains the form in which the results are presented, and because
we believe that such accounts will become a useful part of mathematical
writing.

 The starting point was the criminal
multiple-scale approach of~\cite{yong2003solitary,allaire2022crime}, applied to
the system~\eqref{wave-equation}. We implemented the basic
recursion of Section~\ref{sec:basicrecursion} in Wolfram \textit{Mathematica},
using replacement rules, and generated the correctors and homogenized
equations to high order. 
The patterns in the output were first studied for $\rho=1$, which in
retrospect was the harder case: there, many terms coincide, and non-trivial
integer coefficients appear. {Gemini} pointed out that these
coefficients count integer compositions. With this observation, the general
pattern, in which all coefficients are $\pm1$, was found by comparing the
output of the first program with that of a second, independent program that
generated the terms of the (developing versions of the) conjectured formulae  \eqref{uqexplicitform}--\eqref{sigmaqexplicitform}. 

These formulae were first proved by
induction (Appendix~\ref{sec:inductiveproof}). This proof verifies \eqref{uqexplicitform}--\eqref{sigmaqexplicitform}
by a careful matching of terms, but it requires knowing them in advance and
does not explain their structure. The proof by compositions
(Lemma~\ref{lem:compositionform}) came later. It derives the formulae from the
recursion: each term corresponds to a word in two letters, i.e., a sequence of
substitutions, and the bounds $\lfloor\cdot\rfloor$ and $\lceil\cdot\rceil$ in
the explicit form, for instance, simply record the parity of the number of
letters of one kind. 
We keep both proofs, since the
contrast between them illustrates how the understanding of the result evolved:
from a verified conjecture to a structural explanation.

The question of how to obtain well-posed effective equations of arbitrary order was explored with {ChatGPT}, {Gemini}, and {Claude}. The proof that the first dispersion coefficient is non-positive
(Lemma~\ref{lem:r1nonpositive}) was first found by {Gemini}, and simplified by us; the equality case was added later with the assistance of {Claude}. The present form of the proof, as a weighted variance, was also found in these sessions.

Subsequently, the manuscript was reviewed and extended in a series of
sessions with {Claude}. In these sessions, we constructed the stable
system at every order (Section~\ref{sec:stablesystem}) and its interpretation
through effective constitutive laws (Section~\ref{sec:constitutivelaws});
checked the dispersion coefficients independently via Hill's discriminant,
which led to Conjecture~\ref{conj:r2bound} and to
Proposition~\ref{prop:twolayer}; and carried out the numerical experiments of
Section~\ref{sec:numerics}. The numerical experiments and the symbolic computations for Section~\ref{sec:r2} were performed in Python (NumPy, SymPy, SciPy).

In later sessions with {Claude}, we revisited the criminal summation of
Section~\ref{sec:homogenizedequations} from the point of view of a Neumann
series. For a single plane wave, this series converges, and this observation
led to the proof that the dispersion ratio agrees with the exact dispersion
relation to all orders (Theorem~\ref{thm:bloch}), which we had previously
stated as a conjecture based on numerical evidence. Written for the operators
themselves rather than for a single plane wave, the same argument became the
operator form of Section~\ref{sec:operatorform}, which gives short proofs of
the solution of the basic recursion and of the symmetry of the homogenized
equations. In the same sessions, we found the weighted-variance
form~\eqref{eq:r1variance} of~$r_1$ and traced the connections of our results with earlier work: for instance,
that $r_1$ coincides with the variable-density coefficient of Santosa \&
Symes~\cite[eq.~(37)]{santosa1991}, whose Remark~3 anticipated
Theorem~\ref{thm:bloch}, and that Allaire, Briane \&
Vanninathan~\cite[Section~6]{allaire2016comparison} had shown the agreement
at the first dispersive order for unit density. {Gemini} pointed out the
factorization of Hill's discriminant over the periodic eigenvalues of the
cell, which explains the constant~$\tfrac25$ of Conjecture~\ref{conj:r2bound} and
led to Proposition~\ref{prop:spectralbounds}. Finally, a review of the manuscript with {ChatGPT} pointed us to the work of
Duerinckx, Gloria \& Ruf~\cite{duerinckx2024spectral}, from which the
agreement at all orders follows for unit density, and to the sum rule of
Amore~\cite{amore2014exact}, and it suggested the
formulae of Remark~\ref{rem:stringcoordinate}.

The AI-generated material was not always accurate; some intermediate claims had to be corrected in the course
of the discussions.

After we decided on the two-part structure of the paper, most of the text of Sections
\ref{sec:homogenizedresults}, \ref{sec:dispersionresults}, \ref{sec:stableresults}, \ref{sec:numerics}, and \ref{sec:conclusions} (in Part~\ref{part:results}), as well as most of the text of  
Sections \ref{sec:operatorform} , \ref{sec:dispersionratio}, \ref{sec:bloch}, \ref{sec:spectralfactor}, \ref{sec:stablesystem}, \ref{sec:constitutivelaws}, and \ref{sec:r2} (in Part~\ref{part:proofs}) was drafted in
small blocks proposed by {Claude}, which we discussed, edited, and integrated
ourselves; the
same holds for parts of the introduction and this appendix.  

\section*{Acknowledgments}

This work was supported by funding from King Abdullah University of Science and Technology (KAUST).
The use of AI tools in this work is described in
Appendix~\ref{sec:origins}. The authors assume responsibility for all content.

\bibliographystyle{plain}
\bibliography{references}

\begin{thebibliography}{10}

\bibitem{abdulle2016effective}
Assyr Abdulle and Timoth{\'e}e Pouchon.
\newblock Effective models for the multidimensional wave equation in
  heterogeneous media over long time and numerical homogenization.
\newblock {\em Mathematical Models and Methods in Applied Sciences},
  26(14):2651--2684, 2016.
\newblock DOI: \url{https://doi.org/10.1142/S0218202516500627}.

\bibitem{abdulle2020effective}
Assyr Abdulle and Timoth{\'e}e Pouchon.
\newblock Effective models and numerical homogenization for wave propagation in
  heterogeneous media on arbitrary timescales.
\newblock {\em Foundations of Computational Mathematics}, 20(6):1505--1547,
  2020.
\newblock DOI: \url{https://doi.org/10.1007/s10208-020-09456-x}.

\bibitem{allaire2016comparison}
Gr{\'e}goire Allaire, Marc Briane, and Muthusamy Vanninathan.
\newblock A comparison between two-scale asymptotic expansions and {B}loch wave
  expansions for the homogenization of periodic structures.
\newblock {\em SeMA Journal}, 73(3):237--259, 2016.
\newblock DOI: \url{https://doi.org/10.1007/s40324-016-0067-z}.

\bibitem{allaire2022crime}
Gr{\'e}goire Allaire, Agnes Lamacz-Keymling, and Jeffrey Rauch.
\newblock Crime pays; homogenized wave equations for long times.
\newblock {\em Asymptotic Analysis}, 128(3):295--336, 2022.
\newblock DOI: \url{https://doi.org/10.3233/ASY-211707}.

\bibitem{allaire2026systems}
Gr{\'e}goire Allaire, Agnes Lamacz-Keymling, and Ben Schweizer.
\newblock Homogenization of systems of wave equations and ring solutions with
  dispersive profiles.
\newblock Preprint 2026-02, TU Dortmund, 2026.
\newblock
  \url{https://eldorado.tu-dortmund.de/bitstreams/9d780558-0f7a-458a-893d-97e443a67095/download}.

\bibitem{amore2014exact}
Paolo Amore.
\newblock Exact sum rules for inhomogeneous systems containing a zero mode.
\newblock {\em Annals of Physics}, 349:253--267, 2014.
\newblock DOI: \url{https://doi.org/10.1016/j.aop.2014.06.019}.

\bibitem{andrianov2011wave}
Igor~V. Andrianov, Jan Awrejcewicz, Vladyslav~V. Danishevs'kyy, and Dieter
  Weichert.
\newblock Wave propagation in periodic composites: higher-order asymptotic
  analysis versus plane-wave expansions method.
\newblock {\em Journal of Computational and Nonlinear Dynamics}, 6(1):011015,
  2011.
\newblock DOI: \url{https://doi.org/10.1115/1.4002389}.

\bibitem{benjamin1972model}
T.~Brooke Benjamin, Jerry~L. Bona, and John~J. Mahony.
\newblock Model equations for long waves in nonlinear dispersive systems.
\newblock {\em Philosophical Transactions of the Royal Society of London.
  Series A, Mathematical and Physical Sciences}, 272(1220):47--78, 1972.
\newblock DOI: \url{https://doi.org/10.1098/rsta.1972.0032}.

\bibitem{benoit2019long}
Antoine Benoit and Antoine Gloria.
\newblock Long-time homogenization and asymptotic ballistic transport of
  classical waves.
\newblock {\em Annales scientifiques de l'{\'E}cole Normale Sup{\'e}rieure},
  52(3):703--759, 2019.
\newblock DOI: \url{https://doi.org/10.24033/asens.2395}.

\bibitem{bona2002boussinesq}
J.~L. Bona, M.~Chen, and J.-C. Saut.
\newblock Boussinesq equations and other systems for small-amplitude long waves
  in nonlinear dispersive media. {I}: {D}erivation and linear theory.
\newblock {\em Journal of Nonlinear Science}, 12(4):283--318, 2002.
\newblock DOI: \url{https://doi.org/10.1007/s00332-002-0466-4}.

\bibitem{busaleh2024homogenized}
Laila~S. Busaleh and David~I. Ketcheson.
\newblock Homogenized equations for isentropic gas in a pipe with
  periodically-varying cross-section.
\newblock {\em Communications in Mathematical Sciences}, 24(4):1053--1071,
  2026.
\newblock DOI: \url{https://dx.doi.org/10.4310/CMS.260326190256}.

\bibitem{conca2002bloch}
Carlos Conca, Rafael Orive, and Muthusamy Vanninathan.
\newblock Bloch approximation in homogenization and applications.
\newblock {\em SIAM Journal on Mathematical Analysis}, 33(5):1166--1198, 2002.
\newblock DOI: \url{https://doi.org/10.1137/S0036141001382200}.

\bibitem{conca2006burnett}
Carlos Conca, Rafael Orive, and Muthusamy Vanninathan.
\newblock On {B}urnett coefficients in periodic media.
\newblock {\em Journal of Mathematical Physics}, 47(3):032902, 2006.
\newblock DOI: \url{https://doi.org/10.1063/1.2179048}.

\bibitem{conca2009optimal}
Carlos Conca, Jorge San~Mart{\'\i}n, Loredana Smaranda, and Muthusamy
  Vanninathan.
\newblock Optimal bounds on dispersion coefficient in one-dimensional periodic
  media.
\newblock {\em Mathematical Models and Methods in Applied Sciences},
  19(9):1743--1764, 2009.
\newblock DOI: \url{https://doi.org/10.1142/S0218202509003930}.

\bibitem{conca2011higher}
Carlos Conca, Jorge San~Mart{\'\i}n, Loredana Smaranda, and Muthusamy
  Vanninathan.
\newblock Higher order macro coefficients in periodic homogenization.
\newblock {\em Journal of Physics: Conference Series}, 319:012020, 2011.
\newblock DOI: \url{https://doi.org/10.1088/1742-6596/319/1/012020}.

\bibitem{conca1997homogenization}
Carlos Conca and Muthusamy Vanninathan.
\newblock Homogenization of periodic structures via {B}loch decomposition.
\newblock {\em SIAM Journal on Applied Mathematics}, 57(6):1639--1659, 1997.
\newblock DOI: \url{https://doi.org/10.1137/S0036139995294743}.

\bibitem{dohnal2014bloch}
Tomas Dohnal, Agnes Lamacz, and Ben Schweizer.
\newblock Bloch-wave homogenization on large time scales and dispersive
  effective wave equations.
\newblock {\em Multiscale Modeling \& Simulation}, 12(2):488--513, 2014.
\newblock DOI: \url{https://doi.org/10.1137/130935033}.

\bibitem{dohnal2015dispersive}
Tomas Dohnal, Agnes Lamacz, and Ben Schweizer.
\newblock Dispersive homogenized models and coefficient formulas for waves in
  general periodic media.
\newblock {\em Asymptotic Analysis}, 93(1-2):21--49, 2015.
\newblock DOI: \url{https://doi.org/10.3233/ASY-141280}.

\bibitem{duerinckx2024spectral}
Mitia Duerinckx, Antoine Gloria, and Matthias Ruf.
\newblock A spectral ansatz for the long-time homogenization of the wave
  equation.
\newblock {\em Journal de l'{\'E}cole polytechnique --- Math{\'e}matiques},
  11:523--587, 2024.
\newblock DOI: \url{https://doi.org/10.5802/jep.259}.

\bibitem{evans2010pde}
Lawrence~C. Evans.
\newblock {\em Partial Differential Equations}, volume~19 of {\em Graduate
  Studies in Mathematics}.
\newblock American Mathematical Society, Providence, RI, USA, 2nd edition,
  2010.
\newblock \url{https://bookstore.ams.org/gsm-19-r}.

\bibitem{farmer2018wave}
Chris~L. Farmer, Hilary Ockendon, and John~R. Ockendon.
\newblock Wave propagation along periodic layers.
\newblock {\em SIAM Journal on Applied Mathematics}, 78(4):2154--2175, 2018.
\newblock DOI: \url{https://doi.org/10.1137/17M115092X}.

\bibitem{feppon2021high}
Florian Feppon.
\newblock High order homogenization of the {S}tokes system in a periodic porous
  medium.
\newblock {\em SIAM Journal on Mathematical Analysis}, 53(3):2890--2924, 2021.
\newblock DOI: \url{https://dx.doi.org/10.1137/20M1348078}.

\bibitem{gohberg2009matrix}
Israel Gohberg, Peter Lancaster, and Leiba Rodman.
\newblock {\em Matrix Polynomials}, volume~58 of {\em Classics in Applied
  Mathematics}.
\newblock SIAM, Philadelphia, PA, 2009.
\newblock Originally published by Academic Press, New York, 1982. DOI:
  \url{https://doi.org/10.1137/1.9780898719024}.

\bibitem{gustafsson2013time}
B.~Gustafsson, H.-O. Kreiss, and J.~Oliger.
\newblock {\em Time-Dependent Problems and Difference Methods}.
\newblock John Wiley \& Sons, Hoboken, NJ, 2nd edition, 2013.

\bibitem{ketcheson2025multiscale}
David~I. Ketcheson, Lajos L{\'o}czi, and Giovanni Russo.
\newblock A multiscale model for weakly nonlinear shallow water waves over
  periodic bathymetry.
\newblock {\em Multiscale Modeling \& Simulation}, 23(1):397--430, 2025.
\newblock DOI: \url{https://doi.org/10.1137/23M1614869}.

\bibitem{ketcheson2025dispersive}
David~I. Ketcheson and Giovanni Russo.
\newblock A dispersive effective equation for transverse propagation of planar
  shallow water waves over periodic bathymetry.
\newblock {\em Journal of Nonlinear Waves}, 1:e1, 2025.
\newblock DOI: \url{https://doi.org/10.1017/jnw.2025.1}.

\bibitem{ketcheson2026solitary}
David~I. Ketcheson and Giovanni Russo.
\newblock Solitary wave formation in the compressible {E}uler equations.
\newblock {\em Multiscale Modeling \& Simulation}, 24(1):187--213, 2026.
\newblock DOI: \url{https://doi.org/10.1137/24M1712527}.

\bibitem{KevorkianBosley1998}
J.~Kevorkian and D.~L. Bosley.
\newblock Multiple-scale homogenization for weakly nonlinear conservation laws
  with rapid spatial fluctuations.
\newblock {\em Studies in Applied Mathematics}, 101(2):127--183, 1998.
\newblock DOI: \url{https://doi.org/10.1111/1467-9590.00088}.

\bibitem{lamacz2011dispersive}
Agnes Lamacz.
\newblock Dispersive effective models for waves in heterogeneous media.
\newblock {\em Mathematical Models and Methods in Applied Sciences},
  21(9):1871--1899, 2011.
\newblock DOI: \url{https://doi.org/10.1142/S021820251100557X}.

\bibitem{lee1973waves}
E.~H. Lee and Wei~H. Yang.
\newblock On waves in composite materials with periodic structure.
\newblock {\em SIAM Journal on Applied Mathematics}, 25(3):492--499, 1973.
\newblock DOI: \url{https://doi.org/10.1137/0125049}.

\bibitem{ockendon2015one}
Hilary Ockendon, John~R. Ockendon, Chris~L. Farmer, and D.~J. Allwright.
\newblock One-dimensional wave dispersion in layered media.
\newblock {\em SIAM Journal on Applied Mathematics}, 75(5):2128--2146, 2015.
\newblock DOI: \url{https://doi.org/10.1137/15M101138X}.

\bibitem{quezada_dispersion}
Manuel {Quezada de Luna} and David~I. Ketcheson.
\newblock Two-dimensional wave propagation in layered periodic media.
\newblock {\em SIAM Journal on Applied Mathematics}, 74(6):1852--1869, 2014.
\newblock DOI: \url{https://dx.doi.org/10.1137/130937962}.

\bibitem{santosa1991}
F.~Santosa and W.~Symes.
\newblock {A dispersive effective medium for wave propagation in periodic
  composites}.
\newblock {\em SIAM Journal on Applied Mathematics}, 51:984--1005, 1991.
\newblock DOI: \url{https://dx.doi.org/10.1137/0151049}.

\bibitem{yong2002solving}
Darryl~H. Yong and J.~Kevorkian.
\newblock Solving boundary-value problems for systems of hyperbolic
  conservation laws with rapidly varying coefficients.
\newblock {\em Studies in Applied Mathematics}, 108(3):259--303, 2002.
\newblock DOI: \url{https://doi.org/10.1111/1467-9590.01412}.

\bibitem{yong2003solitary}
Darryl~H. Yong and Randall~J. LeVeque.
\newblock Solitary waves in layered nonlinear media.
\newblock {\em SIAM Journal on Applied Mathematics}, 63(5):1539--1560, 2003.
\newblock DOI: \url{https://doi.org/10.1137/S0036139902408151}.

\end{thebibliography}

\end{document}